\documentclass[11pt]{amsart}
\usepackage{lmodern}
\usepackage{amsmath, amsthm, amssymb, amsfonts}
\usepackage[normalem]{ulem}
\usepackage{hyperref}

\usepackage{mathrsfs}

\usepackage{verbatim} 
\usepackage{longtable}

\usepackage{mathtools}

\usepackage{tikz}
\usetikzlibrary{decorations.pathmorphing}
\tikzset{snake it/.style={decorate, decoration=snake}}

\usepackage{caption}

\usepackage{tikz-cd}
\usetikzlibrary{arrows}

\theoremstyle{plain}
\newtheorem{thm}{Theorem}[section]
\newtheorem{cor}[thm]{Corollary}
\newtheorem{lem}[thm]{Lemma}
\newtheorem{prop}[thm]{Proposition}
\newtheorem{conj}[thm]{Conjecture}
\newtheorem{question}[thm]{Question}

\theoremstyle{definition}
\newtheorem{defn}[thm]{Definition}
\newtheorem{example}[thm]{Example}

\theoremstyle{remark}
\newtheorem{rmk}[thm]{Remark}

\newcommand{\BB}{{\mathbb{B}}}
\newcommand{\BC}{{\mathbb{C}}}

\newcommand{\BG}{{\mathbb{G}}}

\newcommand{\BN}{{\mathbb{N}}}

\newcommand{\BP}{{\mathbb{P}}}
\newcommand{\BQ}{{\mathbb{Q}}}

\newcommand{\BZ}{{\mathbb{Z}}}

\newcommand{\CA}{{\mathcal A}}

\newcommand{\CC}{{\mathcal C}}
\newcommand{\CD}{{\mathcal D}}
\newcommand{\CE}{{\mathcal E}}
\newcommand{\CF}{{\mathcal F}}

\newcommand{\CH}{{\mathcal H}}

\newcommand{\CK}{{\mathcal K}}
\newcommand{\CL}{{\mathcal L}}
\newcommand{\CM}{{\mathcal M}}

\newcommand{\CO}{{\mathcal O}}
\newcommand{\CP}{{\mathcal P}}

\newcommand{\CU}{{\mathcal U}}

\newcommand{\CW}{{\mathcal W}}

\newcommand{\Fp}{{\mathfrak{p}}}

\newcommand{\FF}{{\mathfrak{F}}}

\newcommand{\cupbar}{\mathbin{\overline{\cup}}}

\DeclareFontFamily{OT1}{rsfs}{}
\DeclareFontShape{OT1}{rsfs}{n}{it}{<-> rsfs10}{}
\DeclareMathAlphabet{\curly}{OT1}{rsfs}{n}{it}

\newcommand{\Coh}{\mathrm{Coh}}

\usepackage{tikz}
\usepackage{lmodern}
\usetikzlibrary{decorations.pathmorphing}

\begin{document}
\title[Multiplicative decomposition theorem]{Multiplicative decomposition theorem via deformation quantizations}
\date{\today}

\author[D. Maulik]{Davesh Maulik}
\address{Massachusetts Institute of Technology}
\email{maulik@mit.edu}

\author[J. Shen]{Junliang Shen}
\address{Yale University}
\email{junliang.shen@yale.edu}

\author[Q. Yin]{Qizheng Yin}
\address{Peking University}
\email{qizheng@math.pku.edu.cn}

\begin{abstract}
In this paper, we study the interaction between the decomposition theorem and cup-product for abelian fibrations. For dualizable abelian fibrations, we introduce a purity condition for the convolution object and prove it implies the existence of a multiplicative decomposition. This provides a framework unifying abelian schemes and Lagrangian fibrations. For many Lagrangian fibrations, using techniques from deformation quantization in noncommutative geometry, we prove convolution purity and thus construct a multiplicative decomposition.

Our applications include the following. (a) We prove that the cohomology of the compactified Jacobian associated with a planar singularity is a bigraded algebra splitting the perverse filtration, confirming a conjecture of Maulik--Yun. (b) We show that distinct fine compactified Jacobians associated with a locally planar reduced curve share isomorphic cohomology rings, confirming a conjecture of Bae--Maulik--Shen--Yin. (c) We give an explicit presentation of the compactified Jacobian associated with a homogeneous singularity, confirming and enhancing a conjecture of Oblomkov--Yun.
  
\end{abstract}

\maketitle

\setcounter{tocdepth}{1} 

\tableofcontents
\setcounter{section}{-1}

\section{Introduction}

Throughout, we work over the complex numbers $\BC$.

\subsection{Multiplicative decomposition theorem}

Let $X, Y$ be connected complex manifolds. A proper morphism $f: X \to Y$ is \emph{K\"ahler} if there is a relative K\"ahler form on $X$, \emph{i.e.}, a closed $(1,1)$-form $\omega_X$ such that for any point $y \in Y$ there is a neighborhood $U \subset Y$ and K\"ahler form~$\omega_U$ with $\omega_X + f^* \omega_U$ a K\"ahler form on $X_U: = f^{-1}(U)$. Proper K\"ahler morphisms are generalizations of projective morphisms between nonsingular projective varieties. In particular, we have the decomposition theorem
\begin{equation}\label{DT}
Rf_*\BQ_X \simeq \bigoplus_{k \geq 0}\CH_{X,(k)} \in D^b_c(Y), \quad \CH_{X,(k)} := {^\Fp}\CH^{k + \dim Y}(Rf_*\BQ_X)[-k - \dim Y],
\end{equation}
where each perverse cohomology on the right-hand side is a (shifted) perverse sheaf. This is due to \cite{BBD} for the algebraic case and has been extended to the K\"ahler case in \cite{Saito, Moc}.

We say that the decomposition (\ref{DT}) is \emph{multiplicative}, if it is compatible with the (sheaf-theoretic) cup-product $\cup: Rf_*\BQ_X \otimes Rf_*\BQ_X \to Rf_* \BQ_X$; more precisely, under the decomposition (\ref{DT}) the cup-product satisfies
\[
\cup: \CH_{X,(k)} \otimes \CH_{X,(k')} \to \CH_{X,(k+k')}.
\]
On the one hand, a multiplicative decomposition rarely exists, even if $f$ is smooth. See~\cite[Propositions 0.4 and 0.6]{Voi} for many examples where smooth projective morphisms do not admit multiplicative decompositions. On the other hand, the existence of a multiplicative decomposition imposes strong topological constraints; for example, it implies that the cohomology~$H^*(X, \BQ)$ is a bigraded $\BQ$-algebra 
\begin{equation}\label{coh_DT}
H^*(X, \BQ) = \bigoplus_{k,d} H_{(k)}^d(X, \BQ), \quad H_{(k)}^d(X, \BQ) \cup H_{(k')}^{d'}(X, \BQ) \subset H_{(k+k')}^{d+d'}(X, \BQ),
\end{equation}
where the second grading splits the perverse filtration associated with $f: X\to Y$.

The following extends Voisin's question \cite[Question 0.2]{Voi} for smooth morphisms.

\begin{question}\label{main_question}
    Which morphisms $f: X \to Y$ admit a multiplicative decomposition?
\end{question}

The work of Deninger--Murre \cite{DM} showed that Question \ref{main_question} has affirmative answers for abelian schemes $f: A \to B$. However, for abelian fibrations with singular fibers, multiplicative decompositions can fail even in the simplest cases. For example, it was shown in~\cite[Theorem~0.4]{BMSY1} that a compactified Jacobian fibration associated with a family of integral curves with at worst one node need not admit a multiplicative decomposition.

Although multiplicative decompositions are difficult to establish for proper morphisms with singular fibers, their global cohomological shadows (\ref{coh_DT}) have been found in several interesting geometries. As a consequence of the $P=W$ theorem \cite{dCHM, MS_PW, HMMS, MSY}, the cohomology of the moduli of stable Higgs bundles of coprime rank and degree admits a bigraded $\BQ$-algebra structure
\begin{equation}\label{Higgs-bigraded}
H^*(M_{\mathrm{Higgs}}, \BQ) = \bigoplus_{k,d} H_{(k)}^d(M_{\mathrm{Higgs}}, \BQ), \quad P_i H^d(M_{\mathrm{Higgs}}, \BQ) = \bigoplus_{k\leq i} H_{(k)}^d(M_{\mathrm{Higgs}}, \BQ)
\end{equation}
splitting the perverse filtration of the Hitchin system; see \cite[Section 0.3]{dCMS}. A parallel bigraded cohomological decomposition was obtained for a Lagrangian fibration associated with a compact hyper-K\"ahler manifold \cite[Proof of Theorem A.1]{SY0}.

We expect that these cohomological decompositions are induced by sheaf-theoretic multiplicative decompositions. Furthermore, to unify these two cases, we expect that Question \ref{main_question} has an affirmative answer for \emph{any} Lagrangian fibration. We refer to \cite[Section 4]{Shen_ICM} and \cite[Section 3.5]{MSY} for relevant discussions.

\begin{conj}\label{main_conj}
    A Lagrangian fibration $f: M \to B$ admits a multiplicative decomposition.
\end{conj}

Conjecture \ref{main_conj} predicts that abelian schemes and Lagrangian fibrations share similar features in view of the decomposition theorem. The purpose of this paper is to develop a framework unifying these two distinct types of abelian fibrations. Our method is built on the theory of dualizable abelian fibrations \cite{MSY, MSY2} with new geometric input from the theory of deformation quantizations in noncommutative geometry \cite{BG, KS, BNT1, BNT2, BGNT}.

\subsection{Dualizable abelian fibrations and convolution purity}\label{sec0.2}
Dualizable abelian fibrations \cite{MSY, MSY2} are modeled on abelian schemes and their duals. We give a brief summary here, and will recall the relevant notion in detail in Section \ref{sec2}.

Roughly speaking, an abelian fibration $f: M\to B$ is \emph{dualizable}, if there is a dual fibration $f^\vee: M^\vee \to B$ whose general fiber is the dual abelian variety of the corresponding fiber of the original abelian fibration,
\[
\begin{tikzcd}
M \arrow[dr, "f"'] & & M^\vee \arrow[dl, "f^\vee"] \\
& B &,
\end{tikzcd}
\]
and there is an object $\CP$ on the relative product $M^\vee \times_B M$ which behaves like the Poincar\'e line bundle associated with an abelian scheme and its dual. 

A key observation in \cite{MSY} is the following theorem, which we will recall in Section \ref{sec2.2}.

\begin{thm}[\emph{c.f.}~{\cite[Theorem 2.6]{MSY}}]\label{thm_filtration}
For a dualizable abelian fibration $f: M\to B$, the perverse truncation functor applied to $Rf_* \BQ_M$ is multiplicative
\emph{i.e.}, 
\begin{equation}\label{filtration_mult}
\cup: {^\Fp}\tau_{\leq i + \dim B}(Rf_*\BQ_{M})  \otimes {^\Fp}\tau_{\leq j + \dim B}(Rf_*\BQ_{M}) \to {^\Fp}\tau_{\leq i + j + \dim B}(Rf_*\BQ_{M}).
\end{equation}
\end{thm}

Of course, if $f: M\to B$ admits a multiplicative decomposition, it has multiplicative perverse truncation functors. But the latter property is much weaker. For example, all the examples \cite{BMSY1, Voi} we mentioned above for which Question \ref{main_question} has a negative answer satisfy (\ref{filtration_mult}). Moreover, (\ref{filtration_mult}) cannot be further enhanced for general dualizable abelian fibrations, since the examples in \cite[Theorem 1.4]{BMSY1} are all dualizable.

We now introduce a geometric condition called \emph{convolution purity}, which we expect will distinguish abelian schemes and Lagrangian fibrations from general dualizable abelian fibrations. This condition will imply the existence of a multiplicative decomposition.

When we work with a dualizable abelian fibration $f: M\to B$, we fix a dual fibration $f^\vee: M^\vee \to B$ and a Poincar\'e object $\CP$. The object $\CP$ naturally induces a convolution object~$\CK$ on the relative triple product on the dual side:
\[
{M_B^\vee}^3 := M^\vee \times_B M^\vee \times_B M^\vee \subset {M^\vee}^3:= M^\vee \times M^\vee \times M^\vee.
\]
If we think of $\CP$ as the Fourier--Mukai kernel connecting $M$ and $M^\vee$, the convolution object $\CK$ can be viewed as the kernel of the binary operation induced by the Fourier-Mukai conjugation of the tensor-product on $M$. Recall the Mukai vector 
\[
v(\CK): = \mathrm{ch}_{{M^\vee_B}^3}^{{M^\vee}^3}  (\CK) \cup \sqrt{\mathrm{td}({T_{M^\vee}^3}}) \in H^{*}_{{{M^\vee_B}^3}}\left({M^\vee}^3, \BQ \right).
\]
Here the first term on the right-hand side is the localized Chern character, so that the Mukai vector naturally takes value in the cohomology with support.

\begin{defn}\label{def_0.4}
    We say that a dualizable abelian fibration $f: M \to B$ satisfies \emph{convolution purity} if, for some choice of dual fibration $f^\vee: M^\vee \to B$ and Poincar\'e object $\CP$, there exists an invertible class
    \[
    \eta \in 1+ \bigoplus_{i > 0} H^{2i}(M^\vee, \BQ)
    \]
    for which
    \begin{equation}\label{con_purity}
     \delta(\eta) \cup v(\CK) \in H_{{{M^\vee_B}^3}}^{2(\dim M + \dim B)}\left({M^\vee}^3, \BQ \right),\quad \delta(\eta) := q_1^*\eta \cup q_2^*\eta \cup q_3^* \eta^{-1}.
    \end{equation}
    Here the convolution object $\CK$ is induced by $\CP$, and $q_i: {M_B^\vee}^3 \to M^\vee$ are the natural projections.
\end{defn}

The left-hand side of (\ref{con_purity}) is \emph{a priori} of mixed degree, and the convolution purity condition states that it vanishes for all degrees except one. For an abelian scheme $f: A \to B$ and its dual $f^\vee: A \to B$, the convolution kernel $\CK$ is the structure sheaf $\CO_{\Gamma_{\mathrm{mult}}}$, where $\Gamma_{\mathrm{mult}} \subset {A_B^\vee}^3$ the multiplication graph. In this case, convolution purity follows from the fact that $\CK$ is a trivial line bundle on its support, as we explain in Lemma \ref{lem1.4}.

We conjecture that the convolution purity also holds if the dualizable abelian fibration is \emph{Lagrangian}.

\begin{conj}\label{conj_conv}
    If $f: M\to B$ is a dualizable abelian fibration and is Lagrangian with respect to a holomorphic symplectic form on $M$, then convolution purity holds.
\end{conj}

In general, a Lagrangian fibration can have very singular fibers, making $\CK$ a complicated object. Therefore, it is difficult to explicitly calculate the Mukai vector $v(\CK)$ as in the case of an abelian scheme. We expect Conjecture \ref{conj_conv} to be true for a completely different reason. Our proposal is to show that the convolution kernel $\CK$, viewed as an object on the holomorphic symplectic manifold ${M^\vee}^3$, is quantizable with respect to a deformation quantization of ${M^\vee}^3$. In that case, convolution purity would follow from a vanishing theorem of Baranovsky--Ginzburg \cite{BG}, which is a consequence of the algebraic index theorem in noncommutative geometry \cite{BNT1,BNT2,BGNT}. As we discuss in Section \ref{sec0.3}, this proposal can be carried out for many Lagrangian fibrations.

We conclude Section \ref{sec0.2} with the following theorem, which shows that Conjecture \ref{conj_conv} implies Conjecture \ref{main_conj} if $f:M\to B$ is dualizable.

\begin{thm}\label{thm0.6}
    If a dualizable abelian fibration $f: M\to B$ satisfies convolution purity, then it admits a multiplicative decomposition.
\end{thm}

In fact, as we remark at the end of Section \ref{sec2.2}, the convolution purity assumption greatly simplifies the theory of dualizable abelian fibrations.

\subsection{Applications}\label{sec0.3}
We discuss some applications of Theorem \ref{thm0.6}. A main class of dualizable abelian fibrations is given by a compactified Jacobian fibration $f: \overline{J}_{\CC} \to B$ associated with a family of locally planar integral curves $\CC \to B$, for which the Poincar\'e sheaf is constructed by Arinkin \cite{A2}. In this case we are able to prove Conjecture \ref{conj_conv} via deformation quantization; this leads to resolutions of several open questions and conjectures as we discuss below.

\subsubsection{Lagrangian fibrations}

Let $\CC \to B$ a flat projective family of locally planar integral curves over a connected complex manifold $B$, and let $f: \overline{J}_\CC \to B$ the relative compactified Jacobian fibration which is a projective morphism. We assume that the total space $\overline{J}_\CC$ is smooth.


\begin{thm}\label{thm0.7}
    If $\overline{J}_\CC$ is holomorphic symplectic and $f: \overline{J}_\CC \to B$ is Lagrangian, then it admits a multiplicative decomposition. 
\end{thm}

As an immediate consequence, the cohomology of the total space $\overline{J}_\CC$ of a Lagrangian fibration $f: \overline{J}_\CC \to B$ is a bigraded $\BQ$-algebra splitting the perverse filtration
\[
H^*(\overline{J}_\CC, \BQ) = \bigoplus_{k,d} H^d_{(k)}(\overline{J}_\CC, \BQ), \quad P_i H^d(\overline{J}_\CC, \BQ) = \bigoplus_{k\leq i} H_{(k)}^d(\overline{J}_\CC, \BQ).
\]
As discussed earlier, such a bigraded algebra structure was previously known only for the Hitchin system and compact Lagrangian fibrations; according to Conjecture \ref{main_conj}, such a bigraded algebra structure, we expect it for \emph{any} Lagrangian fibration. Moreover, the sheaf-theoretic statement, to the best of our knowledge, was not established for any Lagrangian fibration with singular fibers.



\subsubsection{Bigraded algebras for planar singularities}
We consider a planar singularity
\[
(\Sigma, 0) \subset (\Delta^2, 0), \quad \Sigma:=\{F(x,y) = 0\},
\]
where $\Delta^2 \subset \BC^2$ is a 2-dimensional polydisk and  $f \in \BC[[x,y]]$ has no multiple factor. Let $\overline{J}_\Sigma$ be the compactified Jacobian associated with the planar singular point $(\Sigma, 0)$; more precisely, if $C$ is an integral rational curve with a single singular point locally modeled on $\Sigma$, then $\overline{J}_{\Sigma}$ is exactly the compactified Jacobian $\overline{J}_C$ parameterizing rank 1 torsion free sheaves on $C$ of degree 0.

Motivated by the Oblomkov--Rasmussen--Shende conjecture \cite{ORS} relating the algebraic geometry of a planar singularity $(\Sigma, 0)$ and topological invariants attached to its associated link, it was proposed in \cite{Sh0} that the cohomology $P_\bullet H^*(\overline{J}_\Sigma, \BQ)$ endowed with the perverse filtration~\cite{MY} is a local analogue of $P_\bullet H^*(M_{\mathrm{Higgs}}, \BQ)$ associated with the Hitchin system; we refer to \cite[Section 2.5]{Shen_CJ} for more discussions. The following theorem establishes a local analogue of the multiplicative decomposition (\ref{Higgs-bigraded}), confirming \cite[Conjecture 2.6]{Shen_CJ}.

\begin{thm}\label{thm0.8}
    For any planar singularity $(\Sigma,0)$, the cohomology of the compactified Jacobian is a bigraded $\BQ$-algebra splitting the perverse filtration:
    \begin{equation}\label{local-bigraded}
    H^*(\overline{J}_\Sigma, \BQ) = \bigoplus_{k,d} H_{(k)}^d(\overline{J}_\Sigma, \BQ), \quad  P_i H^d(\overline{J}_\Sigma, \BQ) = \bigoplus_{k\leq i} H_{(k)}^d(\overline{J}_\Sigma, \BQ).
    \end{equation}
\end{thm}

Theorem \ref{thm0.8} shows that the perverse filtration $P_\bullet H^*(\overline{J}_\Sigma, \BQ)$ behaves like the weight filtration of a mixed Hodge structure of splitting Hodge--Tate type, providing evidence for a local $P=W$ conjecture as predicted in \cite{Sh0}. Furthermore, the multiplicative decomposition (\ref{local-bigraded}) is a powerful tool in studying the geometry of compactified Jacobians. We show that it can be applied to prove: 
\begin{enumerate}
    \item[(i)] the Lefschetz filtration conjecture of Maulik--Yun \cite[Conjecture 2.17]{MY} and the existence of a generalized Beauville decomposition for $\overline{J}_\Sigma$ in the sense of Bae--Maulik--Shen--Yin \cite{BMSY1} (Section \ref{sec5});
    \item[(iii)] the flatness conjecture of Oblomkov--Yun \cite[Conjectures 5.5.1]{OY}, a ``Perverse =  Chern'' identity, and an explicit description of the cohomology ring for the compactified Jacobian associated with a homogeneous singularity enhancing \cite[Conjecture 1.1.7]{OY} (Section \ref{sec6}).
\end{enumerate}

\subsubsection{Varying stability conditions}
We consider a locally planar reduced curve $C$. For any choice of a nondegenerate stability condition $\phi$, \emph{i.e.}, those for which there are no strictly semistable sheaves, there is a (fine) compactified Jacobian $\overline{J}^\phi_C$ parameterizing $\phi$-stable rank 1 torsion free sheaves on $C$. If we vary the nondegenerate stability condition $\phi$, the compactified Jacobians are Calabi-Yau varieties which are all birational to each other, but may be non-homeomorphic topological spaces \cite[Theorem B]{MRV}.

On the other hand, the following theorem shows that all the compactified Jacobians share isomorphic cohomology rings, confirming \cite[Conjecture 0.9]{BMSY2}.

\begin{thm}\label{thm0.9}
    Let $C$ be a locally planar reduced curve. For non-degenerate stability conditions $\phi,\phi'$, there is an isomorphism 
    \[
    H^*(\overline{J}_C^\phi, \BQ) \simeq H^*(\overline{J}_C^{\phi'}, \BQ)
    \]
    of graded $\BQ$-algebras.
\end{thm}

The proof proceeds in two steps. First, it was shown in \cite{BMSY2} that the associated graded with respect to the perverse filtration introduced in \cite{MSV3},
\[
\mathrm{Gr}_\bullet^PH^*(\overline{J}_{C}^\phi, \BQ) =    \bigoplus_{k,d} \mathrm{Gr}_k^PH^d(\overline{J}_{C}^\phi, \BQ),
\]
is a $\phi$-independent bigraded $\BQ$-algebra, which we call the \emph{intrinsic cohomology ring}. Second, we apply Theorem \ref{thm0.6} to show that the degeneration from the singular cohomology ring to the intrinsic cohomology ring
\[
H^*(\overline{J}^\phi_C, \BQ) \rightsquigarrow  \mathrm{Gr}_\bullet^PH^*(\overline{J}_{C}^\phi, \BQ)
\]
is an isomorphism.

\subsection{Acknowledgements}
We are grateful to Victor Ginzburg for sharing us the draft of \cite{BG}, and to Dima Arinkin, Victor Ginzburg, Ivan Loseu, Zheng Xu, Yao Yuan, and Yifan Zhao for helpful discussions.

D.M.~was supported by a Simons Investigator Grant. J.S.~was supported by the NSF grant DMS-2301474. Q.Y.~was supported by the NSFC grants 12625105, 12690011, and the NKRD program of China No.~2025YFA017300.

AI was not used in the preparation of this paper.

\section{Abelian schemes}\label{sec1}

We discuss two proofs of the existence of a multiplicative decomposition for an abelian scheme. Several ideas will be generalized to dualizable abelian fibrations in Section \ref{sec2}.

\subsection{Multiplicative decompositions}
Let $f: A \to B$ be an abelian scheme of relative dimension $g$. Deligne's decomposition theorem gives
\begin{equation}\label{DT_ab}
    Rf_* \BQ_A \simeq \bigoplus_{k=0}^{2g} \CH_{A,(k)}, \quad \CH_{A,(k)}: = \CH^k(Rf_* \BQ_A)[-k],
\end{equation}
where each $\CH_{A,(k)}$ is a shifted local system on $B$.

The following result is well-known; it is a specialization of the main result in \cite{DM}.

\begin{thm}\label{thm1.1}
There is a decomposition \eqref{DT_ab} which is multiplicative.
\end{thm}

We discuss two proofs of Theorem \ref{thm1.1}.

\subsection{Proof via the multiplication by $N$}\label{sec1.2}

The first proof is given in \cite[Section 2.1]{Voi} which uses the group structure.

We first recall the following lemma from \cite[Lemma 2.1]{Voi}.
\begin{lem}\label{lem1.2}
    Consider an endomorphism 
    \[
    D \in \mathrm{End}_{D^b_c(B)}(Rf_* \BQ_A).
    \]
    Assume that
    \[
    \CH^k(D) = \lambda_k \mathrm{Id} \in \mathrm{End}_{D^b_c(B)}\left(  \CH^k(Rf_* \BQ_A) \right)
    \]
    where $\lambda_k \in \BQ$ are pairwise distinct for nonzero $\CH^k(Rf_*\BQ_A)$. Then the operator $D$ induces an isomorphism
    \[
    \bigoplus_{k} \CH^k(Rf_* \BQ_A)[-k]\xrightarrow{\simeq} Rf_*\BQ_A,
    \]
    compatible with the action of $D$ on each side.
\end{lem}

Let $N>1$ be an integer. The ``multiplication by $N$" induces a $B$-morphism $[N]: A \to A$. The endomorphism
\begin{equation}\label{mult_by_N}
[N]^* \in \mathrm{End}_{D^b_c(B)}(Rf_* \BQ_A)
\end{equation}
acts on each cohomology as
\[
[N]^* \CH^k(Rf_* \BQ) = N^k \CH^k(Rf_*\BQ).
\]
Therefore, applying Lemma \ref{lem1.2} to (\ref{mult_by_N}), we obtain a decomposition (\ref{DT_ab}) where each summand $\CH_{A,(k)}$ is an eigenspace with respect to the eigenvalue $N^k$. This implies the multiplicativity.

\subsection{Proof via the dual fibration}\label{sec1.3}

The second proof follows \cite{DM} which relies on the dual abelian scheme $f^\vee: A^\vee \to B$ and the Fourier transforms. We refer to \cite[Section 1]{MSY2} for more detailed discussions. 

Let $\CP$ be the normalized Poincar\'e line bundle on $A\times_B A^\vee$ and let $\CP^{-1}$ be the inverse kernel. The induced convolution kernel
\[
\CK:= \CP^{-1} \circ \Delta^{\mathrm{sm}}_{A/B} \circ (\CP \boxtimes \CP)
\]
satisfies the identity
\[
\CK \simeq \CO_{\Gamma_{\mathrm{mult}}}.
\]
Here $\Delta^{\mathrm{sm}}_{A/B} \subset A^3_B$ is the small diagonal and $\Gamma_{\mathrm{mult}} \subset {A_B^\vee}^3$ is the graph of the multiplication $\mathrm{mult}: A^\vee \times_B A^\vee \to A^\vee$.

We consider the cohomology classes on the relative product $A \times_B A^\vee$:
\[
\mathfrak{F}: = \mathrm{ch}(\CP), \quad \mathfrak{F}^{-1}: = \mathrm{ch}(\CP^{-1}) \cup \mathrm{td}(T_{A\times_B A^\vee/B})
\]
which are the Fourier transforms introduced in \cite{B, DM}. We use $\mathfrak{F}_i, \mathfrak{F}_j^{-1}$ to denote the degrees~$i,j$ parts respectively.

A key property regarding the Fourier transforms is the following \emph{Fourier vanishing}; see \cite[Proposition 1.1]{MSY2}.

\begin{prop}[Fourier vanishing]\label{prop1.3}
For $i+j \neq 2g$, we have 
\[
\mathfrak{F}_j\circ \mathfrak{F}_i^{-1} = 0 \in H^{2i+2j-2g}(A\times_BA, \BQ), \quad \mathfrak{F}^{-1}_j\circ \mathfrak{F}_i = 0 \in H^{2i+2j-2g}(A^\vee\times_BA^\vee, \BQ).
\]
\end{prop}

Using the vanishing, we obtain the explicit orthogonal projectors 
\[
\Pi_k: = \mathfrak{F}_k \circ \mathfrak{F}_{2g-k}^{-1} \in H^{2g}(A\times_B A, \BQ), \quad [\Delta_{A/B}] = \sum_{k=0}^{2g} \Pi_k
\]
which yields a decomposition 
\begin{equation}\label{DT_ab1}
Rf_* \BQ_{A} \simeq \bigoplus_{k=0}^{2g} \CH_{A,(k)}. 
\end{equation}
Similarly, on the dual side the explicit orthogonal projectors
\[
\Pi^\vee_k: = \mathfrak{F}^{-1}_k \circ \mathfrak{F}_{2g-k} \in H^{2g}(A^\vee \times_B A^\vee), \quad [\Delta_{A^\vee/B}] = \sum_{k=0}^{2g} \Pi^\vee_i
\]
yields a decomposition
\begin{equation}\label{DT_ab2}
Rf_* \BQ_{A^\vee} \simeq \bigoplus_{k=0}^{2g} \CH_{A^\vee,(k)}. 
\end{equation}
Furthermore, the Fourier vanishing and the explicit forms of the projectors implies that (\ref{DT_ab1}) and (\ref{DT_ab2}) are \emph{Fourier stable}; we refer to \cite[Theorem 1.3]{MSY2} for the precise statement.

Lastly, we note that the Fourier conjugation of the cup-product is the convolution product
  \[
\begin{tikzcd}
\left(Rf_*\BQ_A[-], \cup\right) \arrow[r, bend left=30, "{\mathfrak{F}^{-1}}"] 
  & \left(Rf^\vee_* \BQ_{A^\vee}[-], \ast\right) \arrow[l, bend left=30, "{\mathfrak{F}}"]
\end{tikzcd}
\]
where the latter is defined by a correspondence induced by a pure degree algebraic cycle
\[
[\Gamma_{\mathrm{mult}}] \in H^{2g}({A_B^\vee}^3, \BQ).
\]
This purity shows that the convolution product $\ast$ is compatible with the decomposition (\ref{DT_ab2}), which implies that the cup-product is compatible with the decomposition (\ref{DT_ab1}). This completes the proof of the multiplicativity.

A key property which was implicitly used in the argument above is that $\CK$ is a trivial line bundle on its support, which implies a purity statement for its total Chern class.  Since the (cohomological) Fourier transforms are naturally induced from the corresponding Fourier--Mukai transforms in the derived categories, convolution purity guarantees the compatibility of the cohomological operators.

We will rephrase this in terms of the Mukai vector of the convolution kernel
\[
v(\CK) = \mathrm{ch}_{{A^\vee_B}^3}^{{A^\vee}^3}  (\CK) \cup \sqrt{\mathrm{td}(T_{{A^\vee}^3})} \in H^{*}_{{{A^\vee_B}^3}}\left({A^\vee}^3, \BQ \right).
\]
Consider the zero section
\[
0: B \hookrightarrow A^\vee
\]
of the abelian scheme $A^\vee \to B$ and define the vector bundle
\[
V: = 0^* T_{A^\vee/B}.
\]
The Mukai vector $v(\CK)$ satisfies the following version of convolution purity:

\begin{lem}[Convolution purity]\label{lem1.4}
    We have
\[    q^* \sqrt{
\frac{\mathrm{td}(T_B)}{\mathrm{td}(V)}} \cup v(\CK) = [\Gamma_{\mathrm{mult}}] \in H^{2g+4\dim B}_{{A_B^\vee}^3}({A^\vee}^3, \BQ).
\]  
where $q: {A^\vee_B}^3 \to B$ is the natural projection.
\end{lem}

The proof follows from a direct Grothendieck--Riemann--Roch calculation 
for the embedding $\Gamma_{\mathrm{mult}} \rightarrow {A^\vee}^4$ combined with the isomorphism
\[
{f^\vee}^* V \simeq T_{A^\vee/B}.
\]
Convolution purity for abelian schemes, stated in Lemma \ref{lem1.4}, is a special case of (\ref{con_purity}); indeed, any invertible class pulled back from $B$ can be realized as $\delta(\eta)$. The reason why we have phrased purity in terms of the Mukai vector and cohomology with supports is that this will be more convenient when working with abelian fibrations with singular fibers.

\subsection{Comparison}
Deninger--Murre \cite{DM} showed that the decomposition (\ref{DT_ab1}) induced by the projectors $\Pi_k$ recovers the eigenspace decomposition of $[N]^*$ for any $N>1$. Therefore, the multiplicative decompositions constructed in Sections \ref{sec1.2} and \ref{sec1.3} coincide.

However, the two constructions are of different flavors.

The construction of Section \ref{sec1.2} starts with an operator
\begin{equation}\label{D}
D \in \mathrm{End}_{D^b_c(B)}(Rf_* \BQ_A);
\end{equation}
after showing that it is semisimple, we get a an eigenspace decomposition. The multiplicativity of the decomposition then follows from the compatibility of $D = [N]^*$ and the cup-product. 

We also note that, for the decomposition induced by (\ref{D}), the orthogonal projectors can be expressed explicitly:
\[
\Pi^D_k: = \frac{\prod_{i\neq k}(D - \lambda_i \mathrm{Id})}{\prod_{i\neq k}(\lambda_k - \lambda_i)} \in \mathrm{End}_{D^b_c(B)}(Rf_* \BQ_A), \quad k=0,1,\cdots, 2g;
\]
see \cite[Proof of Lemma 2.1]{Voi}. They are \emph{a priori} very complicated and are difficult to work with directly.

The construction in Section \ref{sec1.3} starts with writing down the orthogonal projectors directly using the Fourier transforms, where the Fourier vanishing in Proposition \ref{prop1.3} is a crucial input. Once we have these simple projectors, the multiplicativity of the decomposition with respect to the cup-product can be reduced to the convolution purity through the Fourier transforms.

Neither construction above is easy to generalize to abelian fibrations with singular fibers. On the one hand, the singular fibers break down the nice properties of the ``multiplication by $N$". An alternative approach is to use the correspondence given by the closure of the ``multiplication by $N$" graph defined for the smooth locus; see \cite{BFIM} for some work in this direction. But this correspondence fails to be compatible with the cup-product. On the other hand, the Fourier vanishing is difficult to prove. As we observed in \cite{MSY}, the weak Fourier vanishing
\begin{equation}\label{half_FV}
\mathfrak{F}_j\circ \mathfrak{F}_i^{-1} = 0, \quad \mathfrak{F}^{-1}_j\circ \mathfrak{F}_i = 0, \quad i+j < 2g,
\end{equation}
is a geometric consequence of the $\delta$-regularity of the abelian fibration in many examples. But the full Fourier vanishing remains mysterious, and there is no known method to prove it directly.

Our approach in this paper is to combine both perspectives. Combining the weak Fourier vanishing (\ref{half_FV}), the full support theorem for the decomposition theorem $Rf_* \BQ_M$, and convolution purity (see \eqref{con_purity}), we construct an operator 
\[
D \in \mathrm{End}_{D^b_c(B)}(Rf_* \BQ_M)
\]
which satisfies a perverse cohomology version of Lemma \ref{lem1.2} (see Lemma \ref{lem2.5}). Furthermore, this operator acts by derivations, which establishes a multiplicative decomposition.

\subsection{Families of complex tori}\label{sec1.5}
Since in this paper we mainly work in the complex analytic setting, we conclude section \ref{sec2} by discussing briefly that how to extend the proofs of Theorem \ref{thm1.1} to families of complex tori.

For a complex manifold $B$, let $f: A \to B$ be a holomorphic family of dimension $g$ complex tori. Parallel to the case of abelian schemes, there is a dual family $f^\vee: A^\vee \to B$, endowed with the normalized Poincar\'e line bundle $\CP$ and its inverse kernel $\CP^{-1}$. The normalized Poincar\'e bundle was constructed in \cite{BGHJ}; the argument of \cite{Liu} shows that they satisfy the desired properties as in the abelian scheme case, including the Fourier--Mukai equivalence for the bounded derived category of (analytic) coherent sheaves and the compatibility with the ``multiplication by $N$'' map
\begin{equation}\label{P_vs_N}
\left([N] \times \mathrm{Id}\right)^* \CP \simeq \CP^{\otimes N} \simeq  \left( \mathrm{Id} \times [N]\right)^* \CP;
\end{equation}
see \cite[Sections 5 and 6]{Liu}.

Therefore, both proofs in Sections \ref{sec1.2} and \ref{sec1.3} can be generalized to construct a multiplicative decomposition for $f: A\to B$.

\section{Dualizable abelian fibrations}\label{sec2}

In this section, we review the notion of dualizable abelian fibration introduced in \cite{MSY}, where our exposition here mainly follows \cite{MSY2}. The applications in the local cases (\emph{e.g.}~Theorems \ref{thm0.8} and \ref{thm0.9}) require an extension of the theory to the complex analytic setting. We complete this section with a proof of Theorem \ref{thm0.6}.

Throughout Section \ref{sec2}, we assume that all spaces are complex analytic. For a complex analytic space $(X,\mathcal O_X)$, we denote by $D^b\mathrm{Coh}(X)$ the full triangulated subcategory of the derived category of $\mathcal O_X$-modules consisting of complexes with only finitely many nonzero cohomology sheaves, all of which are coherent.

\subsection{Dualizable abelian fibrations} \label{sec2.1}
We say that $f: M\to B$ is an \emph{abelian fibration} of relative dimension~$g$, if
\begin{enumerate}
    \item[(i)] $M, B$ are smooth,
    \item[(ii)] $f$ is proper, flat, and K\"ahler, and
    \item[(iii)] there is a dense, Zariski-open subset $U \subset B$ over which $f_U: M_U \to U$ is a holomorphic familie of complex tori with relative dimension $g$.
\end{enumerate}

In the following, we list the axioms for an abelian fibration of relative dimension $g$ to be \emph{dualizable} following \cite[Section 2]{MSY2}. 
\medskip

\noindent {\bf Axiom A: Dual abelian fibration exists.} There exists an abelian fibration
\[
f^\vee: M^\vee \to B
\]
such that there is a dense, Zariski-open subset $U \subset B$ over which we have a dual family (in the sense of Section \ref{sec1.5}): 
\begin{equation}\label{dual_U}
\begin{tikzcd}
M_U \arrow[dr, "f_U"'] & & M_U^\vee \arrow[dl, "f_U^\vee"] \\
& U &.
\end{tikzcd}
\end{equation}

\medskip

\noindent {\bf Axiom B: Full support.} Every perverse cohomology sheaf of either $Rf_* \BQ_M$ or $Rf^\vee_* \BQ_{M^\vee}$ is given by the intermediate extension of a local system on an analytic Zariski open subset of $B$.

\begin{rmk}
In the algebraic setting of \cite{MSY2}, we required that every (shifted) simple perverse sheaf that appears in the decomposition theorem for either $Rf_* \BQ_M$ or $Rf^\vee_* \BQ_{M^\vee}$ has support~$B$. In the analytic setting, the decomposition theorem (\ref{DT}) still holds but the perverse cohomology sheaves may fail to be semisimple. Therefore we need to use the version above to modify slightly the full support axiom in \cite{MSY2}.
\end{rmk}
\medskip

\noindent {\bf Axiom C: Poincar\'e line bundle extends.} By Axiom A, we have the normalized Poincar\'e line bundle $\CP_U$ over $M^\vee_U \times_U M_U$.
We require that there is an extension 
\[
\CP \in D^b\mathrm{Coh}\left( M^\vee \times_B M \right)
\]
of the Poincar\'e line bundle, such that there exists $\CP^{-1} \in D^b\mathrm{Coh}(M \times_B M^\vee)$ with 
\[
\CP^{-1}\circ\CP\simeq \CO_{\Delta_{M^\vee/B}}, \quad \CP \circ \CP^{-1} \simeq \CO_{\Delta_{M/B}}.
\]
Here $\circ$ stands for the composition of the Fourier--Mukai kernels.

In other words, Axiom C asserts that the Fourier--Mukai duality for (\ref{dual_U}) extends over $B$.
\medskip

\noindent {\bf Axiom C+: Poincar\'e line bundle extends nicely.} The objects 
\begin{equation}\label{multi_N}
\CP^{-1}\circ \CP^{\otimes N} \in D\mathrm{Coh}(M^\vee \times_B M^\vee), \quad \CP ^{\otimes N}\circ \CP^{-1} \in D\mathrm{Coh}(M \times_B M)
\end{equation}
are supported in codimension $g$ on $M^\vee \times_B M^\vee$ and $M\times_B M$ respectively for infinitely many integers $N\geq 1$.

Axiom C+ can be viewed as the “poor man’s substitute”  of the compatibility (\ref{P_vs_N}) of the Poincar\'e line bundle and the ``multiplication by $N$" map. See also \cite[Remark 2.4]{MSY2}.

\medskip

\noindent {\bf Axiom D: Convolution extends nicely.} Let $\Delta^{\mathrm{sm}}_{M/B}$ be the relative small diagonal in $M\times_B M \times_B M$. Then the object
\begin{equation}\label{con_kernel}
\CK: = \CP^{-1}\circ \CO_{\Delta^{\mathrm{sm}}_{M/B}}\circ \left( \CP \boxtimes \CP \right) \in D^b\mathrm{Coh}(M^\vee \times_B M^\vee \times_B M^\vee)
\end{equation}
is supported in codimension $g$.


\begin{defn}[Dualizable abelian fibration]
    We say that $f: M \to B$ is a dualizable abelian fibration of relative dimen\-sion~$g$, if it is an abelian fibration of relative dimension $g$ satisfying Axioms A, B, C, C+,~D.
\end{defn}

We refer to the remarks in \cite[Section 2.2]{MSY2} for explaining the motivation of the axioms above. A main result of \cite{MSY} is Theorem \ref{thm_filtration}, which shows that a dualizable abelian fibration has multiplicative perverse truncation functors. We review the proof in the next section.

\subsection{Proof of Theorem \ref{thm_filtration}}\label{sec2.2}
We sketch the proof of Theorem \ref{thm_filtration}, following \cite[Proof of Theorem 2.6]{MSY}. While \cite{MSY} makes extensive use of the language of relative Chow motives, we work in the complex analytic setting and formulate the argument in sheaf-theoretic terms. The underlying ideas remain identical.

\medskip
\noindent {\bf Step 0. Borel--Moore correspondences.} For proper morphisms $f_i: X_i \to B$ of connected complex manifolds, we define the space of Borel--Moore correspondences of degree $r$ by
\[
\mathrm{Corr}_{B, \mathrm{BM}}^r\left(X_1, X_2\right): = H^{\mathrm{BM}}_{2\dim X_2- 2r}\left(X_1 \times_B X_2, \BQ \right);
\]
this can be further identified with 
\begin{equation}\label{hom_1}
\mathrm{Hom}_{D^b_c(B)}\left(Rf_{1*}\BQ, Rf_{2*} \BQ[2r] \right)
\end{equation}
by \cite[Lemma 2.15]{CH}. For correspondences
\[
\Gamma \in \mathrm{Corr}_{B, \mathrm{BM}}^r\left(X_1, X_2\right), \quad \Gamma' \in \mathrm{Corr}_{B, \mathrm{BM}}^s\left(X_2, X_3\right),
\]
the composition is defined to be 
\[
\Gamma'\circ \Gamma : = p_{13*}\Delta^!_{X_2} \left( \Gamma \times \Gamma' \right) \in  \mathrm{Corr}_{B, \mathrm{BM}}^{r+s}\left(X_1, X_3\right)
\]
where $\Delta^!_2$ is the refined Gysin pullback along the factor $X_2$, and $p_{13}: X_1\times_B X_2\times_B X_3 \to X_1\times_B X_3$ is the natural projection. This is matched with the natural composition defined via~(\ref{hom_1}).

Similarly, we consider the binary Borel--Moore correspondences
\[
\mathrm{Corr}_{B, \mathrm{BM}}^r(X_1,X_2; X_3):= H^{\mathrm{BM}}_{2\dim X_3 -2r}\left( X_1\times_B X_2 \times_B X_3, \BQ \right)
\]
which is further identified via the K\"unneth with
\[
\mathrm{Hom}_{D^b_c(B)}\left(Rf_{1*} \BQ_{X_1} \otimes Rf_{2*} \BQ_{X_2}, Rf_{3*} \BQ_{X_3}[2r] \right).
\]

The Chow versions of these operations were described in \cite[Section 2]{MSY}; the Borel--Moore version share parallel properties.

\medskip
\noindent {\bf Step 1. Fourier transforms.} Now we consider $f: M\to B$ and $f^\vee: M^\vee \to B$. We use the objects $\CP, \CP^{-1}$ of Axiom C to construct Fourier correspondences. Define the Fourier correspondences $\mathfrak{F}, \mathfrak{F}^{-1}$ using exactly the same formula as \cite[(24) and (26)]{MSY}. We note that the Fourier correspondences were defined via the $\tau$-class taking value in the Chow group in the algebraic setting of \cite{MSY}. The $\tau$-class is extended to the complex analytic setting, with values in Borel--Moore homology, and  satisfies parallel properties as in the algebraic setting; see \cite[Section 2]{Toma}.

The Fourier correspondences are of mixed degrees, and we write
\[
\mathfrak{F} = \sum_i \mathfrak{F}_i, \quad \mathfrak{F}^{-1}: = \sum_i \mathfrak{F}^{-1}_i
\]
where 
\[
 \quad \mathfrak{F}_i \in \mathrm{Corr}_{B, \mathrm{BM}}^{i-g}(M^\vee, M ), \quad \mathfrak{F}^{-1}_j \in \mathrm{Corr}_{B, \mathrm{BM}}^{j-g}(M, M^\vee ).
\]

\medskip
\noindent {\bf Step 2. Weak Fourier vanishing.} Axiom C+ implies the \emph{weak Fourier vanishing}
\[
\mathfrak{F}^{-1}_i \circ \mathfrak{F}_j =0 \in  \mathrm{Corr}_{B, \mathrm{BM}}^{i+j-2g}(M, M )
\]
for $i+j < 2g$.

The proof is identical to that in \cite[Section 3.5]{MSY}. The argument relies on the compatibility of the localized Chern character and the Adams operations, \emph{i.e.}~\cite[(56)]{MSY}, which holds in the complex analytic setting for the Borel--Moore homology.

\medskip
\noindent {\bf Step 3. Perverse truncation functors.} This is a crucial step where we realize the perverse truncation functor
\[
{^\mathfrak{p}}\tau_{\leq \dim B + k} \in \mathrm{End}_{D^b_c(B)}(Rf_* \BQ_M )
\]
as a Borel--Moore correspondence expressed in terms of the Fourier transforms. More precisely, we write
\[
\mathfrak{p}_k: = \sum_{i\leq k} \mathfrak{F}_i \circ \mathfrak{F}_{2g-i}^{-1} \in \mathrm{Corr}_{B, \mathrm{BM}}^{0}(M, M )
\]
and
\[
\mathfrak{q}_{k+1}:= [\Delta_{M/B}] - \mathfrak{p}_k = \sum_{i\geq k+1} \mathfrak{F}_i \circ \mathfrak{F}_{2g-i}^{-1} \in   \mathrm{Corr}_{B, \mathrm{BM}}^{0}(M, M ).
\]
They induce 
\[
\mathfrak{p}_k, \mathfrak{q}_{k+1} \in \mathrm{End}_{D^b_c(B)}(Rf_* \BQ_M )
\]
which satisfy
\[
\mathfrak{p}^2_k = \mathfrak{p}_k, \quad \mathfrak{q}^2_{k+1} = \mathfrak{q}_{k+1}, \quad \mathfrak{p}_k\circ \mathfrak{q}_{k+1} = \mathfrak{q}_{k+1}\circ \mathfrak{p}_k = 0.
\]
These properties are formal consequences of the weak Fourier vanishing in Step 2; see \cite[Section 2.5.1]{MSY}.

The definition of $\CP, \CP^{-1}$ combined with Axiom B then implies that 
\[
\mathfrak{p}_k = {^\mathfrak{p}}\tau_{\leq \dim B + k} \in \mathrm{End}_{D^b_c(B)}(Rf_* \BQ_M );
\]
see \cite[Section 2.5.2]{MSY}.

\medskip
\noindent {\bf Step 4. The convolution class.}  We define the \emph{convolution} class to be
\begin{equation*}
\mathfrak{C} := \mathrm{td}(-q^{\vee*}_{12}T_{M^\vee \times_B M^\vee}) \cap \tau(\CK) \in H^{\mathrm{BM}}_*({M_B^\vee}^3, \BQ)
\end{equation*}
where $q^\vee_{12}: {M_B^\vee}^3 \to {M_B^\vee}^2$ is the projection to the first two factors. By the definition of the convolution kernel (\ref{con_kernel}) and Grothendieck--Riemann--Roch, the convolution class and the cup-product are Fourier-conjugate:
\begin{equation}\label{cup_vs_conv}
[\Delta^{\mathrm{sm}}_{M/B}] = \mathfrak{F} \circ \mathfrak{C} \circ \left(\mathfrak{F}^{-1} \times \mathfrak{F}^{-1} \right);
\end{equation}
see \cite[Lemma 2.8]{MSY}.

The dimension bound in Axiom D implies that 
\begin{equation}\label{C_lower_bound}
\mathfrak{C} \in \mathrm{Corr}_{B, \mathrm{BM}}^{\geq -2g}(M^\vee,M^\vee; M^\vee).
\end{equation}

\noindent {\bf Step 5. Multiplicativity.} The multiplicativity of the perverse truncation functor (\ref{filtration_mult}) is a formal consequence of the weak Fourier vanishing (Step 2) and the lower bound of the convolution correspondence (\ref{C_lower_bound}) (Step 4).

More precisely, (\ref{filtration_mult}) is equivalent to the following identity in the Borel--Moore homology:
\[
\mathfrak{q}_{k+\ell+1} \circ [\Delta^{\mathrm{sm}}_{M/B}] \circ \left( \mathfrak{p}_k \times \mathfrak{p}_\ell \right) = 0, \quad \forall k, \ell \in \BZ.
\]
On the one hand, the correspondence in the left-hand side is of degree 0 by a direct calculation. On the other hand, we plug in (\ref{cup_vs_conv}); the weak Fourier vanishing and (\ref{C_lower_bound}) implies that this correspondence has to be of degree $\geq 1$. Combining these two facts shows the desired vanishing. A detailed presentation of this argument is given in \cite[Section 2.5.3]{MSY}.
\qed

\begin{rmk}
    Comparing to the theory of Fourier transforms for abelian schemes, there are two key differences: 
    \begin{enumerate}
        \item[(i)]  The quadratic correspondences $\Pi_i: = \mathfrak{F}_i \circ \mathfrak{F}_{2g-i}^{-1}$ are no longer orthogonal projectors. Nevertheless, they still characterize the perverse truncation functor
    \[
    {^\mathfrak{p}}\tau_{\leq \dim B + k} = \sum_{i\leq k} \Pi_i \in \mathrm{End}_{D^b_c(B)}(Rf_* \BQ_M ).
    \]
    \item[(ii)] Convolution purity (Lemma \ref{lem1.4}) is replaced by a weaker degree lower bound for the convolution class (\ref{C_lower_bound}).
    \end{enumerate}    
\end{rmk}

As we see above, the proof of Theorem \ref{thm_filtration} relies on \emph{all the axioms} of dualizable abelian fibrations. However, a surprising phenomenon is that, if convolution purity holds for $f: M\to B$ and $f^\vee: M^\vee \to B$, then Axioms A, B, C are sufficient to construct a multiplicative \emph{decomposition} in $D^b_c(B)$. This greatly simplifies the theory of dualizable abelian fibration under the convolution purity assumption.

In Sections \ref{sec2.3} and \ref{sec2.4}, we prove the following stronger version of Theorem \ref{thm0.6}.

\begin{thm}\label{thm2.4}
If an abelian fibration $f: M \to B$ satisfies Axioms A, B, C, and convolution purity, then it admits a multiplicative decomposition.
\end{thm}

\subsection{Grading operator on cohomology}\label{sec2.3}

For abelian schemes, the operators
\[
\Pi_k: = \mathfrak{F}_k \circ \mathfrak{F}_{2g-k}^{-1} \in \mathrm{End}_{D^b_c(B)}(Rf_* \BQ_A)
\]
form orthogonal projectors. Therefore, the eigenspace decomposition with respect to the ``multiplication by $N$" can also be achieved as the eigenspace decomposition with respect to 
\[
D : = \sum_{k} k \Pi_k.
\]

We first explain here that, if the dualizable abelian fibration
\[
\begin{tikzcd}
M \arrow[dr, "f"'] & & M^\vee \arrow[dl, "f^\vee"] \\
& B &
\end{tikzcd}
\]
satisfies the convolution purity of Definition \ref{def_0.4}, then the same operator $D$ can realize a multiplicative decomposition 
\[
H^*(M, \BQ) = \bigoplus_{k,d} H^d_{(k)}(M, \BQ), \quad P_i H^d(M, \BQ) = \bigoplus_{k\leq i} H^d_{(k)}(M, \BQ)
\]
splitting the perverse filtration associated with $f: M \to B$, even without knowing that~$\Pi_k$ form orthogonal projectors. Moreover, this can be  achieved without Axiom C+ which is responsible for the weak Fourier vanishing. In the next section, we lift this proof sheaf-theoretically over the base $B$.

First, we assume that the \emph{stronger} convolution purity
\begin{equation}\label{C_purity}
\mathfrak{C} \in \mathrm{Corr}_{B, \mathrm{BM}}^{ -2g}(M^\vee,M^\vee; M^\vee)
\end{equation}
holds. Note that (\ref{C_purity}) is a special case of (\ref{con_purity}); more precisely, by Grothendieck--Riemann--Roch we have
\begin{equation}\label{C_todd}
\mathrm{PD}\left(\mathfrak{C} \right) = \delta\left( \frac{ {f^\vee}^* \mathrm{td}(T_B)}{ \sqrt{\mathrm{td}(T_{M^\vee})}} \right)\cup v(\CK)
\end{equation}
where $\mathrm{PD}$ is the Poincar\'e duality isomorphism  $\mathrm{PD}:H^\mathrm{BM}_*({M_B^\vee}^3, \BQ) = H^*_{{M_B^\vee}^3}({M^\vee}^3, \BQ)$. We will explain later in Remark \ref{rmk2.4} that we can always reduce to this case without loss of generality.

We consider the standard grading operator
\[
h \in  \mathrm{End}(H^*(M, \BQ)), \quad h^\vee \in \mathrm{End}(H^*(M^\vee, \BQ)), \quad  h, h^\vee|_{H^k} = k \mathrm{Id}.
\]
The purity (\ref{C_purity}) implies that the operator 
\[
2g \mathrm{Id} - h^\vee \in \mathrm{End}(H^*(M^\vee, \BQ))
\]
is a derivation with respect to the convolution product 
\[
\ast:  H^*(M^\vee, \BQ) \times H^*(M^\vee, \BQ) \to H^*(M^\vee, \BQ)
\]
induced by the correspondence $\mathfrak{C}$.

By definition, the Fourier transforms $\mathfrak{F}, \mathfrak{F}^{-1}$ conjugate the cup-product on $M$ and the convolution product on $M^\vee$:
\[
\begin{tikzcd}
\left(H^*(M, \BQ),\cup \right) \arrow[r, bend left=30, "{\mathfrak{F}^{-1}}"] 
  & \left( H^*(M^\vee, \BQ), \ast \right). \arrow[l, bend left=30, "{\mathfrak{F}}"]
\end{tikzcd}
\]
Therefore the operator 
\begin{equation}\label{derivation1}
\mathfrak{F}\circ (2g \mathrm{Id} - h^\vee) \circ \mathfrak{F}^{-1} \in \mathrm{End}(H^*(M, \BQ))
\end{equation}
is a derivation with respect to the cup-product. 

We write
\[
D^{\mathrm{mix}}:= \left(\sum_k k \mathfrak{F}_k \right) \circ \mathfrak{F}^{-1},
\]
whose degree 0 part recovers $D= \sum_k k \Pi_k$. By a direct calculation we have
   \[D^{\mathrm{mix}} = 
   \frac{1}{2} \left(
   \mathfrak{F} \circ (2g \mathrm{Id} - h^\vee) \circ \mathfrak{F}^{-1} + h \right) 
   \]
which is clearly a derivation with respect to the cup-product. Therefore $D = [D^{\mathrm{mix}}]_0$ is also a derivation. 

We have proven that the operator $D$ acts on $H^*(M, \BQ)$ by derivations. However, we still need to show that $D$ is semisimple and its eigenspaces split the perverse filtration. Axiom B, which we haven't used yet, is exactly the geometric input which guarantees these two missing ingredients.

Indeed, the proof of Lemma \ref{lem2.5} below (see (\ref{upper_tr}) and (\ref{prod_formula}) shows
\begin{equation}\label{extra_1}
(D- k \mathrm{Id}) P_k H^*(M, \BQ) \subset P_{k-1} H^*(M, \BQ)
\end{equation}
and its consequence
\begin{equation}\label{extra_2}
\prod_{k=0}^{2g} (D- k \mathrm{Id} ) = 0 \in \mathrm{End}(H^*(M, \BQ)).
\end{equation}
We note that both identity (\ref{extra_1}) and (\ref{extra_2}) rely on Axiom B, which is used to verify the assumption of Lemma \ref{lem2.5} with $\lambda_k = k$.

By (\ref{extra_2}), we have the semisimplicity of $D$. The corresponding eigenspace decomposition splits the perverse filtration by (\ref{extra_1}). Finally, the eigenspace decomposition is multiplicative with respect to the cup-product since $D$ acts by derivations. \qed

\begin{rmk}\label{rmk2.4}
    Assume that we only have the weaker convolution purity (\ref{con_purity}) with respect to some even invertible class $\eta \in H^*(M^\vee, \BQ)$, then we set
    \begin{equation} \label{eq:etatilde}
    \widetilde{\eta}: = \eta \cup \frac{\sqrt{\mathrm{td}(T_{M^\vee})}}{ {f^\vee}^* \mathrm{td}(T_B) } \in 1+ \bigoplus_{i>0}H^{2i}(M^\vee, \BQ)
    \end{equation}
    where the second factor comes from the Todd contribution of (\ref{C_todd}). Let $\widetilde{\eta}^{-1}$ be its inverse, \emph{i.e.},
    \[
    \widetilde{\eta}^{-1} \in  1+ \bigoplus_{i>0}H^{2i}(M^\vee, \BQ), \quad 
    \widetilde{\eta}\cup \widetilde{\eta}^{-1} = 1.
    \]
    We modify the Fourier transforms as 
    \[
    \widetilde{\mathfrak{F}}:= \mathfrak{F} \cup q^*_{M^\vee} \widetilde{\eta}, \quad  \widetilde{\mathfrak{F}}^{-1}:= \mathfrak{F}^{-1} \cup q^*_{M^\vee} \widetilde{\eta}^{-1}
    \]
    with $q_{M^\vee}: M^\vee\times_B M \simeq M \times_B M^\vee\to M^\vee$ the natural projection. The modified Fourier transform conjugate the cup-product for $M$ with the (modified) convolution product induced~by 
    \[
    \widetilde{\mathfrak{C}} =  \mathrm{PD}^{-1}\left(\delta({\eta}) \cup v(\CK) \right) \in H^{\mathrm{BM}}_*( {M_B^\vee}^3, \BQ).
    \]
    Therefore, assuming the purity for $\widetilde{\mathfrak{C}}$, the same argument as above applied to the modified Fourier package $(\widetilde{\mathfrak{F}}, \widetilde{\mathfrak{F}}^{-1}, \mathfrak{C})$ gives the desired bigrading structure which splits the perverse filtration.
\end{rmk}

\subsection{Proof of Theorem \ref{thm0.6}}\label{sec2.4}

We prove Theorem \ref{thm2.4}, which is the stronger version of Theorem \ref{thm0.6}.

Consider the dualizable abelian fibration
\[
\begin{tikzcd}
M \arrow[dr, "f"'] & & M^\vee \arrow[dl, "f^\vee"] \\
& B &
\end{tikzcd}
\]
where we only need Axioms A, B, C. The decomposition theorem associated with $f: M\to B$ reads
\[
Rf_* \BQ_M \simeq \bigoplus_{k} \CH_{M,(k)}.
\]
Contrary to the algebraic case, the $\BQ$-vector space of endomorphisms
\[
\mathrm{End}_{D^b_c(B)}(Rf_* \BQ_M)
\]
may fail to be finite-dimensional. For example, this can happen if $f$ is the blowup map of $\BC^2$ at all the integral points $\BZ^2 \subset \BC^2$. Therefore, we need the following version which removes the finiteness assumption of \cite[Lemma 2.1]{Voi}.

\begin{lem}\label{lem2.5}
     Consider an endomorphism  $D \in \mathrm{End}_{D^b_c(B)}(Rf_* \BQ_M)$ which induces 
    \[
    D_{(k)} \in \mathrm{End}_{D^b_c(B)}(\CH_{M,(k)}).
    \]
    \begin{enumerate}
        \item[(i)]  Assume that $D_{(k)} = \lambda_k \mathrm{Id}$ where $\lambda_k \in \BQ$ are pairwise distinct for nonzero $\CH_{M,(k)}$. Then~$D$ induces an isomorphism 
    \begin{equation}\label{D_induced}
    \bigoplus_{k} \CH_{M,(k)} \xrightarrow{\simeq} Rf_*\BQ_M
    \end{equation}
    which is compatible with the induced $D$-actions on both sides.
    \item[(ii)] Furthermore, if $\lambda_k = k$ and $D$ acts by derivations with respect to the cup-product, \emph{i.e.},
    \[ D\circ [\Delta^{\mathrm{sm}}_{M/B}] = [\Delta^{\mathrm{sm}}_{M/B}] \circ \left( D\times \mathrm{Id} \right) + [\Delta^{\mathrm{sm}}_{M/B}] \circ \left(  \mathrm{Id} \times D \right) \in \mathrm{Corr}^0_B(M,M;M), 
    \]
    then the decomposition \eqref{D_induced} is multiplicative. 
    \end{enumerate}
\end{lem}

\begin{proof}
(i) follows essentially from \cite[Lemma 2.1]{Voi}. Although it was assumed there that $\mathrm{End}_{D^b_c(B)}(Rf_* \BQ_M)$ is finite-dimensional, the exact argument works without this assumption. For the reader's convenience, we recall the argument as follows.

We first show that the induced actions of the operator $D$ on the perverse truncations satisfy
\begin{equation}\label{upper_tr}
D - \lambda_k \mathrm{Id}: {^\Fp}\tau_{\leq k + \dim B}(Rf_*\BQ_{M}) \to {^\Fp}\tau_{\leq k-1 + \dim B}(Rf_*\BQ_{M}),
\end{equation}
which, after taking the global cohomology, implies
\[
\left(D- \lambda_k \mathrm{Id}\right) P_k H^*(M, \BQ) \subset P_{k-1} H^*(M, \BQ).
\]

To see (\ref{upper_tr}), we consider the exact triangle
\begin{equation}\label{ET}
{^\Fp}\tau_{\leq k-1 + \dim B}(Rf_*\BQ_{M}) \to   {^\Fp}\tau_{\leq k + \dim B}(Rf_*\BQ_{M}) \xrightarrow{\nu} \CH_{M,(k)} \to.
\end{equation}
The assumption $D_{(k)} = \lambda_k \mathrm{Id}$ combined with the identity $\nu\circ D = D_{(k)} \circ \nu$ shows that the composition
\[
\nu\circ (D-\lambda_k \mathrm{Id}):
{^\Fp}\tau_{\leq k + \dim B}(Rf_*\BQ_{M}) \xrightarrow{D-\lambda_k \mathrm{Id}}
{^\Fp}\tau_{\leq k + \dim B}(Rf_*\BQ_{M}) \xrightarrow{\nu} \CH_{M,(k)}, 
\]
vanishes. The exact triangle (\ref{ET}) then implies (\ref{upper_tr}), which further shows
\begin{equation}\label{prod_formula}
\prod_{i} (D- \lambda_i \mathrm{Id}) =0 \in \mathrm{End}_{D^b_c(B)}(Rf_* \BQ_M);
\end{equation}
this reaches (2.15) in the proof of \cite[Lemma 2.15]{Voi}.

After (\ref{prod_formula}) the author used linear algebra for finite-dimensional vector spaces to deduce the diagonalizability of $D$. However, as already stated in the proof of \cite[Lemma 2.1]{Voi}, one knows directly from (\ref{prod_formula}) that
\[
\Pi^D_k: = \frac{\prod_{i\neq k}(D - \lambda_i \mathrm{Id})}{\prod_{i\neq k}(\lambda_k - \lambda_i)} \in \mathrm{End}_{D^b_c(B)}(Rf_* \BQ_M), \quad k=0,1,\cdots, 2g
\]
form orthogonal projectors:
\[
\Pi^D_i\circ \Pi^D_i = \Pi^D_i, \quad \Pi^D_i\circ \Pi^D_j = 0, ~i\neq j,\quad \sum_{i} \Pi^D_i = \mathrm{Id}.
\]
They induce a desired decomposition.

Now we prove (ii). Since the decomposition is induced by the projectors $\Pi^D_k$, it suffices to show that 
\begin{equation}\label{mult2}
\Pi^D_{k} \circ [\Delta^{\mathrm{sm}}_{M/B}] \circ \left( \Pi^D_i \times \Pi^D_j \right) =0, \quad i+j \neq k.
\end{equation}
By the construction of the projectors we have 
\[
D \circ \Pi^D_k = \Pi^D_k \circ D = k \Pi_k.
\]
Therefore the left-hand side of (\ref{mult2}) can be written as
\begin{align*}
    \Pi^D_{k} \circ [\Delta^{\mathrm{sm}}_{M/B}]  \circ \left( \Pi^D_i \times \Pi^D_j \right)  &= \frac{1}{k}  (k\Pi^D_k) \circ [\Delta^{\mathrm{sm}}_{M/B}]\circ \left( \Pi^D_i \times \Pi^D_j \right) \\
    & = \frac{1}{k}  \Pi^D_k \circ \left(D \circ [\Delta^{\mathrm{sm}}_{M/B}] \right)  \circ \left( \Pi^D_i \times \Pi^D_j \right)\\
    &=  \frac{1}{k}  \Pi^D_k \circ \left(  [\Delta^{\mathrm{sm}}_{M/B}] \circ \left( D\times \mathrm{Id} \right) + [\Delta^{\mathrm{sm}}_{M/B}] \circ \left(  \mathrm{Id} \times D \right) \right)  \circ \left( \Pi^D_i \times \Pi^D_j \right)\\
    &= \frac{i+j}{k} \Pi^D_{k} \circ [\Delta^{\mathrm{sm}}_{M/B}]  \circ \left( \Pi^D_i \times \Pi^D_j \right). 
\end{align*}
Here we used that $D$ acts by derivation in the third equation. Since $i+j\neq k$, we must have the vanishing (\ref{mult2}). This completes the proof.
\end{proof}

We now complete the proof of Theorem \ref{thm0.6}. In view of Remark \ref{rmk2.4}, we can assume the stronger convolution purity (\ref{C_purity}). For the rest of Section \ref{sec2.4}, we set 
\[
D = \sum_k k \mathfrak{F}_k \circ \mathfrak{F}_{2g-k}^{-1}.
\]


\medskip
\noindent {\bf Step 1. Cup-product and convolution product.} We write the conjugation between the cup-product on $M$ and the convolution product on $M^\vee$:
\[
[\Delta^{\mathrm{sm}}_{M/B}] = \mathfrak{F} \circ \mathfrak{C} \circ \left(\mathfrak{F}^{-1} \times \mathfrak{F}^{-1} \right).
\]
Equivalently, we have
\[
\mathfrak{F}\circ \mathfrak{C} =  [\Delta^{\mathrm{sm}}_{M/B}] \circ \left(\mathfrak{F} \times \mathfrak{F} \right).
\]
Since the correspondence $\mathfrak{C}$ has pure degree $-2g$, the degree $k-2g$ part of the left-hand side~is
\[
\mathfrak{F}_k \circ \mathfrak{C};
\]
the corresponding term on the right-hand side reads
\[
\sum_{i+j=k}  [\Delta^{\mathrm{sm}}_{M/B}] \circ \left(\mathfrak{F}_i \times \mathfrak{F}_j \right).
\]
In conclusion, we have
\begin{equation}\label{FC}
\mathfrak{F}_k \circ \mathfrak{C} = \sum_{i+j=k}  [\Delta^{\mathrm{sm}}_{M/B}] \circ \left(\mathfrak{F}_i \times \mathfrak{F}_j \right).
\end{equation}

\medskip
\noindent {\bf Step 2. The operator $D^{\mathrm{mix}}$.} Recall the operator 
\[
D^{\mathrm{mix}}= \left(\sum_k k \mathfrak{F}_k \right) \circ \mathfrak{F}^{-1}
\]
from Section \ref{sec2.3}. We write the weighted Fourier operator
\[
\CW:= \sum_k k \mathfrak{F}_k , \quad  \quad D^{\mathrm{mix}} = \CW \circ \mathfrak{F}^{-1}.
\]

Multiplying (\ref{FC}) by $k$ and suming over $k$, we obtain that
\begin{align*}
    \CW\circ \mathfrak{C} & = \sum_{i,j} (i+j)[\Delta^{\mathrm{sm}}_{M/B}] \circ \left(\mathfrak{F}_i \times \mathfrak{F}_j \right)\\
    & = \sum_{i,j} [\Delta^{\mathrm{sm}}_{M/B}] \circ \left(i\mathfrak{F}_i \times \mathfrak{F}_j \right)+ \sum_{i,j} [\Delta^{\mathrm{sm}}_{M/B}] \circ \left(\mathfrak{F}_i \times j\mathfrak{F}_j \right) \\
    & = [\Delta^{\mathrm{sm}}_{M/B}]\circ \left( \CW \times \FF + \FF \times \CW\right)
\end{align*}
Composing this identity with $\mathfrak{F}^{-1}\times \mathfrak{F}^{-1}$, we conclude that 
\[
\CW\circ \mathfrak{C}\circ (\mathfrak{F}^{-1}\times \mathfrak{F}^{-1}) =  [\Delta^{\mathrm{sm}}_{M/B}]\circ \left( D^{\mathrm{mix}}\times \mathrm{Id} + \mathrm{Id} \times D^{\mathrm{mix}}\right).
\]
Finally, using once again the conjugation between cup and convolution, the left-hand side is $D^{\mathrm{mix}}\circ [\Delta^{\mathrm{sm}}_{M/B}]$; in particular, the operator $D^{\mathrm{mix}}$ acts by derivations.

\medskip
\noindent {\bf Step 3. The operator $D$.} We conclude that the operator 
\[
D = \sum_k k \mathfrak{F}_k \circ \mathfrak{F}_{2g-k}^{-1} = [D^{\mathrm{mix}}]_0
\]
acts by derivations by considering the degree 0 part of $D^{\mathrm{mix}}$.

\medskip
\noindent {\bf Step 4. Support theorem.}
We have already shown that $D$ acts by derivations. In view of Lemma \ref{lem2.5}, it remains to show that $D$ acts on $\CH_{M,(k)}$ with pairwise distinct eigenvalues. 

By Axiom A, there exists an open subset $U\subset B$ over which $M_U, M^\vee_U$ are dual abelian spaces. By the discussion in Section \ref{sec1}, we know that, after restricting to $U$, the $\CH_{M,(k)}$ are local systems and~$D$ acts as $k\mathrm{Id}$. Then Axiom B shows that 
\[
D|_{\CH_{M,(k)}} = k \mathrm{Id}
\]
over the total base $B$. Indeed, the image of 
\[
D-k\mathrm{Id}: \CH_{M,(k)} \to \CH_{M,(k)}
\]
is a sub-object supported on $B \setminus U$; the full support assumption forces the image to vanish.

Theorem \ref{thm0.6} is then a consequence of Lemma \ref{lem2.5}. \qed

\section{Vanishing via deformation quantizations}

The purpose of this section is to introduce a method of producing vanishing for certain Cohen--Macaulay sheaves supported on a (possibly singular) complex Lagrangian inside a holomorphic symplectic manifold. The idea is due to Baranovsky and Ginzburg \cite{Ba,BG}, who works in the algebraic setting. For our purpose, it is more convenient to work with the complex analytic setting.\footnote{There are two main reasons for this. First, we will apply this theory to study the cohomology of a compactified Jacobian associated with a locally planar reduced curve in Section \ref{sec5}, where we need to work with non-algebraic holomorphic symplectic manifolds. Second, in this section we need to quantize a smooth Lagrangian in a holomorphic symplectic manifold and apply the algebraic index theorem; it is more convenient to work with the framework of \cite{PS,DS} for deformation quantizations and \cite{BNT1,BNT2, BGNT} for the algebraic index theorem; both are in the complex analytic setting.} As we will show in Sections \ref{sec4} and \ref{sec5}, the vanishing obtained here is the main source for producing convolution purity for many dualizable Lagrangian fibrations.

\subsection{Deformation-quantization algebras}
We first recall some basic notion of deformation-quantization algebras for holomorphic symplectic manifolds; our reference is \cite{KS}. 

Let $(X, \sigma)$ be a (not necessarily compact) holomorphic symplectic manifold, where $\sigma$ is a non-degenerate closed 2-form. The symplectic form $\sigma$ induces naturally a Poisson structure  $\{-,- \}$  on the structure sheaf $\CO_X$.

We set 
\[
\CO_X[[\hbar]]: = \varprojlim_{n} \CO[\hbar]/(\hbar^n)
\]
as a sheaf on $X$. A $\star$-product quantizing $(X, \sigma)$ is an associative and $\BC[[\hbar]]$-bilinear operation of the form
\[
f\star g = \sum_{i\geq 0} P_i(f,g) \hbar^i, \quad  f,g \in \CO_X
\]
where $P_i$ are holomorphic bi-differential operators satisfying
\begin{align*}
P_0(f,g)& =fg, \quad P_i(f,1)=P_i(1,f) =0, \, i \geq 1,\\
P_1(f,g) & - P_1(g,f)   = \{f,g\}.
\end{align*}

A deformation-quantization (DQ) algebra on the holomorphic symplectic manifold $(X, \sigma)$ is a sheaf $\CA_X$ of $\BC[[\hbar]]$-algebras with a unit, which is locally isomorphic to $(\CO_X[[\hbar]], \star)$. In particular, we have an isomorphism
\[
\CA_X/\hbar \CA_X \simeq \CO_X.
\]

A typical construction of holomorphic symplectic manifold is $X = T^*Y$, where $Y$ is a complex manifold. It admits a canonical symplectic form $\sigma_Y$; more precisely, if $y_1,y_2,\cdots,y_n$ are holomorphic coordinates on $Y$ with $\xi_1,\xi_2,\cdots,\xi_n$ the corresponding cotangent coordinates,~then 
\[
\sigma_Y = \sum_{i=1}^n d\xi_i \wedge dy_i.
\]
We recall here a canonical DQ algebra associated with $(T^*Y, \sigma_Y)$ constructed in \cite{PS}; see also \cite[Chapter 6]{KS}.

Under local coordinates $y_1,y_2,\cdots,y_n, \xi_1,\xi_2,\cdots,\xi_n $, we consider for
\[
a(y,\xi,\hbar):= \sum_{i\leq 0} a_i(y,\xi)\hbar ^i, \quad b(y,\xi,\hbar):= \sum_{i\leq 0} b_i(y,\xi)\hbar ^i \in \CO_U[[\hbar]], \quad U\subset T^*Y,
\]
a $\star$-product defined by
\[
a\star b := \sum_{\alpha \in \BN^n} \frac{\hbar^{|\alpha|}}{\alpha!} \left( \partial^\alpha_\xi a(y,\xi,\hbar)\right) \left( \partial^\alpha_y b(y,\xi,\hbar) \right), \quad |\alpha|: = \sum_i \alpha_i, \quad \alpha! := \prod_{i} \alpha_i !.
\]
This $\star$-product can be globalized \emph{canonically} to give a quantization $\widehat{\CW}_{T^*Y}(0)$ of $(T^*Y, \sigma_Y)$; see \cite[Section 8]{PS} or \cite[Section 6.1]{KS}. We also write the localization
\[
\widehat{\CW}_{T^*Y}:= \widehat{\CW}_{T^*Y}(0)[\hbar^{-1}],
\]
which is a sheaf of $\BC((\hbar))$-algebras.

\subsection{Algebroid stacks}\label{sec3.2}

By the Darboux theorem, a holomorphic symplectic manifold $(X, \sigma)$ can be covered by Darboux charts as above:
\[
(X, \sigma) = \cup_{i\in I}(U_i , \sigma_{Y_i}|_{U_i}),\quad  U_i\subset T^*Y_i.
\]
Therefore, by the discussions above, each chart $U_i$ admits a deformation-quantization algebra $\widehat{\CW}_{T^*Y_i}(0)|_{U_i}$. However, it is not always possible to glue these local deformation quantization algebras to a global object on $X$. On the other hand, it was proven by Polesello--Schapira \cite{PS} that a global object gluing these $\widehat{\CW}_{T^*Y_i}(0)$ always exists as an \emph{algebroid stack}, and this object is \emph{canonical}. 

Recall that for a sheaf $\CA$ of $\BC[[\hbar]]$-algebras on a topological space $X$, we use $\CA^+$ to denote the $\BC[[\hbar]]$-linear stack associated to the prestack with one object $e_U$ on each open subset $U\subset X$ with endomorphism algebra 
\[
\mathrm{End}(e_U) = \CA(U)
\]
and composition and restriction induced by those of $\CA$. 

Now let $X$ be a holomorphic symplectic manifold. A \emph{deformation-quantization algebroid} (DQ-algebroid) on $X$ is a $\BC[[\hbar]]$-linear stack locally equivalent to $\CA^{+}$ associated with a DQ-algebra $\CA$. 

We note that a DQ-algebroid can be described by local algebras and the descent datum explicitly; see \cite[Chapter 2]{KS}. Choose a sufficiently fine open covering $X = \cup_{i\in I} U_i$ on which the algebroid is represented by the DQ-algebra induced by the standard star algebras
\[
\CA_i = (\CO_{U_i}[[\hbar]], \star).
\]
On each overlap $U_{ij}$, choose an isomorphism
\[
g_{ij}: \CA_j|_{U_{ij}} \xrightarrow{\simeq} \CA_i|_{U_{ij}}
\]
reducing to $\mathrm{Id}$ modulo $\hbar$. These isomorphisms \emph{a priori} need not satisfy the usual cocycle condition
\[
g_{ij}g_{jk} = g_{ik};
\]
instead, on each triple intersection $U_{ijk}$ we assume that there is an invertible section $e_{ijk}$ of~$\CA_{i}$ such that
\[
g_{ij}g_{jk} = \mathrm{Ad}(e_{ijk}) g_{ik}, \quad
e_{ijk}e_{ik\ell} =  g_{ij}(e_{jk\ell})e_{ij\ell}.
\]
Such data
\[
\left(\{\CA_i\}, \{g_{ij}\},  \{e_{ijk}\}\right)
\]
glue the local stacks given by the algebras $\CA_i$ to a global DQ-algebroid. Clearly, when all $e_{ijk} = 1$, the isomorphisms $g_{ij}$ satisfy the ordinary cocycle condition; in this case we glue the local algebras $\CA_i$ to a global DQ-algebra.

 A key result of Polesello and Schapira \cite{PS} is that the local DQ-algebras $\widehat{\CW}(0)_{T^*{Y_i}}|_{U_i}$ in the Darboux charts can be canonically glued to a global object as an algebroid stack, known as the stack of WKB-differential modules.

\begin{thm}[{\cite[Theorem 9.1]{PS}}]\label{thm3.1}
The holomorphic symplectic manifold $(X, \sigma)$ admits a canonical DQ-algebroid $\widehat{\CW}_X(0)$, which is locally equivalent to $\widehat{\CW}^+_{T^*{Y_i}}(0)|_{U_i}$ in the local Darboux chart $U_i \subset T^*Y_i$.
\end{thm}

The canonical DQ algebroids $\widehat{\CW}_X(0)$ have constant quantum periods; see Section \ref{sec3.4}.

\subsection{Quantizations of Lagrangians}
It is crucial that the DQ-algebroid defined in Theorem~\ref{thm3.1} quantizes smooth Lagrangians. We describe this in more detail here.

Let $(X, \sigma)$ be a holomorphic symplectic manifold, endowed with the canonical DQ-algebroid $\widehat{\CW}_X(0)$. A $\widehat{\CW}_X(0)$-module is a $\BC[[\hbar]]$-linear functor from $\widehat{\CW}_X(0)$ to the stack of sheaves of $\BC[[\hbar]]$-modules. When $\widehat{\CW}_X(0)$ is locally represented by an DQ-algebra $\widehat{\CW}_{T^*Y_i}(0)$, this is exactly an ordinary left-module over the algebra $\widehat{\CW}_{T^*Y_i}(0)$. We say that an analytic coherent sheaf $\CE$ on~$X$ admits a quantization, if there is a coherent $\widehat{\CW}_X(0)$-module $\CM$, which is flat over $\BC[[\hbar]]$, satisfying that 
\[
\CM/\hbar \CM \simeq \CF.
\]

Let 
\[
\iota: \Lambda \hookrightarrow X
\]
be a closed smooth holomorphic Lagrangian submanifold. We say that a line bundle $\CL$ on~$\Lambda$ admits a quantization, if the coherent sheaf $\iota_*\CL$ admits a quantization. By the flatness assumption, such a module is simple along $\Lambda$ in the sense of \cite[Definition 2.3.10]{KS}.

\begin{thm}[{\cite[Theorem 9.1]{DS}}]\label{thm3.2}
    Let $(X,\sigma)$ and $\Lambda \subset X$ be as above. Assume that the canonical bundle $\omega_\Lambda$ has a square root $\omega^{{1/2}}_\Lambda$. Then any choice of a square root $\omega^{1/2}_\Lambda$ admits a quantization $\CD_\Lambda$.
\end{thm}


This theorem was stated explicitly in \cite[Theorem 2.2.18]{Mla}, which follows from \cite[Theorem~9.1]{DS}.

Next, we need to consider an extension of Theorem \ref{thm3.2} where we allow the Lagrangian to be singular. Let 
\[
\iota: \Lambda \hookrightarrow X
\]
be a (possibly singular) Lagrangian --- a closed complex analytic space of $X$ of half-dimension such that 
\[
\sigma|_{\Lambda^{\mathrm{reg}}} = 0.
\]
Here $\Lambda^{\mathrm{reg}}$ stands for the regular locus of $\Lambda$. We use $j: \Lambda^{\mathrm{reg}} \hookrightarrow \Lambda$ to denote the natural open immersion.

\begin{thm}\label{thm3.3}
Assume that $Z:= \Lambda \setminus \Lambda^{\mathrm{reg}} \subset \Lambda$ has codimension $\geq 3$. Assume that $\CL$ is a square root of $\omega_{\Lambda^{\mathrm{reg}}}$ which admits a Cohen--Macaulay extension $\CK = j_* \CL$. Then the coherent sheaf $\iota_*\CK$ admits a quantization.
\end{thm}

\begin{proof}
    We write $X^\circ: = X\setminus Z$ with the open immersion $X^\circ \hookrightarrow X$; it is holomorphic symplectic with respect to the restriction of the symplectic form $\sigma$, and $\iota^\circ: \Lambda^{\mathrm{reg}} \hookrightarrow X^\circ$ is a closed smooth Lagrangian.

\medskip
\noindent {\bf Step 0.} By Theorem \ref{thm3.2}, the line bundle $\CL$ supported on $\Lambda^{\mathrm{reg}}$ admits a quantization with respect to the holomorphic symplectic manifold $X^\circ$. We denote this quantization by $\CM^\circ$. Our purpose is to extend $\CM^\circ$ over $Z$.

A natural candidate for the desired extension is $j_* \CM^\circ$, where $j_*$ is viewed as the natural functor from $\widehat{\CW}_{X}(0)|_{X^\circ}$-modules to $\widehat{\CW}_{X}(0)$-modules. However, it is not obvious that $j_* \CM^\circ$ is coherent or that its reduction modulo $\hbar$ recovers $\CK$. We establish both properties in the following steps by combining the Cohen--Macaulay and the codimension 3 assumptions.

\medskip
\noindent {\bf Step 1.} We first prove the local vanishing:
\begin{equation}\label{l-v}
    R^1j_* \CL = 0. 
\end{equation}

In fact, since $\CK = j_*\CL$ is Cohen--Macaulay and $\mathrm{codim}_{\Lambda}(Z)\geq 3$, we obtain the vanishing of the local cohomology
\[
\CH_Z^i(\CK) = 0, \quad i\leq 2.
\]
By the localization exact triangle
\[
R\Gamma_Z(\CK) \to \CK \to Rj_*(\CK|_{\Lambda^{\mathrm{reg}}}) \xrightarrow{+1},
\]
we have 
\[
R^1j_* \CL \simeq R^1j_*(\CK|_{\Lambda^{\mathrm{reg}}}) \simeq \CH_Z^2(\CK) = 0
\]
which concludes (\ref{l-v}).

\medskip
\noindent {\bf Step 2.} We then handle the extension of the finite-order truncation
\[
\CM^\circ_k: = \CM^\circ / \hbar^{k+1} \CM^\circ, \quad \CM_k:= j_* \CM^\circ_k.
\]
We prove that each $\CM_k$ is a coherent $\widehat{\CW}_X(0)$-module for any $k\geq 0$.

Note that $\CM^\circ$ is flat over $\BC[[\hbar]]$; therefore, multiplication by $\hbar^{k}$ induces an isomorphism
\[
\CM^\circ/\hbar \CM^\circ \simeq \hbar^k \CM^\circ/\hbar^{k+1}\CM^\circ.
\]
Hence we obtain a short exact sequence
\begin{equation}\label{ses1}
0 \to \CL \to \CM^\circ_k \to \CM^\circ_{k-1} \to 0
\end{equation}
where the first map is induced by multiplication by $\hbar^k$. Applying $j_*$ to (\ref{ses1}) gives the short exact sequence
\begin{equation}\label{ses2}
0\to \CK \to \CM_{k}  \xrightarrow{\varphi_k} \CM_{k-1} \to R^1j_* \CL = 0
\end{equation}
where the last equation is given by (\ref{l-v}). By induction, we deduce from the base case $\CM_0 \simeq \CK$ that each $\CM_k$ is coherent.

We also note that the short exact sequence (\ref{ses2}) induces an isomorphism
\begin{equation}\label{ses3}
\CM_{k}/\hbar^{k} \CM_k \xrightarrow{\simeq} \CM_{k-1},
\end{equation}
since the first map in (\ref{ses2}) is induced by multiplication by $\hbar^k$.

\medskip
\noindent {\bf Step 3.} We now pass to the inverse limit of the projective system of coherent modules:
\[
\{\CM_k\}_{k\geq 0}, \quad \varphi_k: \CM_k \to \CM_{k-1}.
\]
They satisfy
\[
\hbar^{k+1} \CM_k = 0, \quad \CM_{k}/\hbar^{k} \CM_k \xrightarrow{\simeq} \CM_{k-1},
\]
where the first identity follows from the definition, and the second is given by (\ref{ses3}). Therefore, the inverse limit 
\[
\CM: = \varprojlim_k \CM_k
\]
is also coherent with natural isomorphisms
\[
\CM/\hbar^{k+1}\CM \xrightarrow{\simeq} \CM_k
\]
for any $k\geq 0$; see \cite[Lemma 1.2.14]{KS}. In particular $\CM$ recovers $\CK$ by reduction modulo $\hbar$.

\medskip
\noindent {\bf Step 4.} Finally, we need to show that $\CM$ is flat over $\BC[[\hbar]]$. Equivalently, it suffices to show that there is no $\hbar$-torsion.

We note that
\[
\CM = \varprojlim_k \CM_k = \varprojlim_k j_*\CM^\circ_k \simeq j_*\varprojlim_k \CM^\circ_k \simeq j_*\CM^\circ,
\]
where the first and the second identities follow from the definitions, the third identity follows from the general fact that direct image commutes with inverse limit, and we used in the last identity that $\CM^\circ$ is $\hbar$-adically complete \cite[Proposition 1.2.15(i)]{KS}. By the flatness of $\CM^\circ$, multiplication by $\hbar$ is injective on the right-hand side. Thus the same holds for $\CM$, which concludes the torsion-freeness of $\CM$.

We have completed the proof.
\end{proof}

\subsection{Baranovsky--Ginzburg vanishing}\label{sec3.4}
We now state a vanishing theorem due to Baranovsky and Ginzburg \cite{Ba, BG}. The observation is that the algebraic index theorem \cite{BNT1, BNT2, BGNT} strongly constrains the characteristic class of a sheaf which admits a quantization.

As before, we work with the WKB quantization $\widehat{\CW}_{X}(0)$ given in Theorem \ref{thm3.1} associated with a holomorphic symplectic manifold $(X, \sigma)$. Corollary \ref{BG_ana} is a complex analytic version of the Baranovsky--Ginzburg vanishing in the algebraic setting.


In general, for a DQ-algebroid $\CA_X$ associated with a holomorphic symplectic manifold $(X,\sigma)$, there is a characteristic class of $\CA_X$ called the quantum period (or non-commutative period),
\[
\theta(\CA_X) = \frac{[\sigma]}{\hbar} + \theta_0+ \hbar \theta_1 + \hbar^2 \theta_2 + \cdots, \quad \theta_i \in H^2(X, \BC),
\]
where $[\sigma] \in H^2(X, \BC)$ is the class of the symplectic form, and we use the same normalization convention as in \cite{BGNT}. The canonical DQ-algebraoid $\widehat{\CW}_X(0)$ we work with has constant quantum period
\[
\theta_X: = \theta\left( \widehat{\CW}_X(0)  \right)   = \frac{[\sigma]}{\hbar};
\]
see \cite[Remark 2.2.19]{Mla}.

Now we recall the algebraic index theorem for holomorphic symplectic manifolds; this was established in \cite{BNT1, BNT2} in the setting of DQ-algebras and was further generalized to DQ-algebroids in \cite{BGNT}.

\begin{thm}[{\cite[Theorem 3.2]{BGNT}}]\label{thm3.4}
     Assume $\dim X = 2n$. Let $\CE$ be a coherent sheaf on $X$ which is supported on $Z\subset X$ and admits a quantization $\CM$.
     \begin{enumerate}
         \item[(i)] There is a Chern character 
         \[
         \mathrm{ch}(\CM) \in H^0_{Z}(X, \mathrm{CC}_\bullet^-(\widehat{\CW}_X(0)))
         \]
         with $\mathrm{CC}_\bullet^-(-)$ the negative cyclic complex.
         \item[(ii)] There is an analytic trace density map
         \begin{equation}\label{trace-density}
         \tau^\hbar: \mathrm{CC}_\bullet^-(\widehat{\CW}_X(0)) \to \BC[[u]]((\hbar))[2n]
         \end{equation}
        inducing
         \begin{align*}
         \tau^\hbar: H^0_{Z}(X, \mathrm{CC}_\bullet^-(\widehat{\CW}_X(0))) \to  H_Z^{2n}(X, \BC((u))((\hbar)))
         \end{align*}
         via localizing $u$. It satisfies
         \begin{equation}\label{index}
         \tau^\hbar\left(\mathrm{ch}(\CM) \right) = v(\CE) \cup e^{\theta_X} \in H_Z^{2n}(X, \BC((u))((\hbar))).
         \end{equation}
     \end{enumerate}
\end{thm}

\begin{rmk}
\begin{enumerate}
    \item[(i)]  The algebraic index theorem in \cite{BGNT} was stated using the $\widehat{A}$-class. Here we use the Mukai vector
    \[
    v(\CK)  = \mathrm{ch}_Z^X(\CK)\cup \sqrt{\mathrm{td}(T_X)} \in H^*_Z(X, \BQ).    \]
In general the relationship between the $\widehat{A}$-class and the Todd class reads
\[
\widehat{A}(T_X) = e^{-c_1(T_X)/2}\cup \mathrm{td}(T_X);
\]
in our case they are equivalent as $c_1(T_X)=0$.
\item[(ii)] The variable $u$ is of cohomological degree $2$. The powers of $u$ are usually suppressed on the right-hand side of (\ref{index}): each component of cohomological degree $2i$ implicitly carries the factor $u^{n-i}$, making the expression homogeneous of degree $2n$.
\end{enumerate}
\end{rmk}

Baranovsky--Ginzburg showed in \cite{BG} that the following vanishing is a consequence of Theorem \ref{thm3.4}.

\begin{cor}[{Baranovsky--Ginzburg vanishing \cite{BG}}]\label{BG_ana}
    If $\CK$ is a coherent sheaf supported on a Lagrangian $\Lambda \subset X$ and admits a quantization, we have
\[
v(\CK) \in H^{2n}_{\Lambda}(X, \BQ).
\]
In other words, all the nontrivial components of the Mukai vector vanishes,
\[
[v(\CK)]_{i}  = 0 \in H_\Lambda^{2i}(X, \BQ), \quad i\neq n.
\]
\end{cor}

\subsection{Twisted variants}\label{sec3.5}

In the previous sections we work with the canonical DQ-algebroid $\widehat{\CW}_X(0)$ with constant quantum period
\[
\theta_X = \frac{[\sigma]}{\hbar}.
\]
This DQ-algebroid can be applied to quantize a square root of the canonical bundle of a smooth Lagrangian. In many cases the canonical bundle of a Lagrangian does not admit a square root; for example this is the case for any embedded Lagrangian $\BP^n \subset X$ when $n$ is even. In these cases, the method above cannot be used to handle such Lagrangians; see Section \ref{sec3.6}.

In this section, we explain that, if we are allowed to twist $\widehat{\CW}_X(0)$ to a DQ-algebroid with quantum period 
\[
\theta^{\mathrm{tw}}_X = \frac{[\sigma]}{\hbar} + \theta_0, \quad \theta_0 \neq 0 \in H^2(X, \BC),
\]
we are able to extend most results in the previous sections to certain line bundles which are not necessarily a square root of the canonical bundle of the smooth Lagrangian.

We consider a smooth Lagrangian $\iota: \Lambda \hookrightarrow X$. Let $\CU$ be a line bundle on $X$. We say that a line bundle $\CL$ on $\Lambda$ is \emph{admissible} with respect to $\CU$, if 
\begin{equation}\label{admissible}
\iota^* \CU \simeq \omega_\Lambda \otimes \CL^{-2}.
\end{equation}
Clearly, if a square root $\omega^{1/2}_\Lambda$ exists, it is admissible with respect to $\CO_X$. We will explain in the following that admissible line bundles on smooth Lagrangians admit quantizations.

Recall from \cite[Example 3.5]{DS} the half-form $\BC$-linear algebroid $\BC_{\sqrt{\omega_\Lambda}}$ of $\Lambda$. This $\BC$-linear algebroid can be presented using the descent datum as in Section \ref{sec3.2}. Let $t_{ij}$ be the transition functions defining the line bundle $\omega_\Lambda$; choose local square roots $s^2_{ij} = t_{ij}$ which constructs the locally constant cocycle
\[
e_{ijk}:= s_{ij} s_{jk} s^{-1}_{ik} \in  \{\pm 1\}.
\]
Then $\BC_{\sqrt{\omega_\Lambda}}$ is defined by the descent datum
\[
\left(\{\BC_{U_i}\}, {\mathrm{Id}_{U_{ij}}},  \{c_{ijk}\}\right).
\]
The following lemma shows that the admissibility of a line bundle $\CL$ on $\Lambda$ guarantees that $\omega_{\Lambda}$ extends to a $\BC$-linear algebroid $\BC_{\sqrt{\CU}}$ on $X$.

\begin{lem}\label{lem3.7}
Let $\iota: \Lambda \hookrightarrow X$ be a smooth Lagrangian. Assume that a line bundle $\CL$ on $\Lambda$ is admissible with respect to $\CU$ on $X$. Then there is a $\BC$-linear algebroid $\BC_{\sqrt{\CU}}$ on $X$ whose restriction to $\Lambda$ recovers $\BC_{\sqrt{\omega_\Lambda}}$.
\end{lem}

\begin{proof}
   We construct $\BC_{\sqrt{\CU}}$ by applying the cocycle construction of $\BC_{\sqrt{\omega_\Lambda}}$ to the transition functions of the line bundle $\CU$. More precisely, let $u_{ij}$ be the transition functions of $\CU$; choose the local square roots $v^2_{ij} = u_{ij}$; set
   \[
   \epsilon_{ijk} := v_{ij}v_{jk}v^{-1}_{ik}.
   \]
    The isomorphism (\ref{admissible}) allows us to choose the local data $t_{ij}, s_{ij}$ for $\omega_{\Lambda}$ such that
    \[
    t_{ij} = \iota^* u_{ij} \cdot \ell^2_{ij}, \quad s_{ij} = \iota^*v_{ij}\cdot \ell_{ij}.
    \]
    Here $\ell_{ij}$ are the transition functions of $\CL$ which satisfies the cocycle condition $\ell_{ij}\ell_{jk} = \ell_{ik}$. We thus obtain that 
    \[
    \iota^* \epsilon_{ijk} = e_{ijk}
    \]
    which proves our conclusion.
\end{proof}

Fix a line bundle $\CU$ on $X$. We twist the canonical DQ-algebroid $\widehat{\CW}_{X}(0)$ by $\BC_{\sqrt{\CU}}$, and obtain a new DQ-algebroid
\[
\widehat{\CW}_{X}(0)^{\mathrm{tw}}: = \widehat{\CW}_{X}(0) \otimes_\BC \BC_{\sqrt{\CU}}
\]
whose quamtum period is
\[
\theta_X^{\mathrm{tw}} = \frac{[\sigma]}{\hbar} +  \frac{1}{2}c_1(\CU).
\]
We consider similarly coherent sheaves on $X$ which admit quantizations of the DQ-algebroid $\widehat{\CW}_{X}(0)^{\mathrm{tw}}$. The following theorem is a twisted variant of Theorem \ref{thm3.2}. 

\begin{thm}[{\cite[Theorem 9.1]{DS}}]\label{thm3.8}
Let $\Lambda \subset X$ be a smooth Lagrangian. Assume that $\CL$ is an admissible line bundle on $\Lambda$ with respect to a line bundle $\CU$. Then $\CL$ admits a quantization of~ $\widehat{\CW}_{X}(0)^{\mathrm{tw}}$.
\end{thm}

\begin{proof}
    By Lemma \ref{lem3.7}, the restriction of $\widehat{\CW}_{X}(0)^{\mathrm{tw}}$ to the Lagrangian $\Lambda$ recovers the DQ-algebraoid 
    \[
    \widehat{\CW}_{X}(0)|_{\Lambda} \otimes_\BC \BC_{\sqrt{\omega_\Lambda}}.
    \]
    The theorem then follows from \cite[Theorem 9.1]{DS}; see \cite[Remark 2.2.19]{Mla}.
\end{proof}

\begin{rmk}
    An algebraic version of Theorem \ref{thm3.8} was given by \cite[Theorem 1.1.4(i)]{BGKP}. The admissibility condition (\ref{admissible}) for $\widehat{\CW}_{X}(0)^{\mathrm{tw}}$ implies
    \[
    c_1(\CL) -\frac{1}{2} c_1(\omega_\Lambda) = -\frac{1}{2} \iota^*\theta^{\mathrm{tw}}_X,
    \]
    which may be compared with the assumption of \cite[Theorem 1.1.4(i)]{BGKP}.
\end{rmk}

The exact statements of Theorems \ref{thm3.3} and \ref{thm3.4} hold for any DQ-algebroid on $X$ including $\widehat{\CW}_{X}(0)^{\mathrm{tw}}$. More precisely, the proof of Theorem \ref{thm3.3} does not rely on the explicit choice of the DQ-algebroid, and Theorem \ref{thm3.4} was already established for arbitrary DQ-algebroid in \cite{BGNT}. The Baranovsky--Ginzburg vanishing (Corollary \ref{BG_ana}) requires a minor modification as follows.

\begin{cor}[Baranovsky--Ginzburg vanishing \cite{BG}]\label{cor3.9}
If $\CK$ is a coherent sheaf supported on a Lagrangian $\Lambda \subset X$ and admits a quantization of $\widehat{\CW}_{X}(0)^{\mathrm{tw}}$, we have
\[
e^{\frac{1}{2}c_1(\CU)}\cup v(\CK) \in H^{2n}_{\Lambda}(X, \BQ).
\]
In other words, all the nontrivial components of the twisted Mukai vector vanishes,
\[
[  e^{\frac{1}{2}c_1(\CU)}\cup v(\CK)   ]_{i}  = 0 \in H_\Lambda^{2i}(X, \BQ), \quad i\neq n.
\]
\end{cor}

\subsection{An example}\label{sec3.6}

We discuss a particular example of the Baranovsky--Ginzburg vanishing. Let $M$ be a holomorphic symplectic manifold with a Lagrangian fibration $f: M\to B\simeq \BP^n$ which admits a Lagrangian section $\iota: B \hookrightarrow M$. The image of the section is still denoted by~$B$. The Lagrangian condition implies
\[
N_{B/X} \simeq T^* B.
\]
Therefore, a direct Grothendieck--Riemann--Roch calculation applied to the closed embedding $\iota: B\hookrightarrow X$ yields
\begin{equation}\label{vanishing3.6}
f^*e^{-\frac{n+1}{2}c_1(\CO_{\BP^n}(1))} \cup v(\iota_* \CO_B) = [B] \in H^{2n}(M, \BQ).
\end{equation}

When $n$ is odd, the canonical bundle $\omega_B \simeq \CO_{\BP^n}(n+1)$ admits a square root 
\[
\omega_B^{1/2} = \CO_{\BP^n}\left(\frac{n+1}{2} \right).
\]
Applying Theorem \ref{thm3.2} and Corollary \ref{BG_ana} to $\omega_B^{1/2}$ implies directly the desired vanishing (\ref{vanishing3.6}).

When $n$ is even, the canonical bundle $\omega_B$ does not admit a square root; therefore we cannot conclude (\ref{vanishing3.6}) from Corollary \ref{BG_ana} and Theorem \ref{thm3.2}. However, in this case, the flexibility of Section \ref{sec3.5} is sufficient to conclude (\ref{vanishing3.6}) via the Baranovsky--Ginzburg vanishing. More precisely, we know that the trivial line bundle $\CO_B$ of the Lagrangian $B\subset M$ is admissible with respect to the line bundle $f^*\omega_B$. Combining Theorem \ref{thm3.8} and  Corollary \ref{cor3.9} (applied to the trivial line bundle $\CO_B$) then shows the same vanishing (\ref{vanishing3.6}).

Finally, if we consider a general smooth Lagrangian $B \subset M$ in a holomorphic symplectic manifold, the canonical bundle $\omega_B$ may not be extended to a global line bundle on $M$; therefore, we may not be able to find a DQ-algebroid on $M$ such that $\CO_B$ admits a quantization.

\section{Global theory}\label{sec4}
An interesting class of dualizable abelian fibration is given by compactified Jacobian fibrations associated with locally planar integral curves; the Poincar\'e objects are constructed by Arinkin \cite{A2}. In this setting we prove both Conjectures \ref{main_conj} and \ref{conj_conv}; see Theorem \ref{sec4_last}.

\subsection{Compactified Jacobians and Poincar\'e sheaves}\label{sec4.1}

Let $C$ be a locally planar integral curve, \emph{i.e.}, $C$ is integral projective and has at worst planar singularities. The Jacobian $J_C$ which parameterizes degree 0 line bundles on $C$ is non-proper when $C$ is singular. There is a canonical compactification
\[
J_C \subset \overline{J}_C,
\]
called the compactified Jacobian. It is an \emph{l.c.i.}~variety parameterizing rank 1 torsion free sheaves of degree 0, and $J_C$ is open and dense in it with respect to the Zariski topology. We refer to the survey \cite{Shen_CJ} for some recent developments on compactified Jacobians associated with locally planar integral curves.

Now we consider a connected complex manifold $B$ and a flat projective analytic morphism
\[
\pi: \CC \to B
\]
whose fibers are locally planar integral curves.

\begin{rmk}
    If the arithmetic genus of the fibers is $g\geq 2$, the global projectivity of $\pi$ is automatic since the relative canonical bundle gives the relative ample line bundle. In genus 1 we need to impose global projectivity; otherwise the decomposition theorem may fail (\emph{e.g.}~the primary Kodaira surface).
\end{rmk}

To construct a Poincar\'e object for a family of compactified Jacobians associated with locally planar integral curves, Arinkin \cite{A1,A2} considered the moduli stack $\mathfrak{M}_g$ of locally planar integral curve of genus $g$; it is a nonsingular algebraic stack of dimension $3g-3$. There is a universal family  $\pi_g: \mathfrak{C}_g \to \mathfrak{M}_g$ and a universal compactified Jacobian
\[
f_g: \overline{\mathfrak{J}}_g \to \mathfrak{M}_g
\]
globalizing the compactified Jacobians $\overline{J}_C$ for $[C] \in \mathfrak{M}_g$. Arinkin showed in \cite{A2} that there is a Cohen--Macaulay sheaf $\mathfrak{P}_{\mathrm{univ}}$ over $\overline{\mathfrak{J}}_g  \times_{\mathfrak{M}_g} \overline{\mathfrak{J}}_g$ which induces a Fourier--Mukai equivalence. By the universal property, this induces a Poincar\'e sheaf for any compactified Jacobian fibration $\overline{J}_\CC \to B$ associated with $\CC \to B$ with $B$ an algebraic variety.

For our purpose, we work with a more general setting where $B$ is allowed to be a complex manifold. Let $\mathfrak{M}^{\mathrm{an}}_g$ be the analytification of the algebraic stack $\mathfrak{M}_g$. By the GAGA principle for the moduli stack of curves (\emph{c.f.}~\cite[Theorem 5.3]{GAGA}), the analytic family $\pi: \CC \to B$ determines a morphism
\[
\varphi_\pi: B \to  \mathfrak{M}^{\mathrm{an}}_g
\]
such that $\pi: \CC \to B$ is recovered by the pullback of the analytification of $\pi_g: \mathfrak{C}_g \to \mathfrak{M}_g$.

We define the relative compactified Jacobian associated with $\pi: \CC \to B$ to be the pullback
\[
f: \overline{J}_\CC: =  B \times_{\mathfrak{M}^{\mathrm{an}}_g} \overline{\mathfrak{J}}^{\mathrm{an}}_g \to B
\]
along $\varphi_\pi$. The total space $\overline{J}_{\CC}$ is a complex analytic space parameterizing rank 1 torsion free sheaves of degree 0 on the fibers of $\pi: \CC \to B$. The morphism $f$ is flat, projective, and \emph{l.c.i}. 

The morphism $\varphi_\pi$ induces a morphism of the relative products
\[
\varphi_\pi: \overline{J}_\CC \times_B \overline{J}_\CC \to 
\overline{\mathfrak{J}}^{\mathrm{an}}_g
\times_{\mathfrak{M}^{\mathrm{an}}_g} \overline{\mathfrak{J}}^{\mathrm{an}}_g.
\]
The following proposition summarizes main results in \cite{A2} in the complex analytic setting.

\begin{prop}[Arinkin \cite{A2}]\label{prop4.2}
    The derived pullback of the universal Poincar\'e sheaf
    \[\CP : = 
    L\varphi_\pi^* \mathfrak{P}_{\mathrm{univ}}
    \]
    is a maximal Cohen--Macaulay sheaf on $\overline{J}_\CC \times_B \overline{J}_\CC$ which is flat over both projections. Furthermore, it induces a Fourier--Mukai autoequivalence for $D^b\mathrm{Coh}(\overline{J}_\CC)$ with the inverse given by the Fourier--Mukai kernel
    \begin{equation} \label{eq:pullbackP}
    \CP^{-1}: = \CP^\vee \otimes  \pi_2^* \ell [g], \quad \CP^\vee:= \CH\mathrm{om}(\CP, \CO_{\overline{J}_\CC \times_B \overline{J}_\CC}).
    \end{equation}
    Here $\pi_2: \overline{J}_\CC \times_B \overline{J}_\CC \to B$ is the natural projection, and $\ell$ is the line bundle $\mathrm{det}(R^1\pi_* \CO_\CC)^\vee$.
\end{prop}

\begin{proof}
The proof is deduced from the following three steps.

\medskip
{\bf \noindent Step 0.}  First, we note that all the statements over the universal base $B = \mathfrak{M}_g$ are exactly the results obtained by Arinkin \cite{A2}.
\medskip
{\bf \noindent Step 1.} Next, we analytify this universal algebraic construction and work over the analytic stack $\mathfrak{M}^{\mathrm{an}}_g$. Analytification preserves coherence and flatness. Moreover, the algebraic and analytic local rings have the same completion; therefore it preserves the Cohen--Macaulay property of the universal Poincar\'e sheaf. Furthermore, the compatibility of analytification with proper derived pushforward (see \cite[Theorem 1.2]{PY}) shows that the identity \cite[(7.8)]{A2} holds in the analytic setting which shows the autoequivalence. In particular, we have shown~that:
  \begin{enumerate}
      \item[(i)] the analytification $\mathfrak{P}_{\mathrm{univ}}^{\mathrm{an}}$ of the Poincar\'e sheaf $\mathfrak{P}_{\mathrm{univ}}$ is a (complex analytic) maximal Cohen--Macaulay sheaf on $\overline{\mathfrak{J}}^{\mathrm{an}}_g
\times_{\mathfrak{M}^{\mathrm{an}}_g} \overline{\mathfrak{J}}^{\mathrm{an}}_g$,
      \item[(ii)] it is flat over both projections, and
      \item[(iii)] it induces a Fourier--Mukai equivalence.
  \end{enumerate} 

{\bf \noindent Step 2.} Lastly, we consider the pullback along $\varphi_\pi$ and work over the complex manifold $B$. By the flatness of $\mathfrak{P}^{\mathrm{an}}_{\mathrm{univ}}$ over $\mathfrak{M}^{\mathrm{an}}_g$, the derived pullback along $\varphi_\pi$ coincides with the classical pullback
\[
\CP:=L\varphi^*_\pi  \mathfrak{P}^{\mathrm{an}}_{\mathrm{univ}} \simeq \varphi^*_\pi  \mathfrak{P}^{\mathrm{an}}_{\mathrm{univ}} \in \mathrm{Coh}(\overline{J}_\CC\times_B \overline{J}_C).
\]
We still need to prove that $\CP$ is maximal Cohen--Macaulay. By \cite[Theorem A]{A2}, the restriction of $\CP$ over each point $b\in B$ is maximal Cohen--Macaulay on $\overline{J}_{\CC_b} \times \overline{J}_{\CC_b}$. The proof of \cite[Lemma~2.1]{A2} applied to the family $f: \overline{J}_\CC\times_B \overline{J}_\CC \to B$ then shows that
\begin{enumerate}
    \item[(i')] $\CP$ is maximal Cohen--Macaulay.\footnote{\cite[Lemma 2.1]{A2} works with the constant family $X\times Y \to Y$ and a coherent sheaf that is flat over $Y$; in fact an identical proof works if we replace $X\times Y \to Y$ by a flat morphism and consider a coherent sheaf flat over the base.}
\end{enumerate}
Since $\CP$ is obtained by base change from $\mathfrak{P}^{\mathrm{an}}_{\mathrm{univ}}$, which is flat over both universal projections, we conclude
\begin{enumerate}
    \item[(ii')] $\CP$ is flat over both projections.
\end{enumerate}
Finally, we pull back the analytification of the universal equation \cite[(7.8)]{A2} along $\varphi_\pi$. The flatness we already have, combined with the base change theorem implies the desired identity over $B$, which shows that
\begin{enumerate}
    \item[(iii')] $\CP$ induces a Fourier--Mukai equivalence with the inverse given by $\CP^{-1}$.
\end{enumerate}
The proof is complete.
\end{proof}

\subsection{Geometric properties}

Let $\pi: \CC \to B$ and $f: \overline{J}_\CC \to B$ be as in Section \ref{sec4.1}. From now on, we further assume that the total space $\overline{J}_\CC$ is smooth --- it is a complex manifold. We prove in this section a few properties about the geometry of $f: \overline{J}_\CC \to B$.

For a locally planar integral curve $\CC_b$ over $b \in B$, we denote by $g_a(\CC_b)$ its arithmetic genus, and $\widetilde{\CC}_b$ its normalization. We denote by $\delta(\CC_b) \in \BZ_{\geq 0}$ the dimension of the maximal affine group of $\mathrm{Pic}^0(\CC_b)$; clearly we have
\[
\delta(\CC_b) = g_a(\CC_b) - g_a(\widetilde{\CC}_b). 
\]
This yields a constructible function 
\[
\delta: B \to \BZ_{\geq 0}, \quad b \mapsto \delta(C_b).
\]
For an irreducible complex analytic subspace $Z \subset B$, we define $\delta(Z)$ to be the value of $\delta(b)$ at a general point $b\in Z$.

\begin{lem}[$\delta$-regularity]\label{lem4.3}
 We have
    \[
\mathrm{codim}_B (Z) \geq \delta_Z
\]
for any irreducible $Z\subset B$. 
\end{lem}

\begin{proof}
    This is the complex analytic version of \cite[Lemma 4.1]{MS_chi} whose proof relies on the smoothness of $\overline{J}_\CC$; the same argument applies here.
\end{proof}

We denote by
\[
\overline{J}^n_{\CC/B}:= \overline{J}_\CC \times_B \overline{J}_\CC \times_B \cdots \times_B \overline{J}_\CC
\]
the relative $n$-th product over $B$. We can view this as the moduli space of $(k+1)$-tuples
\[
(F_1, F_2, \cdots, F_n, \CC_b)
\]
where $\CC_b$ is a fiber in the family $\pi: \CC \to B$ and $F_i$ is a rank 1 torsion free sheaf on $\CC_b$ of degree~0. We denote by 
\[
{J}^n_{\CC/B} \subset \overline{J}^n_{\CC/B}
\]
the open locus parameterizing $n$ line bundles on a curve $\CC_b$. In order to analyze the geometry of the convolution sheaf in Section \ref{sec4.3}, we consider the closed analytic subspace
\[
\Gamma_n:= \left\{(L_1, L_2, \cdots, L_n, \CC_b) \in {J}^n_{\CC/B} \mid L_1 \otimes L_2 \otimes \cdots \otimes L_n \simeq \CO_{\CC_b} \right\} \subset {J}^n_{\CC/B}
\]
and its closure
\[
\overline{\Gamma}_n \subset \overline{J}^n_{\CC/B}.
\]
It is clear that 
\[
\Gamma_n \simeq {J}^{n-1}_{\CC/B}
\]
with the isomorphism induced by the projection to the first $n-1$ line bundles; in particular, it is smooth.

Next, we consider the singular locus $\overline{\Gamma}^{\mathrm{sing}}_n \subset \overline{\Gamma}_n$. When $n=1$, the closed subset $\overline{\Gamma}_1$ is the zero-section of $f: \overline{J}_\CC \to B$. When $n=2$, the closed subset $\overline{\Gamma}_2$ is the graph of the involution
\begin{equation}\label{inv}
\nu: \overline{J}_\CC \xrightarrow{\simeq} \overline{J}_\CC, \quad F \mapsto F^\vee,
\end{equation}
which is isomorphic to the total space $\overline{J}_\CC$. In both cases we have
\[
\overline{\Gamma}^{\mathrm{sing}}_n  = \emptyset, \quad n = 1,2.
\]
The following two propositions govern the singular locus and the boundary of $\overline{\Gamma}_n$ when $n \geq 3$.

\begin{prop}
    When $n\geq 3$, we have
    \[
    \mathrm{codim}_ {\overline{\Gamma}_n}({\overline{\Gamma}^{\mathrm{sing}}_n })\geq 3.
    \]
\end{prop}

\begin{proof}
For a point
\begin{equation*}
(F_1, F_2, \cdots, F_n, \CC_b) \in \overline{\Gamma}_n \subset \overline{J}^n_{\CC/B} 
\end{equation*}
where the first $n-2$ factors are line bundles
\[
F_1 = L_1, \quad F_2 = L_2, \cdots, \quad F_{n-2} = L_{n-2},
\]
the remaining two sheaves $F_{n-1}, F_{n}$ are constrained by 
\[
F_n \simeq \left( L_1\otimes \cdots \otimes L_{n-2} \otimes F_{n-1} \right)^\vee.
\]
Therefore, the open locus in $\overline{J}^n_{\CC/B}$ of such points is isomorphic to ${J}^{n-1}_{\CC/B} \times_B \overline{J}_\CC$, which is smooth. Consequently, if we set $Z_3 \subset \overline{J}^n_{\CC/B}$ to be the closed subset such that at least three factors of~$\{F_i\}$ are not line bundles, the discussion above yields
\[
{\overline{\Gamma}^{\mathrm{sing}}_n} \subset Z_3 \cap \overline{\Gamma}_n.
\]

For any point $b\in B$, we consider $Z_{3,b}$ and $\overline{\Gamma}_{n,b}$ to be the restrictions of the corresponding loci over $b$. Since $Z_{3,b}$ is preserved by tensoring a line bundle on the first factor, the argument of~\cite[Proof of Proposition 3.2, Step 3]{MSY} shows that $Z_{3,b} \cap \overline{\Gamma}_{n,b}$ expresses a codimension $g_a(\widetilde{\CC}_b)$ condition in $Z_{3,b}$. Therefore we have
\[
\dim \left(Z_{3,b} \cap \overline{\Gamma}_{n,b}\right) \leq (ng-3) - g_a(\widetilde{\CC}_b) = (n-1)g-2+ \delta_b.
\]
Finally, by Lemma \ref{lem4.3}, we obtain
\begin{equation}\label{Z_and_Gamma}
\dim \overline{\Gamma}^{\mathrm{sing}}_n \leq \dim \left(Z_3\cap \overline{\Gamma}_{n} \right)  \leq \dim B+ (n-1)g-3  = \dim \overline{\Gamma}_n -3. \qedhere
\end{equation}
\end{proof}

\begin{prop}\label{prop4.5}
When $n\geq 3$, we have
\[
\mathrm{codim}_ {\overline{\Gamma}_n}(\partial(\overline{\Gamma}_n) )\geq 2,\quad \partial(\overline{\Gamma}_n):= \overline{\Gamma}_n \setminus \Gamma_n.
\]
\end{prop}

\begin{proof}
   Assume that
   \begin{equation}\label{bdry}
       (F_1, F_2, \cdots, F_n, \CC_b) \in \partial(\overline{\Gamma}_n).
   \end{equation}
   Then at least two factors of $\{F_i\}$ are not line bundles; in fact, if $F_2, \cdots, F_n$ are all line bundles, this forces
   \[
   F_1 \simeq \left(F_2 \otimes F_3 \otimes \cdots \otimes F_n \right)^\vee
   \]
   contradicting (\ref{bdry}). 
   
   Let  $Z_2 \subset \overline{J}^n_{\CC/B}$ to be the closed subset such that at least two factors of $\{F_i\}$ are line bundles; we have concluded that 
   \[
   \partial(\overline{\Gamma}_n) \subset Z_2 \cap \overline{\Gamma}_n.
   \]
   By the same estimate as in (\ref{Z_and_Gamma}), we have
   \[
   \dim \partial(\overline{\Gamma}_n) \leq  \dim \left(Z_3\cap \overline{\Gamma}_{n} \right)  \leq \dim B+ (n-1)g-2  = \dim \overline{\Gamma}_n -2 \qedhere. 
   \]
\end{proof}

\subsection{Convolution sheaves}\label{sec4.3}
We write the natural projections as
\[
f_{n + 1}: \overline{J}_{\CC/B}^{n+1} \to B, \quad p_i: \overline{J}_{\CC/B}^{n + 1} \to \overline{J}_\CC, \quad p_{i,j}: \overline{J}_{\CC/B}^{n + 1} \to \overline{J}^2_\CC, \quad \cdots .
\]
We consider the object
\[
\CK_n: = p_{1,\dots,n, *}\left( p_{1,n+1}^* \CP \otimes p_{2,n+1}^* \CP \otimes \cdots \otimes p_{n,n+1}^* \CP \right) \otimes \pi_{n}^*\ell[g]   \in D^b\mathrm{Coh} ( \overline{J}_C^n ).
\]
Here the boundedness of $\CK_n$ is a consequence of the flatness of $\CP$ with respect to both factors; see Proposition \ref{prop4.2}. 

We first describe $\CK_1, \CK_2$ following \cite{A1, A2}.

\begin{lem}\label{lem4.5}
We have
\[
\CK_1 \simeq \CO_{s(B)} \in \mathrm{Coh}(\overline{J}_\CC), \quad \CK_2 \simeq \CO_{\Delta_{\overline{J}_\CC/B}} \in \mathrm{Coh}( \overline{J}^2_{\CC/B}).
\]
Here $s: B \hookrightarrow \overline{J}_\CC$ is the zero-section and $\Delta_{\overline{J}_\CC/B} \subset
 \overline{J}^2_{\CC/B}$ is the relative diagonal.
\end{lem}

\begin{proof}
    The first statement is (the family version of) \cite[Theorem A]{A1}. The second statement is (the family version of) \cite[Theorem C]{A2}. Both were proven over the universal stack $\mathfrak{M}_g$ which induce the desired verison by the pullback along $\varphi_\pi: B \to \mathfrak{M}^{\mathrm{an}}_g$ as in the proof of Proposition~\ref{prop4.2}. 
\end{proof}

The next object $\CK_3$ governs the convolution object 
\[
\CK := \CP^{-1} \circ \CO_{\Delta_{\overline{J}_\CC/B}^{\mathrm{sm}}} \circ (\CP \boxtimes \CP)\in D^b\mathrm{Coh}(\overline{J}^3_{\CC/B}).
\]
More precisely, since
\[
\CP^\vee = (\mathrm{id}_{\overline{J}_{\CC}} \times_B \nu)^* \CP
\]
with $\nu$ the involution (\ref{inv}), the convolution kernel can be expressed as
\begin{equation}\label{con_K}
\CK \simeq \left(\mathrm{id}_{\overline{J}^2_{\CC/B}}  \times_B \nu \right)^* \CK_3.
\end{equation}
In the following, we prove some general facts regarding all $\CK_n$.

Recall the closed subset $\overline{\Gamma}_n \subset \overline{J}^n_{\CC/B}$. The following theorem due to Arinkin is crucial for our purpose; it extends Lemma \ref{lem4.5}.

\begin{thm}[Arinkin]\label{thm4.7}
The object $\CK_n$ is a Cohen--Macaulay sheaf supported on $\overline{\Gamma}_n$ satisfying
\begin{equation}\label{K=O}
\CK_n |_{\overline{\Gamma}_n \setminus {\overline{\Gamma}^{\mathrm{sing}}_n}} \simeq \CO_{\overline{\Gamma}_n \setminus {\overline{\Gamma}^{\mathrm{sing}}_n}}. 
\end{equation}
\end{thm}

\begin{proof}
We proceed with the following steps.

\medskip
{\bf \noindent Step 1.} We show that $\CK_n$ is a Cohen--Macaulay sheaf of codimension $g$.

In \cite[Proof of Proposition 7.1]{A2}, Arinkin applied the duality criterion \cite[Lemma 7.7]{A2} to show that $\CK_2$ is a Cohen--Macaulay sheaf. The same criterion in fact shows that $\CK_n$ is Cohen--Macaulay. Indeed, the condition (1) of the criterion is guaranteed by \cite[Proposition 3.2]{MSY}; the conditions (2) and (3) follow from the same ampltude and relative Serre duality argument as in the proof of \cite[Proposition 7.1]{A2} concerning $\CK_2$, where the flatness of $\CP$ over both factors were used.

\medskip
{\bf \noindent Step 2.} We show that the support of $\CK_n$ is exactly $\overline{\Gamma}_n$.

On the one hand, it is clear that 
\begin{equation}\label{K=O2}
\CK_n|_{{J}^n_{\CC/B}} \simeq \CO_{\Gamma_n}.
\end{equation}
Therefore $\overline{\Gamma}_n$ appears as an irreducible component of the support of $\CK_n$. On the other hand, using an identical dimension estimate as in (\ref{Z_and_Gamma}) gives
\[
\dim \left( \mathrm{Supp}(\CK_n) \cap W_n) \right) \leq \dim B + (n-1)g-1,
\]
where $W_n$ is the complement of ${J}^n_{\CC/B}$ in $\overline{J}^n_{\CC/B}$, and we used Lemma \ref{lem4.3} and the fact that $W_n$ is preserved by tensoring a line bundle on the first factor. Therefore there cannot exist a codimension $g$ component of $\mathrm{Supp}(\CK_n)$ lying outside of ${J}^n_{\CC/B}$.

\medskip
{\bf \noindent Step 3.} It remains to prove (\ref{K=O}). 

By Steps 1 and 2, it suffices to show that there is an open subset $U \subset \overline{\Gamma}_n$ whose complement is of codimension 2, satisfying that
\begin{equation}\label{K=O3}
\CK_n|_U \simeq \CO_U.
\end{equation}
In fact, by Proposition \ref{prop4.5}, we may take $U = \Gamma_n$ and (\ref{K=O2}) already gives the desired isomorphism~(\ref{K=O3}). This completes the proof.
\end{proof}

We consider the support of the convolution sheaf
\[
\Xi:= \mathrm{Supp}(\CK) \subset \overline{J}^3_{\CC/B};
\]
it is the closure of
\begin{equation}\label{mult_Xi}
\Gamma_{\mathrm{mult}}:=\left\{(L_1, L_2, L_3, \CC_b) \in {J}^3_{\CC/B} \mid L_1 \otimes L_2 \simeq L_3 \right\}
\end{equation}
by Theorem \ref{thm4.7} and (\ref{con_K}).

\begin{cor}\label{cor4.8}
    There is a smooth and open subset $j: \Xi^\circ \hookrightarrow \Xi$  satisfying that:
\begin{enumerate}
    \item[(i)]  the complement $\Xi \setminus \Xi^\circ$ has codimension $3$ in $\Xi$, and
    \item[(ii)] the Cohen--Macaulay sheaf $\CK$ is characterized by
    \[
    \CK = j_* \CO_{\Xi^\circ}.
    \]
\end{enumerate}

\end{cor}

\subsection{Lagrangian fibrations: proof of Theorem \ref{thm0.7}} \label{sec4.4}

In this section we assume that $\overline{J}_\CC$ is smooth and admits a holomorphic symplectic form $\sigma$, such that $f: (\overline{J}_\CC, \sigma) \to B$ is a Lagrangian fibration. We assume $\dim \overline{J}_\CC = 2 \dim B =2g$. Our purpose is to prove Conjecture~\ref{conj_conv} for~$f: \overline{J}_\CC \to B$ (see Theorem \ref{thm4.11}); by Theorem \ref{thm0.6} this implies Theorem \ref{thm0.7}.

We first note that $f: \overline{J}_\CC \to B$ yields a (self-)dualizable abelian fibration
\[
\begin{tikzcd}
\overline{J}_\CC \arrow[dr, "f"'] & & \overline{J}_\CC \arrow[dl, "f^\vee =f"] \\
& B &
\end{tikzcd}
\]
with the Poincar\'e object and the convolution object given by $\CP$ and $\CK$ respectively. This was proven in \cite[Theorem 0.3]{MSY} if $B$ is algebraic. The same proofs give also the result when $B$ is a complex manifold. A minor modification is that the Ng\^o support theorem \cite{Ngo} (which was proven in the algebraic setting) was applied in \cite{MSY} to verify the full support axiom (Axiom~B); here we can replace it by \cite[Theorem 66]{dCKS} which extended the Ng\^o support theorem to the complex analytic setting.\footnote{Although Axiom C+ is not needed in view of Theorem \ref{thm2.4}, it also holds.}

Recall the zero-section $s: B \hookrightarrow \overline{J}_\CC$. We say that the holomorphic symplectic form $\sigma$ is \emph{normalized} if the zero-section $s(B) \subset \overline{J}_\CC$ is Lagrangian with respect to $\sigma$, \emph{i.e.},
\[
\sigma|_{s(B)} = 0.
\]

\begin{lem} \label{lem:normalized}
    For a Lagrangian fibration $f: (\overline{J}_\CC, \sigma) \to B$, a normalized holomorphic symplectic form exists.
\end{lem}

\begin{proof}
   For a non-degenerate 2-form $\sigma$, a local tangent space calculation shows that
   \[
   \sigma' : = \sigma - f^* \omega
   \]
   is also non-degenerate if $\omega$ is any 2-form on the base $B$. In particular, for any holomorphic symplectic form $\sigma$, we have that
   \[
   \sigma_0 : = \sigma - f^* s^* \sigma
   \]
   is a normalized holomorphic symplectic form, where we  identify $s(B)$ with $B$ via the natural projection.
\end{proof}

Now we assume that $(\overline{J}_\CC, \sigma)$ is normalized. We consider the holomorphic symplectic manifold
\[
M:= \overline{J}^3_\CC, \quad \sigma_M:= p^*_1 \sigma +p_2^* \sigma - p_3^* \sigma.
\]
Here we consider the \emph{absolute} triple product, and $p_i$ are the natural projections from $M$ to the $i$-th factor. The following proposition concerning 
\[
\Xi \subset \overline{J}^3_{\CC/B} \subset M
\]
is the crucial observation of this section.

\begin{prop}\label{prop4.10}
    Assume that $(M,\sigma_M)$ is induced by a normalized holomorphic symplectic form $\sigma$ on $\overline{J}_\CC$. Then $\Xi \subset M$ is a Lagrangian with respect to $\sigma_M$.
\end{prop}

\begin{proof}
    Let $B^\circ \subset B$ be the open dense locus parameterizing smooth curves $\CC_b$; the graph of multiplication 
    \[
    \Gamma_{\mathrm{mult}}|_{B^\circ} \subset \Xi
    \]
    is open and dense of dimension $3g = \frac{1}{2}\dim M$. Therefore, it suffices to show that $\Gamma_{\mathrm{mult}}|_{B^\circ}$ is isotropic with respect to $\sigma_M$. 

    The restriction of $\overline{J}_\CC$ over $B^\circ$ is isomorphic to $T^*B^\circ/\Lambda$ with $\Lambda$ a lattice; this isomorphism is compatible with the multiplication. Furthermore, the normalization condition further ensures that the holomorphic symplectic form $\sigma_M$ is matched with the canonical one on $T^*B^\circ$. Therefore the proposition is reduced to the following standard fact in linear algebra.
    \medskip

    {\noindent \bf Fact:} Let $V$ be a finite-dimensional complex vector space with $\sigma$ the canonical symplectic form on $V\oplus V^*$. Then
    \[
    \left\{  \left((v,w_1), (v,w_2), (v, w_1+w_2) \right) \in \left(V\oplus V^* \right)^{\oplus 3}  \mid v\in V, \, w_1,w_2 \in V^\ast\right\}
    \]
is isotropic in 
\[
\left(\left(V\oplus V^* \right)^{\oplus 3}, p_1^* \sigma +p_2^* \sigma - p_3^* \sigma \right) \qedhere
\]
with $p_i$ the natural projection to the $i$-th component of $\left(V\oplus V^* \right)^{\oplus 3}$.
\end{proof}

The following is our main theorem.

\begin{thm}\label{sec4_last} \label{thm4.11}
Let $f: (\overline{J}_\CC, \sigma) \to B$ be a Lagrangian fibration with the convolution sheaf $\CK$. We have
\begin{equation}\label{con_purity_final}
\delta(e^{-\frac{1}{2}f^*c_1(\omega_B)}) \cup v(\CK) \in H_{\Xi}^{6g}(M, \BQ).
\end{equation}
In particular, Conjecture \ref{conj_conv} holds for $f: (\overline{J}_\CC, \sigma) \to B$.
\end{thm}

\begin{proof}
    The idea is to apply the Baranovsky--Ginzburg vanishing (Corollary \ref{cor3.9}) to the convolution sheaf $\CK$.
    
    First, by Proposition \ref{prop4.10}, the convolution sheaf $\CK$ is supported on the Lagrangian $\Xi \subset M$; furthermore, by Corollary \ref{cor4.8} it is the Cohen--Macaulay extension of the trivial line bundle on~$\Xi^\circ$ whose complement is of codimension $3$.
    
In order to apply Theorem \ref{thm3.8}, we need to check that $\CO_{\Xi^\circ}$ is admissible in the sense of (\ref{admissible}), \emph{i.e.}, the canonical bundle $\omega_{\Xi^\circ}$ is the restriction of a line bundle on $M$. 
\medskip

{\noindent \bf Claim:} The canonical bundle $\omega_{\Xi^\circ}$ is given by the pullback of $\omega^\vee_B$ via the natural projection $\Xi \to B$.

\medskip

To prove the claim, we consider the open subset $\Gamma_{\mathrm{mult}} \subset \Xi$ given by (\ref{mult_Xi}). Since it is isomorphic to $J_\CC \times_B J_\CC$ and the canonical bundle $\omega_{J_\CC}$ is trivial due to the existence of the holomorphic symplectic form $\sigma$, we have 
\[
\omega_{\Gamma_{\mathrm{mult}}} \simeq f_2^* \omega^\vee_B
\]
where $f_2: J_\CC \times_B J_\CC \to B$ is the natural projection. Since we know from Proposition \ref{prop4.5} that the complement of $\Gamma_{\mathrm{mult}}$ in $\Xi$ is of codimension 2, this isomorphism has to hold for the whole regular locus $\Xi^\circ \subset \Xi$.

Finally, the vanishing of Corollary \ref{cor3.9} gives exactly the desired convolution purity (\ref{con_purity_final}), which completes the proof.
\end{proof}

\begin{rmk}
    If $\omega_B$ is trivial, \emph{e.g.}~$B$ is an open subset of an affine space $\BC^N$, Theorem \ref{thm3.3} and Corollary \ref{BG_ana} are sufficient to deduce Theorem \ref{thm4.11}. On the other hand, the case of $B \simeq \BP^n$ requires the twisted version (Theorem \ref{thm3.8} and Corollary \ref{cor3.9}).
\end{rmk}

\section{Local theory} \label{sec5}

For any locally planar integral curve $C$, we realize its compactified Jacobian $\overline{J}_C$ as a fiber of a Lagrangian fibration $f: (\overline{J}_{\CC}, \sigma) \to B$,
\begin{equation} \label{eq:fiber}
\begin{tikzcd}
\overline{J}_C \arrow[d]\arrow[r, hook] & \overline{J}_{\CC} \arrow[d, "f"] \\
\{0\} \arrow[r, hook] & B,
\end{tikzcd}
\end{equation}
where both $\overline{J}_{\CC}$ and $B$ are connected complex manifolds. Theorem \ref{thm0.7} then applies to the fibration $f$ and yields the local Theorem \ref{thm0.8} by restricting to the fiber $\overline{J}_C$. We also discuss some interesting consequences of Theorem \ref{thm0.8}, including
\begin{enumerate}
    \item[(i)] a proof of the Lefschetz filtration conjecture (Theorem \ref{thm:MY}), and
    \item[(ii)] a generalized Beauville decomposition for $\overline{J}_C$ (Theorem \ref{thm_gen_BD}).
\end{enumerate}
Finally, we deduce Theorem \ref{thm0.9} from a variant of the construction for locally planar reduced curves.

\subsection{Overview}

The construction of \eqref{eq:fiber} will occupy Sections~\ref{sec5.2}-\ref{sec5.4}. It is divided in three steps.

\medskip
{\bf \noindent Step 1.} We embed the curve $C$ in a non-necessarily compact smooth complex surface $S$ with trivial canonical bundle. Here the surface $S$ is obtained by gluing local holomorphic symplectic surface neighborhoods of $C$. The analytic nature of $S$ is one reason for working in the analytic setting.

\medskip
{\bf \noindent Step 2.} We deform the curve $C$ as a proper 
complex analytic subspace of $S$ using the Douady space. By showing the injectivity of the semi-regularity map
\[
\delta: H^1(C, N_{C/S}) \to H^2_C(S, \CO_S),
\]
we deduce that the Douady space $\mathrm{Dou}(S)$ is smooth at the point $[C]$. Then, taking a small enough smooth neighborhood $B$ of $0 := [C] \in \mathrm{Dou}(S)$, we obtain a flat and proper universal family of curves $\pi: \CC \to B$ containing $C$ as a fiber.

As in Section \ref{sec4.1}, the analytic family $\pi: \CC \to B$ induces a morphism $\varphi_\pi: B \to \mathfrak{M}_g^{\mathrm{an}}$, which in turn yields the associated compactified Jacobian fibration
\[
f: \overline{J}_\CC: =  B \times_{\mathfrak{M}^{\mathrm{an}}_g} \overline{\mathfrak{J}}^{\mathrm{an}}_g \to B
\]
containing $\overline{J}_C$ as a fiber.

\medskip
{\bf \noindent Step 3.} We show that the relative compactified Jacobian $\overline{J}_{\CC}$ is smooth and admits a natural holomorphic symplectic form $\sigma$, normalized in the sense of Lemma \ref{lem:normalized}, for which the fibration $f: \overline{J}_{\CC} \to B$ is Lagrangian.

The proof is essentially copied from Mukai \cite{Muk} and Donagi--Markman \cite{DoMa}, with only minor modifications.

\subsection{Holomorphic symplectic surface embedding} \label{sec5.2}

The precise goal of this section is to construct the following embedding.

\begin{prop} \label{prop:gluing}
    For any reduced projective locally planar curve $C$, there exists a non-necessarily compact smooth complex surface $S$ carrying a non-degenerate $2$-form~$\sigma_S$, together with a closed embedding
    \[
    i: C \hookrightarrow S.
    \]
    In particular, we have
    \[
    \omega_S \simeq \CO_S, \quad N_{C/S} \simeq \omega_C
    \]
    where $\omega_C$ is the dualizing sheaf of $C$.
\end{prop}

If $C$ is nonsingular, we have the zero-section embedding $C \hookrightarrow T^*C$. The latter carries the canonical $2$-form: if $t$ is a local coordinate of $C$ and $\xi$ is the corresponding cotangent coordinate, then it is $d\xi \wedge dt$.

When $C$ has planar singularities, the idea is to glue the cotangent bundle of the regular locus~$T^*C^{\mathrm{reg}}$ with a small holomorphic symplectic surface neighborhood of every singular point~$p \in C^{\mathrm{sing}}$ while matching the $2$-forms; \emph{c.f.}~\cite[Example 1.2(a)]{BK} for a treatment in the nodal case. Since there are only finitely many singular points and the gluing is obviously local, we may assume that $C^{\mathrm{sing}}$ consists of a single point $p$.

\begin{proof}[Proof of Proposition \ref{prop:gluing}]
Local planarity means that analytic-locally around $p$, we can write $C$ as a reduced plane curve
\begin{equation*} \label{eq:loceq}
\{F(x, y) = 0\} \subset \BB \subset \mathbb{C}^2,
\end{equation*}
where $\BB$ is an open subset of $\mathbb{C}^2$ equipped with the $2$-form $dx \wedge dy$. To separate the different branches around $p$, we consider the normalization $\nu: \widetilde{C} \to C$ and label the branches corresponding to the finite set $\nu^{-1}(p)$. For the $j$-th branch, choose a small enough coordinate~disc $\{|t_j| < d_j\}$ centered at $0$ whose image under $\nu$ is contained in $\BB$. In particular, $\nu$ maps the punctured disc $\{0 < |t_j| <d_j \}$ biholomorphically onto an open subset $\nu(\{0 < |t_j| <d_j \}) \subset C^{\mathrm{reg}}$. Up to shrinking $d_j$ we may assume that the punctured discs have pairwise disjoint images under~$\nu$.

    We choose two more numbers $0 < b_j < c_j < d_j$ for each $j$, and set
    \[
    p \in C_p := \bigcup_j \nu(\{|t_j| < b_j\}) \subset C, \quad C^\circ := C \setminus \bigcup_{j}\nu(\{|t_j| \leq c_j\}) \subset C^{\mathrm{reg}}.
    \]
    The two open subsets $C_p$ and $C^\circ$ are disjoint. This isolates a small neighborhood of the singularity $p$ (corresponding to $\{|t_j| < b_j\}$) from an open subset of~$C^{\mathrm{reg}}$ (corresponding to $\{|t_j| > c_j\})$.

    We now build the two surface neighborhoods $U$ and $V$ for the gluing. First, we set
    \[
    U := T^*C^\circ \to C^\circ,
    \]
    which has local coordinates $(t_j, \xi_j)$ over $\{c_j < |t_j| < d_j\}$ and the $2$-form $d\xi_j \wedge dt_j$.
    Next, we choose for each $j$ a number $0 < a_j < b_j$ and up to shrinking the interval $(a_j,d_j)$, we find a local Darboux neighborhood $V_j \subset \BB$ containing $\nu(\{a_j < |t_j| < d_j\})$ as the zero-section:
    \[
    \begin{tikzcd}
        V_j \arrow[r, hook]\arrow[d, "q_j"] & \BB. \\
        \{a_j < |t_j| < d_j\} \arrow[u, bend left, "\nu"]
    \end{tikzcd}
    \]
    We may also assume that the $V_j$ are pairwise disjoint. Furthermore, we choose a small enough neighborhood $V_p \subset \BB$ of $C_p$ satisfying
    \begin{equation*} \label{eq:intempty}
    V_p \cap C = C_p, \quad V_p \cap q_j^{-1}(\{c_j < |t_j| < d_j\}) = \emptyset.
    \end{equation*}
    We define
    \[
    V:= V_p \cup\bigcup_j V_j \subset \BB
    \]
    which inherits from $\BB$ the $2$-form $dx \wedge dy$.

    Finally, the surface $S$ is glued from $U$ and $V$ along the pairwise disjoint Darboux neighborhoods on both sides, over the open annuli $\{c_j < |t_j| < d_j\}$ for all~$j$. It contains $C$ as a closed analytic subspace, and carries a non-degenerate $2$-form $\sigma_S$ obtained by gluing the $2$-forms on~$U$ and $V$. It is straightforward to check that $S$ is (second-)countable and Hausdorff.
\end{proof}

\subsection{Deforming the curve}

For an embedding $i:C \hookrightarrow S$ of a reduced projective curve in a smooth complex surface, without an algebraic compactification of $S$ we cannot access the deformations of~$C$ in $S$ through linear systems. Instead, we use the Douady space \cite{Dou} which is a complex analytic analogue of the Hilbert scheme.

Let $[C]$ denote the corresponding point in the Douady space $\mathrm{Dou}(S)$ parameterizing proper analytic subspaces of $S$. It is standard deformation theory that the tangent space of $\mathrm{Dou}(S)$ at $[C]$ is
\[
T_{[C]}\mathrm{Dou}(S) \simeq H^0(C, N_{C/S}),
\]
and that obstructions lie in $H^1(C, N_{C/S})$. Moreover, there is the \emph{semi-regularity map}
\begin{equation} \label{eq:semir}
\delta: H^1(C, N_{C/S}) \to H^2_C(S, \CO_S)
\end{equation}
which takes value in the local cohomology with support $C$, and which is obtained from the exact sequence
\[
0 \to \CO_S \to \CO_S(C) \to i_*N_{C/S} \to 0.
\]
Introduced by Severi, the semi-regularity map has been generalized to various settings in \cite{KoSp, Bloch, BF}. The following version of the semi-regularity theorem is taken from \cite[Theorem~7.10 and Remark 7.11(1)(2)]{BF}.

\begin{thm}[{Buchweitz--Flenner \cite{BF}}]
    Let $C$ be a reduced projective curve embedded in a smooth complex surface $S$. If the map $\delta$ in \eqref{eq:semir} is injective, then $\mathrm{Dou}(S)$ is smooth at $[C]$.
\end{thm}

In the situation of Proposition \ref{prop:gluing}, by $N_{C/S} \simeq \omega_C$ we have
\[
H^1(C, N_{C/S}) \simeq H^1(C, \omega_C) \simeq \BC,
\]
so injectivity of the map $\delta$ is easier to achieve. In fact, adjunction and Serre duality show that it is always the case.

\begin{prop}
    For any $i: C \hookrightarrow S$ as in Proposition \ref{prop:gluing}, the semi-regularity map $\delta$ in \eqref{eq:semir} is injective. In particular, the Douady space $\mathrm{Dou}(S)$ is smooth at $[C]$ of dimension
    \[
    \dim_{[C]}\mathrm{Dou}(S) = \dim H^0(C, \omega_C) = g
    \]
    where $g$ is the arithmetic genus of $C$.
\end{prop}

\begin{proof}
    The non-degenerate $2$-form $\sigma_S$ induces an isomorphism $\sigma_S: \CO_S \xrightarrow{\simeq} \omega_S$ which then yields a commutative diagram
    \begin{equation} \label{eq:ses}
    \begin{tikzcd}
        0 \arrow[r] & \CO_S \arrow[r] \arrow[d, "\sigma_S", "\simeq"']& \CO_S(C) \arrow[r] \arrow[d, "\sigma_S", "\simeq"']& i_*N_{C/S} \arrow[r] \arrow[d, "\sigma_S", "\simeq"']& 0 \\
        0 \arrow[r] & \omega_S \arrow[r] & \omega_S(C) \arrow[r] & i_*\omega_C \arrow[r] & 0.
    \end{tikzcd}
    \end{equation}
    Hence it suffices to show the injectivity of the boundary map
    \[
    \delta': H^1(C, \omega_C) \to H^2_C(S, \omega_S).
    \]
    We consider the compositions
    \begin{equation*} \label{eq:compactsupp}
    H^1(C, \omega_C) \xrightarrow{\delta'} H^2_C(S, \omega_S) \to H^2_c(S, \omega_S) \xrightarrow{\mathrm{tr}_S} \BC
    \end{equation*}
    where the third term is the cohomology with compact support, and $\mathrm{tr}_S$ is the (Serre) trace map.
    By Serre duality (see \emph{e.g.}~\cite[Th\'eor\`eme 2]{RR}), there is a perfect pairing
    \begin{equation*} \label{eq:yoneda}
    H^1(S, i_*\omega_C) \times \mathrm{Ext}_S^1(i_*\omega_C, \omega_S) \to H^2_C(S, \omega_S) \to H^2_c(S, \omega_S) \xrightarrow{\mathrm{tr}_S} \BC.
    \end{equation*}
    Here $\mathrm{Ext}_S^1(i_*\omega_C, \omega_S)$ is $1$-dimensional generated by the extension class of the bottom row of~\eqref{eq:ses}, and the first arrow is the Yoneda pairing. Pairing
    \[
    H^1(S, i_*\omega_C) \simeq H^1(C, \omega_C)
    \]
    with the generator of $\mathrm{Ext}_S^1(i_*\omega_C, \omega_S)$ is naturally identified with the boundary map $\delta'$. This shows the injectivity of $\delta'$ and $\delta$.
\end{proof}

Still as in Proposition \ref{prop:gluing}, let $B$ be a smooth connected neighborhood of~$0:= [C] \in \mathrm{Dou}(S)$ supporting reduced curves. We thus obtain a flat and proper family $\pi: \CC \to B$ of locally planar reduced curves containing $C$ as a fiber,
\begin{equation} \label{eq:douadynbhd}
\begin{tikzcd}
C \arrow[d]\arrow[r, hook] & \CC \arrow[d, "\pi"] \\
\{0\} \arrow[r, hook] & B.
\end{tikzcd}
\end{equation}
After further shrinking $B$, \emph{e.g.}~by requiring an analytic section through the regular locus of every irreducible component of $C$, we may assume that $\pi: \CC \to B$ is projective.

\subsection{Lagrangian compactified Jacobian fibration} \label{sec5.4}

We concentrate on locally planar integral curves in this section, postponing the discussion of reduced curves to Section \ref{sec5.6}.

Let $C$ be any locally planar integral curve of arithmetic genus $g$, and let $i: C \hookrightarrow S$, $\pi: \CC \to B$ be as in Proposition \ref{prop:gluing} and \eqref{eq:douadynbhd}, respectively. Up to shrinking $B$, we further assume that $\pi$ only has integral fibers. Consider the associated compactified Jacobian fibration
\begin{equation} \label{eq:jacfib}
f: \overline{J}_\CC: =  B \times_{\mathfrak{M}^{\mathrm{an}}_g} \overline{\mathfrak{J}}^{\mathrm{an}}_g \to B,
\end{equation}
which is a flat projective morphism with $\overline{J}_C$ its fiber over $0 \in B$. The following proposition completes the construction of the Lagrangian compactified Jacobian fibration \eqref{eq:fiber}.

\begin{prop} \label{prop:holsym}
    The total space $\overline{J}_\CC$ in \eqref{eq:jacfib} is smooth of dimension $2g$ and equipped with a normalized holomorphic symplectic form $\sigma$. The fibration $(f, \sigma): \overline{J}_{\CC} \to B$ is Lagrangian.
\end{prop}

\begin{proof}
    The proof is an adaptation of the arguments in \cite{Muk, DoMa} to the analytic setting, with a possibly noncompact ambient surface $S$. We first prove smoothness and then construct the holomorphic symplectic form.

    \medskip
    {\bf \noindent Step 1.}
    For $b \in B$, let $i_b: \CC_b \hookrightarrow S$ denote the embedding of the curve $\CC_b$, and let $(F, \CC_b)$ be a point on the relative compactified Jacobian $\overline{J}_\CC$ corresponding to a rank $1$ degree $0$ torsion free sheaf $F$ on~$\CC_b$. We begin with the observation that the local deformation functor of the total space~$\overline{J}_\CC$ at $(F, \CC_b)$ is naturally identified with the local deformation functor of $i_{b*}F$ as a coherent sheaf with proper $1$-dimensional support on $S$.\footnote{Here we may use a local section of $\pi: \CC \to B$ to rigidify the deformation functors in order to avoid compactified Jacobian stacks or sheaf stacks.} Indeed, any Artinian deformation of~$(F, \CC_b)$ pushes forward to a deformation of $i_{b*}F$; on the other hand, an Artinian deformation of $i_{b*}F$ remembers how the curve~$\CC_b$ deforms via the Fitting support.

    As a result, the tangent space of $\overline{J}_\CC$ at $(F, \CC_b)$ is identified as
    \begin{equation} \label{eq:tangentJ}
    T_{(F, \CC_b)}\overline{J}_\CC \simeq \mathrm{Ext}^1_S(i_{b*}F, i_{b*}F),
    \end{equation}
    and obstructions to deforming $(F, \CC_b)$ (equivalently $i_{b*}F$) lie in $\mathrm{Ext}^2_S(i_{b*}F, i_{b*}F)$. We now invoke a version of the semi-regularity theorem for sheaves in \cite[Theorem 7.3 and Remark~7.5(1)]{BF}, which asserts that $\overline{J}_\CC$ is smooth at $(F, \CC_b)$ if the (derived) trace map
    \begin{equation*} \label{eq:traceF}
    \mathrm{tr}_{i_{b*}F}: \mathrm{Ext}^2_S(i_{b*}F, i_{b*}F) \to H^2_{\CC_b}(S, \CO_S)
    \end{equation*}
    taking value in the local cohomology with support $\CC_b$ is injective.

    Injectivity of $\mathrm{tr}_{i_{b*}F}$ follows from Serre duality and the fact that $F$ is simple: under the non-degenerate $2$-form $\sigma_S: \CO_S \xrightarrow{\simeq} \omega_S$, we have a commutative diagram
    \[
    \begin{tikzcd}
        \mathrm{Ext}^2_S(i_{b*}F, i_{b*}F) \arrow[d, "\sigma_S", "\simeq"'] \arrow[r, "\mathrm{tr}_{i_{b*}F}"] & H^2_{\CC_b}(S, \CO_S) \arrow[d, "\sigma_S", "\simeq"'] \\
        \mathrm{Ext}^2_S(i_{b*}F, i_{b*}F \otimes \omega_S) \arrow[r, "\mathrm{tr}_{i_{b*}F}'"] & H^2_{\CC_b}(S, \omega_S) \arrow[r] & H^2_c(S, \omega_S) \arrow[r, "\mathrm{tr}_S"] & \BC.
    \end{tikzcd}
    \]
    Again by Serre duality (see \emph{e.g.}~\cite[Th\'eor\`eme 2]{RR}), there is a perfect pairing
    \[
    \mathrm{Hom}_S(i_{b*}F, i_{b*}F) \times \mathrm{Ext}^2_S(i_{b*}F, i_{b*}F \otimes \omega_S) \to H^2_{\CC_b}(S, \omega_S) \to H^2_c(S, \omega_S) \xrightarrow{\mathrm{tr}_S} \BC
    \]
    where the first arrow is the Yoneda pairing composed with $\mathrm{tr}_{i_{b*}F}'$. Since $F$ is a simple sheaf on~$\CC_b$, we have
    \[
    \mathrm{Hom}_S(i_{b*}F, i_{b*}F) \simeq \BC
    \]
    and pairing with $1 \in \BC$ shows the injectivity of $\mathrm{tr}_{i_{b*}F}'$ and $\mathrm{tr}_{i_{b*}F}$. This proves the smoothness of $\overline{J}_\CC$. The dimension of $\overline{J}_\CC$ is $2g$ since both the base $B$ and the fibers are of dimension $g$.

    \medskip
    {\bf \noindent Step 2.}
    Following Mukai \cite{Muk}, we define a non-degenerate $2$-form $\sigma_{\mathrm{Mukai}}$ on $\overline{J}_\CC$ which, expressed in terms of the tangent space \eqref{eq:tangentJ}, is given by
    \begin{multline*}
    \mathrm{Ext}^1_S(i_{b*}F, i_{b*}F) \times \mathrm{Ext}^1_S(i_{b*}F, i_{b*}F) \to \mathrm{Ext}^2_S(i_{b*}F, i_{b*}F) \xrightarrow{\mathrm{tr}_{i_{b*}F}} H^2_{\CC_b}(S, \CO_S) \\
    \xrightarrow[\simeq]{\sigma_S} H^2_{\CC_b}(S, \omega_S) \to H^2_c(S, \omega_S) \xrightarrow{\mathrm{tr}_S} \BC.
    \end{multline*}
    Here non-degeneracy follows from Serre duality, and the graded commutativity of the (derived) trace map shows that $\sigma_{\mathrm{Mukai}}$ is anti-symmetric. Moreover, if $F$ is a line bundle on $\CC_b$, then the tangent bundle of~$\overline{J}_{\CC_b}$ at $[F]$ is identified as
    \[
    T_{[F]}\overline{J}_{\CC_b} \simeq \mathrm{Ext}^1_{\CC_b}(F, F) \simeq H^1(\CC_b, \CO_{\CC_b}).
    \]
    From the vanishing $H^2(\CC_b, \CO_{\CC_b}) = 0$ we see that $f: \overline{J}_{\CC} \to B$ is Lagrangian with respect to~$\sigma_{\mathrm{Mukai}}$. As in Lemma \ref{lem:normalized}, we can normalize $\sigma_{\mathrm{Mukai}}$ by setting
    \begin{equation} \label{eq:normmukai}
    \sigma:= \sigma_{\mathrm{Mukai}} - f^*s^*\sigma_{\mathrm{Mukai}}
    \end{equation}
    where $s: B \hookrightarrow \overline{J}_{\CC}$ is the zero-section.

    It remains to verify that $\sigma$ is a closed $2$-form, and this can be done over the locus supporting smooth fibers
    \[
    B^{\mathrm{sm}} \subset B \subset \mathrm{Dou}(S).
    \]
    In \cite[Section 8]{DoMa}, Donagi and Markman constructed a normalized holomorphic symplectic form $\sigma_{\mathrm{DM}}$ (in particular closed) on the total space of the relative Jacobian $\overline{J}_{\CC}|_{B^{\mathrm{sm}}}$, and their argument is analytic in nature. We can also show that $\sigma_{\mathrm{DM}}$ agrees with the restriction of~$\sigma$ in~\eqref{eq:normmukai} over $B^{\mathrm{sm}}$: indeed, consider the tangent sequence at the point $(F, \CC_b)$ with $[\CC_b] \in B^{\mathrm{sm}}$,
    \[
    0 \to T_{[F]}J_{\CC_b} \to T_{(F, \CC_b)}\overline{J}_\CC \to T_{[\CC_b]}B \to 0.
    \]
    It is given by the local-to-global $\mathrm{Ext}$ sequence
    \[
    0 \to H^1(S, \CH\mathrm{om}_S(i_{b*}F, i_{b*}F)) \to \mathrm{Ext}_S^1(i_{b*}F, i_{b*}F) \to H^0(S, \CE\mathrm{xt}_S^1(i_{b*}F, i_{b*}F)) \to 0,
    \]
    and is naturally identified as
    \[
    0 \to H^1(\CC_b, \CO_{\CC_b}) \to \mathrm{Ext}_S^1(i_{b*}F, i_{b*}F) \to H^0(\CC_b, N_{\CC_b/S}) \to 0.
    \]
    The $2$-form $\sigma_{\mathrm{Mukai}}$ (equivalently, $\sigma$) induces a perfect pairing between $T_{[F]}J_{\CC_b}$ and $T_{[\CC_b]}B$:
    \begin{multline*}
    H^1(S, \CH\mathrm{om}_S(i_{b*}F, i_{b*}F)) \times H^0(S, \CE\mathrm{xt}_S^1(i_{b*}F, i_{b*}F)) \to H^2_{\CC_b}(S, \CO_S) \\
    \xrightarrow[\simeq]{\sigma_S} H^2_{\CC_b}(S, \omega_S) \to H^2_c(S, \omega_S) \xrightarrow{\mathrm{tr}_S} \BC,
    \end{multline*}
    which is naturally identified with the Serre duality pairing
    \begin{equation} \label{eq:serrecurve}
    H^1(\CC_b, \CO_{\CC_b}) \times H^0(\CC_b, N_{\CC_b/S}) \to H^1(\CC_b, N_{\CC_b/S}) \xrightarrow[\simeq]{\sigma_S} H^1(\CC_b, \omega_{\CC_b}) \xrightarrow{\mathrm{tr}_{\CC_b}} \BC.
    \end{equation}
    Meanwhile, the perfect pairing \eqref{eq:serrecurve} is precisely the one used to define $\sigma_{\mathrm{DM}}$ in \cite[Section 8.3]{DoMa}. Applying the uniqueness criterion of \cite[Lemma 7.2]{DoMa}, we conclude the identity
    \[
    \sigma|_{B^{\mathrm{sm}}} = \sigma_{\mathrm{DM}}
    \]
    which implies the closedness of $\sigma|_{B^{\mathrm{sm}}}$, as well as the closedness of $\sigma$. The proof of the proposition is complete.
\end{proof}

\begin{rmk}
    For an arbitrary embedding of an integral projective curve $C$ in a smooth holomorphic symplectic surface $(S, \sigma_S)$, the $2$-form $\sigma_{\mathrm{Mukai}}$ constructed for the fibration~\eqref{eq:jacfib} is not always normalized. A typical example is the embedding of a nonsingular genus~$2$ curve $C$ in its Jacobian $J_C$. Here the family \eqref{eq:douadynbhd} is the translation family of $C$, and \eqref{eq:jacfib} is the first projection $p_1: J_C \times J_C \to J_C$. One can show that
    \[
    \sigma_{\mathrm{Mukai}} = p_2^*\sigma_{J_C} - \mathrm{mult}^*\sigma_{J_C}, \quad \sigma = \sigma_{\mathrm{DM}} = p_1^*\sigma_{J_C} + p_2^*\sigma_{J_C} - \mathrm{mult}^*\sigma_{J_C},
    \]
    where $p_2$ is the second projection, $\mathrm{mult}$ is the multiplication map, and $\sigma_{J_C}$ is the given non-degenerate~$2$-form on $J_C$.
\end{rmk}

\subsection{Proofs of Theorem \ref{thm0.8} and the Lefschetz filtration conjecuture}

We first deduce Theorem \ref{thm0.8} from Theorem \ref{thm0.7}.

Let $C$ be a locally planar integral curve of arithmetic genus $g$, and let $\overline{J}_C$ be its compactified Jacobian. We recall the (canonical) perverse filtration from \cite{MY}: in the algebraic setting, choose any relative compactified Jacobian $f: \overline{J}_{\CC} \to B$ with both $\overline{J}_{\CC}$ and $B$ nonsingular irreducible varieties, and which contains $\overline{J}_C$ as the fiber over $0 \in B$. The perverse filtration
\[
P_0H^*(\overline{J}_C, \BQ) \subset P_1H^*(\overline{J}_C, \BQ) \subset \cdots \subset P_{2g}H^*(\overline{J}_C, \BQ) = H^*(\overline{J}_C, \BQ).
\]
is defined via the perverse truncation functor and restriction
\begin{equation*} \label{eq:defperv}
P_iH^*(\overline{J}_C, \BQ) := \left({^\Fp}\tau_{\leq i + \dim B}(Rf_*\BQ_{\overline{J}_{\CC}})\right)_0.
\end{equation*}
It was shown in \cite[Theorem 1.1]{MY} that the filtration is independent of the chosen family, and the proof actually shows that our complex analytic family $f: (\overline{J}_{\CC}, \sigma) \to B$ in \eqref{eq:fiber} yields the same perverse filtration. The crucial ingredients are the smoothness of $\overline{J}_{\CC}$ and $B$ and the full support property, both of which are satisfied.

Applying Theorem \ref{thm0.7} to the Lagrangian fibration $f: (\overline{J}_\CC,\sigma) \to B$, we obtain the following generalization of Theorem \ref{thm0.8} simply by restricting to $0 \in B$.

\begin{thm} \label{thm:splitting}
    For any locally planar integral curve $C$, the cohomology of the compactified Jacobian is a bigraded $\BQ$-algebra splitting the perverse filtration:
    \begin{equation} \label{eq:bigradeC}
    H^*(\overline{J}_C, \BQ) = \bigoplus_{k,d} H_{(k)}^d(\overline{J}_C, \BQ), \quad  P_i H^d(\overline{J}_C, \BQ) = \bigoplus_{k\leq i} H_{(k)}^d(\overline{J}_C, \BQ).
    \end{equation}
\end{thm}

Note that by the multiplicativity of $P_\bullet H^*(\overline{J}_C, \BQ)$, the associated graded
\[
\mathrm{Gr}_\bullet^PH^*(\overline{J}_{C}, \BQ) =    \bigoplus_{k,d} \mathrm{Gr}_k^PH^d(\overline{J}_{C}, \BQ)
\]
inherits from $H^*(\overline{J}_C, \BQ)$ a cup product denoted $\cupbar$, making it a bigraded $\BQ$-algebra. Theorem~\ref{thm:splitting} thus provides an isomorphism of bigraded $\BQ$-algebras
\begin{equation} \label{eq:isombigraded}
(H^*(\overline{J}_C, \BQ), \cup) \xrightarrow{\simeq} (\mathrm{Gr}_\bullet^PH^*(\overline{J}_{C}, \BQ), \cupbar), \quad H_{(k)}^d(\overline{J}_C, \BQ) \xrightarrow{\simeq} \mathrm{Gr}_k^PH^d(\overline{J}_{C}, \BQ).
\end{equation}

A direct consequence of Theorem \ref{thm:splitting} is a proof of the Lefschetz filtration conjecture \cite[Conjecture 2.17]{MY}, whose statement we now recall. Let $\CF$ denote the (normalized) universal sheaf on $C \times \overline{J}_C$, and let $p_{\overline{J}_C}: C \times \overline{J}_C \to \overline{J}_C$ be the projection. We define the \emph{theta divisor} class as usual
\[
\theta := -c_1(\mathrm{det}(Rp_{\overline{J}_{C}*}\CF)) \in H^2(\overline{J}_C, \BQ).
\]
Consider the Jacobson--Morozov filtration $L_\bullet H^*(\overline{J}_C, \BQ)$ induced by cupping with $\theta$, which is the unique increasing filtration characterized by
\[
\theta \cup L_i H^*(\overline{J}_C, \BQ) \subset L_{i - 2}H^*(\overline{J}_C, \BQ), \quad \theta^i\cup{} : \mathrm{Gr}_i^L H^*(\overline{J}_C, \BQ) \xrightarrow{\simeq} \mathrm{Gr}_{-i}^L H^*(\overline{J}_C, \BQ).
\]
We turn it into a decreasing filtration $L^\bullet H^*(\overline{J}_C, \BQ)$, called the \emph{Lefschetz filtration}, by setting
\[
L^iH^*(\overline{J}_C, \BQ) := L_{g - i} H^*(\overline{J}_C, \BQ).
\]

\begin{conj}[{\cite[Conjecture 2.17]{MY}}] \label{conj:MY}
The perverse filtration $P_\bullet H^*(\overline{J}_C, \BQ)$ and the Lefschetz filtration $L^\bullet H^*(\overline{J}_C, \BQ)$ are opposite to each other. 
\end{conj}

\begin{thm} \label{thm:MY}
    The bigraded $\BQ$-algebra \eqref{eq:bigradeC} satisfies
    \[
    L^iH^*(\overline{J}_C, \BQ) = \bigoplus_{k \geq i} H^*_{(k)}(\overline{J}_C, \BQ).
    \]
    In particular, Conjecture \ref{conj:MY} holds for any locally planar integral curve $C$.
\end{thm}

\begin{proof}
    We first prove the purity $\theta \in H^2_{(2)}(\overline{J}_C, \BQ)$ with respect to the perversity grading. In fact, the perverse filtration $P_\bullet H^2(\overline{J}_C, \BQ)$ is trivial, \emph{i.e.},
    \begin{equation} \label{eq:p1h2}
    P_1H^2(\overline{J}_C, \BQ) = 0.
    \end{equation}
    This follows from the relative Hard Lefschetz theorem for the projective family $f: \overline{J}_\CC \to B$. Indeed, relative Hard Lefschetz gives isomorphisms
    \begin{equation*} \label{eq:relHL}
    \mathrm{Gr}^P_kH^2(\overline{J}_C, \BQ) \xrightarrow{\simeq} \mathrm{Gr}_{2g - k}^PH^{2 + 2g - 2k}(\overline{J}_C, \BQ).
    \end{equation*}
    The right-hand side vanishes for $k = 0$ for dimension reasons, and for $k = 1$ since $H^{2g}(\overline{J}_C, \BQ)$ is $1$-dimensional of perversity $2g$ (here we use that $\overline{J}_C$ irreducible and projective). We deduce
    \[
    \mathrm{Gr}^P_0H^2(\overline{J}_C, \BQ) = \mathrm{Gr}^P_1H^2(\overline{J}_C, \BQ) = 0
    \]
    and hence
    \[
    H^2_{(0)}(\overline{J}_C, \BQ) = H^2_{(1)}(\overline{J}_C, \BQ) = 0.
    \]

    By the purity of $\theta$ and the multiplicativity of Theorem~\ref{thm:splitting}, we have a commutative diagram
    \[
    \begin{tikzcd}
        H^d_{(k)}(\overline{J}_C, \BQ) \arrow[r, "\theta \cup {}"] \arrow[d, "\simeq"] & H^{d + 2}_{(k + 2)}(\overline{J}_C, \BQ) \arrow[d, "\simeq"] \\
        \mathrm{Gr}_k^PH^d(\overline{J}_C, \BQ) \arrow[r, "\theta \cupbar {}"] & \mathrm{Gr}_{k + 2}^PH^{d + 2}(\overline{J}_C, \BQ),
    \end{tikzcd}
    \]
    where both vertical isomorphisms are given by \eqref{eq:isombigraded}, and both horizontal arrows are bigraded. We conclude that \eqref{eq:isombigraded} is also an isomorphism of bigraded $\BQ[\theta]$-modules. 

    Now since $\theta$ can be extended to the whole family $f: \overline{J}_\CC \to B$ and comes from a relative ample line bundle, relative Hard Lefschetz applies to $\theta$ and yields isomorphisms
    \[
    \theta^{g - k} \cupbar {}: \mathrm{Gr}^P_kH^d(\overline{J}_C, \BQ) \xrightarrow{\simeq} \mathrm{Gr}_{2g - k}^PH^{d + 2g - 2k}(\overline{J}_C, \BQ).
    \]
    This and elementary linear algebra describe the Jacobson--Morozov filtration on $\mathrm{Gr}^PH^*(\overline{J}_C, \BQ)$ induced by $\theta \cupbar {}$, which is
    \[
    L_i \mathrm{Gr}^PH^*(\overline{J}_C, \BQ) = \bigoplus_{k \geq g - i} \mathrm{Gr}^P_kH^*(\overline{J}_C, \BQ).
    \]
    The corresponding decreasing filtration is
    \[
    L^i \mathrm{Gr}^PH^*(\overline{J}_C, \BQ) = L_{g - i} \mathrm{Gr}^PH^*(\overline{J}_C, \BQ) = \bigoplus_{k \geq i} \mathrm{Gr}^P_kH^*(\overline{J}_C, \BQ).
    \]
    Since \eqref{eq:isombigraded} is an isomorphism of bigraded $\BQ[\theta]$-modules, we also find
    \[
        L^iH^*(\overline{J}_C, \BQ) = \bigoplus_{k \geq i} H^*_{(k)}(\overline{J}_C, \BQ). \qedhere
    \]
\end{proof}

\begin{rmk}
    We make a few remarks regarding the uniqueness of the multiplicative decomposition~\eqref{eq:bigradeC} and past literature.
    \begin{enumerate}
        \item[(i)] The validity of Conjecture \ref{conj:MY} gives a new characterization of \eqref{eq:bigradeC} as a bigraded~$\BQ$-vector space:
        \begin{equation} \label{eq:MY}
        H^*(\overline{J}_C, \BQ) = \bigoplus_{k,d} H_{(k)}^d(\overline{J}_C, \BQ), \quad H_{(k)}^d(\overline{J}_C, \BQ) = P_kH^d(\overline{J}_C, \BQ) \cap L^kH^d(\overline{J}_C, \BQ).
        \end{equation}
        Theorem \ref{thm:splitting} further proves the multiplicativity of \eqref{eq:MY}.

        The proof of Theorem \ref{thm:MY} uses nothing but the bigrading and multiplicativity. In other words, any bigraded $\mathbb{Q}$-algebra splitting of $P_\bullet H^*(\overline{J}_C, \BQ)$ necessarily coincides with \eqref{eq:MY}. Hence there is a unique chance of getting the ``right'' splitting, either for the purpose of multiplicativity or for Conjecture \ref{conj:MY}.

        \item[(ii)] In \cite{Ren}, Rennemo constructed using (nested) Hilbert schemes of $C$ another bigraded~$\mathbb{Q}$-vector space splitting
        \begin{equation} \label{eq:rennemo}
        H^*(\overline{J}_C, \BQ) = \bigoplus_{k,d} D_kH^d(\overline{J}_C, \BQ), \quad  P_i H^d(\overline{J}_C, \BQ) = \bigoplus_{k\leq i} D_kH^d(\overline{J}_C, \BQ),
        \end{equation}
        and asked for its multiplicativity \cite[Question 1.4]{Ren}. The question motivates our study of multiplicative decompositions. However, we can show that \eqref{eq:rennemo} is \emph{genuinely} different from our decomposition \eqref{eq:bigradeC} in most cases.

        We provide a short argument and refer to \cite{Ren} for the notation. Recall that Rennemo first constructed a bigrading on the homology $H_*(\overline{J}, \BQ)$ via the following diagram
        \begin{equation*} \label{eq:rencons}
        \begin{tikzcd}
            W \arrow[d, "\mathrm{aj}_*", "\simeq"'] \arrow[r, hook] & \displaystyle\bigoplus_{k, d}H_d(C^{[k]}, \BQ). \\
            H_*(\overline{J}_C, \BQ)
        \end{tikzcd}
        \end{equation*}
        Here the subspace $W$ is the intersection of two kernels of Nakajima annihilation operators, which inherits a bigrading from the homology of the Hilbert schemes $C^{[k]}$. The bigrading is passed on to $H_*(\overline{J}, \BQ)$ via the Abel--Jacobi map $\mathrm{aj}: C^{[k]} \to \overline{J}_C$ and yields
        \[
        H_*(\overline{J}_C, \BQ) = \displaystyle\bigoplus_{k,d} D_kH_d(\overline{J}_C, \BQ).
        \]
        Finally, \eqref{eq:rennemo} is defined as the bigrading on the dual vector space.

        The difference between \eqref{eq:bigradeC} and \eqref{eq:rennemo} can be explained using a singular point $p$ of~$C$. Consider the punctual Hilbert scheme $C^{[3]}_p \subset C^{[3]}$. It is standard fact that
        \[
        \dim C^{[3]}_p = \begin{cases} 1 & \textrm{if }\mathrm{mult}_p(C) \leq 2 \\ 2 & \textrm{if } \mathrm{mult}_p(C) \geq 3.\end{cases}
        \]
        Now suppose $\mathrm{mult}_p(C) \geq 3$. We thus obtain a cycle class $[C^{[3]}_p] \in H_4(C^{[3]}, \BQ)$ which is easily shown to lie in the subspace $W$. It follows that
        \[
        \mathrm{aj}_*[C^{[3]}_p] \in D_3H_4(\overline{J}_C, \BQ).
        \]

        On the cohomology side, we have $\theta \in D_2H^2(\overline{J}_C, \BQ)$ as $P_\bullet H^2(\overline{J}_C, \BQ)$ is shown to be trivial in the proof of Theorem \ref{thm:MY}. We also find
        \[
        \theta^2 \cap \mathrm{aj}_*[C^{[3]}_p] > 0
        \]
        since $\theta$ comes from an ample line bundle and $\mathrm{aj}_*[C^{[3]}_p]$ is an effective cycle class. By the definition of \eqref{eq:rennemo}, we conclude that $\theta^2$ must have a nontrivial summand in~$D_3H^4(\overline{J}_C, \BQ)$, and that
        \[
        \theta^2 \notin D_4H^4(\overline{J}_C, \BQ).
        \]

        This shows that the decomposition \eqref{eq:rennemo} is almost never multiplicative, as long as there is a singular point of multiplicity $\geq 3$. A typical such example (see \emph{e.g.}~\cite[Example 1.5]{MY}) is the homogeneous singularity $x^3 - y^4 = 0$, in which case
        \[
        \BQ \simeq P_3H^4(\overline{J}_C, \BQ) \subset P_4H^4(\overline{J}_C, \BQ) \simeq \BQ^2.
        \]
        Meanwhile the decomposition \eqref{eq:bigradeC} gives $P_4H^4(\overline{J}_C, \BQ) = P_3H^4(\overline{J}_C, \BQ) \oplus \langle\theta^2\rangle$ and is multiplicative. In particular, this provides a negative answer to \cite[Question 1.4]{Ren} and invalidates the main result of the subsequent \cite{Yuan}.

        \item[(iii)] A third bigraded $\mathbb{Q}$-vector space splitting of the perverse filtration was recently constructed by Kivinen \cite{K} for the homogeneous singularity $x^p - y^q = 0$ with $p, q$ coprime. It is in general not multiplicative as can be seen from the tables in \cite[Example 2.4]{K} for $(p, q) = (3, 5)$.
    \end{enumerate}
\end{rmk}

\subsection{Fourier stability}

Our next application concerns the interaction between the perversity grading in \eqref{eq:bigradeC} and the Fourier transform, which can be viewed as a local analogue of the \emph{generalized Beauville decomposition} introduced in \cite{BMSY1}.

Let $f: \overline{J}_\CC \to B$ be a family of compactified Jacobians as in Section \ref{sec4.1}, and assume that both $\overline{J}_\CC$ and~$B$ are connected complex manifolds. Recall from \cite[Section 1]{BMSY1} (with a slight generalization to the complex analytic setting) that the fibration $f$ is said to admit a generalized Beauville decomposition, if there exists a splitting of the perverse filtration
\[
H^*(\overline{J}_\CC, \BQ) = \bigoplus_{k = 0}^{2g} H^*_{(k)}(\overline{J}_\CC, \BQ), \quad P_iH^*(\overline{J}_\CC, \BQ) = \bigoplus_{k \leq i} H^*_{(k)}(\overline{J}_\CC, \BQ)
\]
which is 1) multiplicative, and 2) stable under a normalized, possibly modified Fourier transform $\FF$, in the sense
\[
\FF\left(H^*_{(k)}(\overline{J}_\CC, \BQ)\right) = H^*_{(2g - k)}(\overline{J}_\CC, \BQ).
\]
Here the term \emph{normalization} refers to the assignment of Todd classes in the definition of $\FF$ (see \cite[Remark 2.1]{BMSY1} and \cite{Ghosh} for more discussions), and \emph{modification} is the process described in Remark \ref{rmk2.4}.

Our goal is to show that the generalized Beauville decomposition always exists on the cohomology of a single fiber $\overline{J}_C$, and is provided by the multiplicative decomposition~\eqref{eq:bigradeC}; see Theorem \ref{thm_gen_BD}.

First of all, the definition of Fourier transforms is greatly simplified when restricted to $H^*(\overline{J}_C, \BQ)$ --- it is independent of normalizations and does not change after the modification required by Theorem \ref{thm4.11}. This is guaranteed by the following lemma essentially due to Ghosh~\cite{Ghosh}.

\begin{lem}[{Ghosh \cite{Ghosh}}] \label{lem:Ghosh}
    Let $\overline{J}_C$ be the fiber over $0 \in B$ of the fibration $f: \overline{J}_\CC \to B$. We have the vanishing of all positive degree Chern classes
    \[
    c_i(T_{\overline{J}_\CC}|_{\overline{J}_C}) = 0 \in H^{2i}(\overline{J}_C, \BQ), \quad i > 0.
    \]
\end{lem}

\begin{proof}
    It was shown in \cite[Theorem 0.1]{Ghosh} that $c_i(T_{\overline{J}_\CC}) \in P_i H^{2i}(\overline{J}_\CC, \BQ)$, and the argument works verbatim in the complex analytic setting. Restricting to the fiber~$\overline{J}_C$, we find
    \[
        c_i(T_{\overline{J}_\CC}|_{\overline{J}_C}) \in P_i H^{2i}(\overline{J}_C, \BQ).
    \]
    We now prove the vanishing
    \begin{equation} \label{eq:pih2i}
    P_iH^{2i}(\overline{J}_C, \BQ) = 0, \quad i > 0
    \end{equation}
    in the same way as we prove \eqref{eq:p1h2}. By relative Hard Lefschetz, for $k \leq i$ there are isomorphisms
    \begin{equation} \label{eq:relHL2}
        \mathrm{Gr}^P_kH^{2i}(\overline{J}_C, \BQ) \xrightarrow{\simeq} \mathrm{Gr}_{2g - k}^PH^{2i + 2g - 2k}(\overline{J}_C, \BQ).
    \end{equation}
    If $k < i$, the right-hand side vanishes since $2i + 2g - 2k> 2g$. If $k = i$, the right-hand side is the $(2g - k)$-th graded piece of $H^{2g}(\overline{J}_C, \BQ)$, and the latter is $1$-dimensional of perversity~$2g$. This shows the vanishing of both sides of \eqref{eq:relHL2} for all $k \leq i$ and $i > 0$, which implies the vanishing \eqref{eq:pih2i}.
\end{proof}

In particular, by defining the Fourier transforms on $H^*(\overline{J}_C, \BQ)$ as the restriction of the sheaf-theoretic Fourier-transforms $\FF, \FF^{-1}$ for the  fibration $f: \overline{J}_\CC \to B$, 
\[
\FF_C, \FF_C^{-1} \in \mathrm{End}(H^*(\overline{J}_C, \BQ)),
\]
we see that no normalization changes $\FF_C, \FF_C^{-1}$ as all positive degree Todd classes vanish by Lemma \ref{lem:Ghosh}. Moreover, in the case of the Lagrangian fibration $f: (\overline{J}_\CC, \sigma) \to B$ in \eqref{eq:fiber}, the modification needed to obtain Theorem \ref{thm0.7} (and subsequent results) does not alter $\FF_C, \FF_C^{-1}$, either. This is because the class $e^{-\frac{1}{2}f^*c_1(\omega_B)}$ in \eqref{con_purity_final} vanishes when restricted to the fiber $\overline{J}_C$. Below is another useful corollary.

\begin{cor} \label{cor:invol}
    We have
    \begin{equation*} \label{eq:ff-1}
    \FF_C^{-1} = (-1)^g[-1]^*\circ\FF_C,
    \end{equation*}
    where $[-1]: \overline{J}_C \to \overline{J}_C$ is the involution on $\overline{J}_C$ sending a torsion free sheaf on $C$ to its dual.
\end{cor}

\begin{proof}
    This is a consequence of the corresponding identity in the derived category \eqref{eq:pullbackP}. By Lemma~\ref{lem:Ghosh}, all positive degree Todd classes and $c_1(\ell)$ vanish when restricted to the fiber~$\overline{J}_C$, hence the identity on the cohomology of $\overline{J}_C$.
\end{proof}

Secondly, the Fourier transforms $\FF_C, \FF_C^{-1}$ are independent of the family $f: \overline{J}_\CC \to B$ (Lagrangian or not) containing~$\overline{J}_C$ as a fiber.\footnote{The independence is not strictly necessary here: we can state our result for a fixed Lagrangian fibration $f: (\overline{J}_\CC, \sigma) \to B$ containing $\overline{J}_C$.} The argument is similar to \cite[Section~3.8]{MY}, by comparing $\FF_C$ from any family $\pi: \CC \to B$ with $\FF_C$ from an (algebraic) versal family $\pi_{\mathrm{ver}}: \CC_{\mathrm{ver}} \to B_{\mathrm{ver}}$ containing $C$. Up to shrinking $B$, there is an analytic morphism
\[
\varphi_\pi: B \to B^{\mathrm{an}}_{\mathrm{ver}}
\]
realizing $\pi$ as the pullback of the analytification $\pi_{\mathrm{ver}}^\mathrm{an}$. The comparison of $\FF_C$ then follows from the comparison of coherent sheaves
\[
\CP = L\varphi_{\pi}^*\CP_{\mathrm{ver}}^\mathrm{an} = \varphi_{\pi}^*\CP_{\mathrm{ver}}^\mathrm{an} \in \mathrm{Coh}(\overline{J}_\CC \times_B \overline{J}_\CC),
\]
together with the functorialities of the $\tau$-class, Lemma \ref{lem:Ghosh}, and proper base change in the constructible category.

\begin{thm}\label{thm_gen_BD}
    The bigraded $\BQ$-algebra \eqref{eq:bigradeC} satisfies
    \begin{equation} \label{eq:fourierstab}
    \FF_C\left(H^*_{(k)}(\overline{J}_C, \BQ)\right) = H^*_{(2g - k)}(\overline{J}_C, \BQ).
    \end{equation}
\end{thm}

\begin{proof}
    The idea, following \cite{BMSY1}, is to construct an $\mathfrak{sl}_2$-triple $(E, F, H)$ acting on $H^*(\overline{J}_C, \BQ)$ with
    \[
    E := \theta \cup{}, \quad H|_{H^*_{(k)}(\overline{J}_C, \BQ)}:= (k - g) \mathrm{Id},
    \]
    and such that
    \[
    \FF^{-1}_C \circ H \circ \FF_C = -H.
    \]
    This automatically implies the Fourier stability \eqref{eq:fourierstab} by comparing the eigenvalues of $H$. The construction is divided in three steps.

    \medskip
    \noindent {\bf Step 1.} We define the operator $F$ and prove that it is bigraded with respect to \eqref{eq:bigradeC}:
    \begin{equation} \label{eq:Fbigraded}
    F : H^{d}_{(k)}(\overline{J}_C, \BQ) \to H^{d - 2}_{(k - 2)}(\overline{J}_C, \BQ).
    \end{equation}

    We set
    \[
    F: = -\FF^{-1}_C \circ E \circ \FF_C =  -\FF^{-1}_C \circ (\theta \cup{}) \circ \FF_C = -\FF_C^{-1}(\theta) *{}.
    \]
    Here $*$ is the convolution product and the last equality simply uses that $\FF_C$ exchanges $*$ and~$\cup$. To show \eqref{eq:Fbigraded} it suffices to prove two things:
    \begin{enumerate}
        \item[(i)] the purity $\FF_C^{-1}(\theta) \in H^{2g -2}_{(2g - 2)}(\overline{J}_C, \BQ)$ with respect to the bigrading;
        \item[(ii)] the multiplicativity
        \[
        H^d_{(k)}(\overline{J}_C, \BQ) * H^{d'}_{(k')}(\overline{J}_C, \BQ) \subset H^{d + d' - 2g}_{(k + k' - 2g)}(\overline{J}_C).
        \]
    \end{enumerate}
    For (i), we write
    \[
    \FF_C = \sum_i\FF_{C, i}, \quad \FF_{C, i} : H^d(\overline{J}_C, \BQ) \to H^{d + 2i -2g}(\overline{J}_C, \BQ)
    \]
    and similarly for $\FF^{-1}_C$. Then we have $\FF_{C, i}^{-1}(\theta) \in H^{2 + 2i - 2g}(\overline{J}_C, \BQ)$, which vanishes for $i = 2g$ for dimension reasons, and for $i = 2g - 1$ since
    \begin{equation} \label{eq:f-1theta}
    \FF^{-1}_{C, 2g - 1}(\theta) \in P_{2g - 1}H^{2g}(\overline{J}_C, \BQ)
    \end{equation}
    and $H^{2g}(\overline{J}_C, \BQ)$ is $1$-dimensional of perversity $2g$. Here \eqref{eq:f-1theta} is a standard consequence of the weak Fourier vanishing (see Step 2 of Section \ref{sec2.2}):
    \[
    \mathfrak{F}_{C, j}\circ \mathfrak{F}^{-1}_{C, i} = 0, \quad \mathfrak{F}^{-1}_{C, j}\circ \mathfrak{F}_{C, i} = 0, \quad i+j < 2g.
    \]
    The same weak Fourier vanishing also implies that $\FF_{C, i}^{-1}(\theta)$ vanishes for all $i < 2g - 2$, and this is because
    \[
    \theta \in P_2H^2(\overline{J}_C, \BQ) \subset \mathrm{Im}\left(\sum_{i \leq 2} \FF_{C, i} \circ \FF_{C, 2g - i}^{-1}\right).
    \]
    We deduce that $\FF_C^{-1}(\theta) = \FF_{C, 2g - 2}^{-1}(\theta) \in H^{2g - 2}(\overline{J}_C, \BQ)$.

    To see that $\FF_C^{-1}(\theta)$ is pure with respect to the perversity grading, we consider the identities
    \[
    \theta = \FF_C \circ \FF_C^{-1}(\theta) = \FF_C \circ \FF_{C, 2g - 2}^{-1}(\theta) = \FF_{C, 2} \circ \FF_{C, 2g - 2}^{-1}(\theta).
    \]
    Here the third identity holds for degree reasons. This further implies
    \[
    \FF_{C, j} \circ \FF_{C}^{-1}(\theta) = \FF_{C, j} \circ \FF_{C, 2g - 2}^{-1}(\theta) = 0, \quad j \neq 2,
    \]
    and therefore
    \begin{equation} \label{eq:fff}
    \FF^{-1}_{C, i} \circ \FF_{C, 2g - i} \left(\FF_{C}^{-1}(\theta)\right) = \begin{cases} \FF_{C}^{-1}(\theta) & \textrm{if } i = 2g - 2 \\0 & \textrm{if } i \neq 2g - 2.\end{cases}
    \end{equation}
    We recall from Section \ref{sec2.4} the (sheaf-theoretic) operator $D$ which was eventually used to define the bigraded $\BQ$-algebra \eqref{eq:bigradeC}. After restricting to $\overline{J}_C$, we find
    \[
    D = \sum_k k \mathfrak{F}_{C, k} \circ \mathfrak{F}_{C, 2g-k}^{-1} \in \mathrm{End}(H^*(\overline{J}_C, \BQ)).
    \]
    Then, by Corollary \ref{cor:invol}, we also have $D = \sum_k k \mathfrak{F}^{-1}_{C, k} \circ \mathfrak{F}_{C, 2g-k}$. Comparing with \eqref{eq:fff}, we conclude that $\FF_{C}^{-1}(\theta)$ is an eigenvector of $D$ with eigenvalue $2g - 2$, which by definition shows
    \[
    \FF_{C}^{-1}(\theta) \in H^{2g - 2}_{(2g - 2)}(\overline{J}_C, \BQ).
    \]

    For (ii), we apply the convolution purity of Theorem \ref{thm4.11} to the Lagrangian fibration $f: (\overline{J}_C, \sigma) \to B$. After restricting to $\overline{J}_C$, we have
    \[
    H^d(\overline{J}_C, \BQ) * H^{d'}(\overline{J}_C, \BQ) \subset H^{d + d' - 2g}(\overline{J}_C).
    \]
    To see the multiplicativity with respect to the perverse grading, we run the argument of Section~\ref{sec2.3} backwards starting from the fact that the standard grading operator $h$ on $H^*(\overline{J}_C, \BQ)$ is a derivation with respect to $\cup$. Then, the operator
    \[
    \FF_C^{-1} \circ h \circ \FF_C
    \]
    is a derivation with respect to $*$. The same can be said for its (correspondence) degree $0$ part $[\FF_C^{-1} \circ h \circ \FF_C]_0$. By a direct calculation we have
    \[
    [\FF_C^{-1} \circ h \circ \FF_C]_0 = h + 2g\mathrm{Id} - 2\sum_kk\FF^{-1}_{C, k}\circ \FF_{C, 2g - k}.
    \]
    Again by Corollary \ref{cor:invol}, the last term equals $2D$. Therefore
    \[
    h - D = \frac{1}{2}\left([\FF_C^{-1} \circ h \circ \FF_C]_0 + (h - 2g\mathrm{Id}) \right)
    \]
    is a derivation with respect to $*$. Since \eqref{eq:bigradeC} is an eigenspace decomposition with respect to~$D$, we obtain immediately that
    \[
    H^d_{(k)}(\overline{J}_C, \BQ) * H^{d'}_{(k')}(\overline{J}_C, \BQ) \subset H^{d + d' - 2g}_{(k + k' - 2g)}(\overline{J}_C).
    \]

    \medskip
    \noindent {\bf Step 2.} We show that $E$ and $F$ generate an $\mathfrak{sl}_2$-action on $H^*(\overline{J}_C, \BQ)$, with
    \[
    H := [E, F], \quad H|_{H^*_{(k)}(\overline{J}_C, \BQ)}= (k - g) \mathrm{Id}.
    \]

    We consider the (sheaf-theoretic) Fourier transforms and convolution product defined for the fibration $f: \overline{J}_\CC \to B$. Let $\Theta \in H^2(\overline{J}_\CC, \BQ)$ be the relative theta divisor class which restricts to $\theta \in H^2(\overline{J}_C, \BQ)$. Again we have the vanishing $\FF^{-1}_i(\Theta) = 0$ for all $i < 2g - 2$ as a standard consequence of the weak Fourier vanishing (see Step 2 of Section \ref{sec2.2}). We set
    \[
    \CE:= \Theta \cup{}: Rf_*\BQ_{\overline{J}_\CC} \to Rf_*\BQ_{\overline{J}_\CC}[2], \quad \CF:= -\FF^{-1}_{2g -2}(\Theta) *{}: Rf_*\BQ_{\overline{J}_\CC} \to Rf_*\BQ_{\overline{J}_\CC}[-2].
    \]
    The two morphisms $\CE, \CF$ recover the two operators $E, F$ when restricted to $0 \in B$. Moreover, we define by taking perverse cohomology and by restricting
    \[
    \overline{E}:= \bigoplus_k {^\Fp}\CH^{k + \dim B}(\CE)_0[-k -\dim B], \quad \overline{F}:= \bigoplus_k {^\Fp}\CH^{k + \dim B}(\CF)_0[-k -\dim B],
    \]
    which can be viewed as operators on the associated graded $\mathrm{Gr}^P_\bullet H^*(\overline{J}_C, \BQ)$:
    \[
    \overline{E}: \mathrm{Gr}_k^PH^d(\overline{J}_{C}, \BQ) \to \mathrm{Gr}_{k + 2}^PH^{d + 2}(\overline{J}_{C}, \BQ), \quad \overline{F}: \mathrm{Gr}_k^PH^d(\overline{J}_{C}, \BQ) \to \mathrm{Gr}_{k - 2}^PH^{d - 2}(\overline{J}_{C}, \BQ).
    \]
    Note that $\overline{E}$ is precisely the operator $\theta \cupbar{}$ considered in the proof of Theorem \ref{thm:MY}.

    Recall from \eqref{eq:isombigraded} the isomorphism between $H^*(\overline{J}_C, \BQ)$ and $\mathrm{Gr}_\bullet^PH^*(\overline{J}_{C}, \BQ)$ as bigraded $\BQ$-algebras. We have shown in proof of Theorem \ref{thm:MY} and Step 1 that both operators $E$ and $F$ are bigraded of bidegree $(2, 2)$ and $(-2, -2)$, respectively. Therefore, the isomorphism \eqref{eq:isombigraded} is also compatible with the operators $E, F$ on one side and $\overline{E}, \overline{F}$ on the other.

    The theory of Fourier transforms for abelian varieties (see \emph{e.g.}~\cite{Kun}) says that the restriction of $\CE$ and $\CF$ generate the Hard Lefschetz $\mathfrak{sl}_2$-action on
    \[
    \mathrm{Gr}_\bullet^PH^*(\overline{J}_{\CC_b}, \BQ) = H^*(\overline{J}_{\CC_b}, \BQ)
    \]
    whenever $\overline{J}_{\CC_b}$ is smooth. By the full support property of $f$ (see Section \ref{sec4.4}), we deduce that~$\overline{E}$ and $\overline{F}$ generate the Hard Lefschetz $\mathfrak{sl}_2$-action on $\mathrm{Gr}_\bullet^PH^*(\overline{J}_{C}, \BQ)$, with
    \[
    \overline{H} := [\overline{E}, \overline{F}], \quad \overline{H}|_{\mathrm{Gr}_k^PH^*(\overline{J}_{C}, \BQ)} = (k - g) \mathrm{Id}.
    \]
    We then conclude that the isomorphism \eqref{eq:isombigraded} is an isomorphism of $\mathfrak{sl}_2$-modules, with
    \[
        H := [E, F], \quad H|_{H^*_{(k)}(\overline{J}_C, \BQ)}= (k - g) \mathrm{Id}.
    \]

    \medskip
    \noindent {\bf Step 3.} We verify the identity $    \FF^{-1}_C \circ H \circ \FF_C = -H$.

    By Corollary \ref{cor:invol}, we find
    \begin{equation} \label{eq:relef}
    F = -\FF^{-1}_C \circ E \circ \FF_C =  -\FF^{-1}_C \circ (\theta \cup{}) \circ \FF_C = -\FF_C \circ ([-1]^*\theta \cup{}) \circ \FF_C^{-1}.
    \end{equation}
    We now show that $[-1]^*\theta = \theta$. In fact, the involution $[-1]$ extends to the whole family
    \[
    [-1]: \overline{J}_\CC \to \overline{J}_\CC,
    \]
    and acts as the identity on
    \[
    \mathrm{Gr}_2^PH^2(\overline{J}_{\CC_b}, \BQ) = H^2(\overline{J}_{\CC_b}, \BQ)
    \]
    for smooth $\overline{J}_{\CC_b}$. By the same argument as in Step 2, which uses the full support property of~$f$, we also know that $[-1]$ acts as the identity on $\mathrm{Gr}_2^PH^2(\overline{J}_C, \BQ)$. By \eqref{eq:p1h2} we have
    \[
    \mathrm{Gr}_2^PH^2(\overline{J}_C, \BQ) = H^2(\overline{J}_C, \BQ),
    \]
    and hence $[-1]$ acts as the identity on the whole $H^2(\overline{J}_C, \BQ)$.

    Finally, since $[-1]^*\theta = \theta$, the identities \eqref{eq:relef} yield
    \[
    \FF^{-1}_C \circ E \circ \FF_C = -F, \quad \FF^{-1}_C \circ F \circ \FF_C = -E,
    \]
    which altogether imply
    \[
    \FF^{-1}_C \circ H \circ \FF_C = -H.
    \]
    The proof of the theorem is now complete.
\end{proof}

\subsection{Variants for reduced curves: proof of Theorem \ref{thm0.9}} \label{sec5.6}

For reduced but non-integral curves, a stability condition is needed in order to construct the compactified Jacobian as a separated finite-type scheme. We consider the polarization stability conditions of Esteves~\cite{Est}; see also \cite{MRV, FPV} for more discussions and for notions of greater generalities.

Let $C$ be a locally planar reduced curve, and let $\overline{J}_C^\phi$ denote the fine compactified Jacobian with respect to a non-degenerate stability condition $\phi$. Up to twisting by a nonsingular point of $C$ we may assume from now on that all stability conditions are of degree $0$. The purpose of this section is prove the following variant of Theorem \ref{thm:splitting}, which concerns the perverse filtration on the cohomology of~$\overline{J}_C^\phi$ introduced in \cite{MRV}.

\begin{thm} \label{thm:split2}
    For any locally planar reduced curve $C$ and non-degenerate stability condition $\phi$, the cohomology of the fine compactified Jacobian is a bigraded $\BQ$-algebra splitting the perverse filtration:
    \begin{equation*} \label{eq:big2}
    H^*(\overline{J}_C^\phi, \BQ) = \bigoplus_{k,d} H_{(k)}^d(\overline{J}_C^\phi, \BQ), \quad  P_i H^d(\overline{J}_C^\phi, \BQ) = \bigoplus_{k\leq i} H_{(k)}^d(\overline{J}_C^\phi, \BQ).
    \end{equation*}
\end{thm}

We first explain how Theorem \ref{thm:split2} immediately implies Theorem \ref{thm0.9}. As in the integral case, Theorem~\ref{thm:split2} provides an isomorphism of bigraded $\BQ$-algebras
\begin{equation*} \label{eq:isombig2}
(H^*(\overline{J}_C^\phi, \BQ), \cup) \xrightarrow{\simeq} (\mathrm{Gr}_\bullet^PH^*(\overline{J}_{C}^\phi, \BQ), \cupbar), \quad H_{(k)}^d(\overline{J}_C^\phi, \BQ) \xrightarrow{\simeq} \mathrm{Gr}_k^PH^d(\overline{J}_{C}^\phi, \BQ).
\end{equation*}
On the other hand, it was shown in \cite[Theorem 0.8]{BMSY2} that $\mathrm{Gr}_\bullet^PH^*(\overline{J}_{C}^\phi, \BQ)$ is, as a bigraded $\BQ$-algebra, independent of the non-degenerate stability condition $\phi$. Therefore we have an isomorphism of (bigraded) $\BQ$-algebras
\[
H^*(\overline{J}_C^\phi, \BQ) \simeq H^*(\overline{J}_C^{\phi'}, \BQ)
\]
for any non-degenerate stability conditions $\phi, \phi'$. This proves Theorem \ref{thm0.9}.

The proof of Theorem \ref{thm:split2} requires constructing a Lagrangian fibration $f: (\overline{J}_\CC^\Phi, \sigma) \to B$ analogous to \eqref{eq:fiber}:
\begin{equation} \label{eq:fiber2}
\begin{tikzcd}
\overline{J}_C^\phi \arrow[d]\arrow[r, hook] & \overline{J}_{\CC}^\Phi \arrow[d, "f"] \\
\{0\} \arrow[r, hook] & B.
\end{tikzcd}
\end{equation}
Here $\Phi$ is a non-degenerate relative stability condition for the family of locally planar reduced curves $\pi: \CC \to B$. We also need that both $\overline{J}_{\CC}^\Phi$ and $B$ are connected complex manifolds. The construction strategy is exactly the same --- we only indicate the necessary changes involving stability conditions.

\medskip
{\bf \noindent Step 0.} In \eqref{eq:douadynbhd}, we obtained a family $\pi: \CC \to B$ over a smooth connected base $B$, which contains $C$ as the fiber over $0 \in B$. Up to shrinking $B$, we assume that there is an analytic section through the regular locus of every irreducible component of $C$.

\medskip
{\bf \noindent Step 1.} The sum of the local sections in Step 0 gives a relative ample divisor on $C$, whose multiple induces an embedding $\CC \hookrightarrow \BP_B(E)$. Here $E$ is a complex analytic vector bundle on~$B$, and can be assumed trivial up to shrinking $B$. In particular, we obtain an embedding
\begin{equation} \label{eq:cembed}
\CC \hookrightarrow B \times \BP^{N, \mathrm{an}}.
\end{equation}
Let $\mathrm{Hilb}$ denote the open subset of the Hilbert scheme parameterizing locally planar reduced curves in $\BP^N$ with the same Hilbert polynomial as $C \subset \BP^N$, and let $\pi_{\mathrm{Hilb}}:\CC_{\mathrm{Hilb}} \to \mathrm{Hilb}$ be the universal curve. By the comparison of Hilbert schemes and Douady spaces (see \emph{e.g.}~\cite[Section 5]{Simp}), the embedding \eqref{eq:cembed} induces an analytic morphism
\begin{equation} \label{eq:bhilb}
B \to \mathrm{Hilb}^{\mathrm{an}}
\end{equation}
realizing $\pi$ as the pullback of the analytification $\pi_{\mathrm{Hilb}}^\mathrm{an}$.

We now use \cite[Theorem 2.12]{MSV3}, which says that up to passing to an \'etale neighborhood of $\mathrm{Hilb}$, there exists a non-degenerate relative stability condition $\Phi_\mathrm{Hilb}$ for the family $\pi_{\mathrm{Hilb}}$ extending $\phi$. Let
\[
f_{\mathrm{Hilb}}: \overline{J}_{\mathrm{Hilb}}^{\Phi_{\mathrm{Hilb}}} \to \mathrm{Hilb}
\]
denote the relative fine compactified Jacobian with respect to $\Phi_\mathrm{Hilb}$. Then, up to further shrinking $B$, we can maintain the morphism $\varphi_{\pi}$ and define
\[
f: \overline{J}_\CC^\Phi: = B \times_{\mathrm{Hilb}^{\mathrm{an}}} \overline{J}^{\Phi_{\mathrm{Hilb}}, \mathrm{an}}_{\mathrm{Hilb}} \to B
\]
as the pullback along $\varphi_{\pi}$. Clearly $f$ contains the original $\overline{J}_C^\phi$ as its fiber over $0 \in B$.

\medskip
{\bf \noindent Step 2.} Once we have the fibration $f: \overline{J}_\CC^\Phi \to B$, the rest of the argument is identical to the integral case. The smoothness of $\overline{J}_\CC^\Phi$ follows since stable sheaves with respect to a non-degenerate stability condition are simple, and there are no strictly semistable sheaves. The construction of the non-degenerate $2$-form $\sigma$ again uses Mukai's Yoneda pairing. Its closedness is tested over the smooth locus, and follows from Donagi--Markman. This finishes the construction of \eqref{eq:fiber2}.

\medskip
To proceed with the proof of Theorem \ref{thm:split2}, we need to address another technical issue which is that the Lagrangian fibration $f: (\overline{J}_\CC^\Phi, \sigma) \to B$ is not dualizable in the sense of Section \ref{sec2.1}. It usually does not satisfy the full support Axiom B.

The solution is to introduce an auxiliary (algebraic) versal deformation $\pi_{\mathrm{ver}}: \CC_{\mathrm{ver}} \to B_\mathrm{ver}$ of $C$. Again by \cite[Theorem 2.12]{MSV3}, there is a relative non-degenerate stability condition $\Phi_{\mathrm{ver}}$ extending $\phi$ and a relative fine compactified Jacobian
\[
f_{\mathrm{ver}}: \overline{J}_\mathrm{ver}^{\Phi_{\mathrm{ver}}} \to B_{\mathrm{ver}}
\]
containing $\overline{J}_C^\phi$ as a fiber. For comparison, we summarize the pros and cons of the two fibrations:
\begin{enumerate}
    \item[(i)] The fibration $f_{\mathrm{ver}}$ is a dualizable abelian fibration in the sense of Section \ref{sec2.1}; see \cite[Section 2]{BMSY2} for a proof. As explained in Section \ref{sec2.2}, the Fourier transforms obtained from the Poincar\'e sheaf
    \[
    \CP_\mathrm{ver} \in D^b\Coh(\overline{J}_\mathrm{ver}^{\Phi_{\mathrm{ver}}} \times_{B_{\mathrm{ver}}} \overline{J}_\mathrm{ver}^{\Phi_{\mathrm{ver}}})
    \]
    control the perverse truncations of $Rf_{\mathrm{ver}, *}\BQ_{\overline{J}_\mathrm{ver}^{\Phi_{\mathrm{ver}}}}$. These truncations define the perverse filtration $P_\bullet H^*(\overline{J}_C^\phi, \BQ)$ of \cite{MSV3} by restriction. On the other hand, we do not expect any convolution purity or multiplicative decomposition theorem for the fibration $f_{\mathrm{ver}}$.

    \item[(ii)] Up to shrinking $B$, the Lagrangian fibration $f$ satisfies Axioms A and C of Section \ref{sec2.1} as well as the convolution purity. Here the Poincar\'e sheaf $\CP$ can be defined via the analytic morphism
    \[
    \varphi_\pi: B \to \mathrm{Hilb}^\mathrm{an} \to B_\mathrm{ver}^\mathrm{an}
    \]
    obtained from \eqref{eq:bhilb} (up to shrinking $B$ and passing to an \'etale neighborhood of $\mathrm{Hilb}$). We set
    \begin{equation} \label{eq:ppull}
    \CP := L\varphi_{\pi}^*\CP_{\mathrm{ver}}^\mathrm{an} = \varphi_{\pi}^*\CP_{\mathrm{ver}}^\mathrm{an} \in \mathrm{Coh}(\overline{J}_\CC^\Phi \times_B \overline{J}_\CC^\Phi).
    \end{equation}
    The verification of the axioms and the convolution purity is identical to Section \ref{sec4}. However, without the full support property it is \emph{a priori} unclear if the resulting Fourier transforms control the perverse truncations of $Rf_*\BQ_{\overline{J}_\CC^\Phi}$.
\end{enumerate}

For our purpose, we consider the sheaf-theoretic Fourier transforms obtained from the two fibrations, and compare their restriction to the fiber $\overline{J}_C^\phi$. We first define
\[
\widetilde{\FF}_C, \widetilde{\FF}_C \in \mathrm{End}(H^*(\overline{J}_C^\phi, \BQ))
\]
as the restriction to $\overline{J}_C^\phi$ of the modified Fourier transforms for the Lagrangian fibration $f: (\overline{J}_\CC^\Phi, \sigma) \to B$, following the process of Remark \ref{rmk2.4}. Note that the class $\eta$ equals $e^{-\frac{1}{2}f^*c_1(\omega_B)}$ by the argument of Theorem \ref{thm4.11}, which vanishes after restricting to $\overline{J}_C^\phi$. Therefore, the only modification factor in \eqref{eq:etatilde} that survives the restriction is
\[
\sqrt{\mathrm{td}(T_{\overline{J}_\CC^\Phi})}.
\]

We then take the Fourier transforms $\FF_{\mathrm{ver}}, \FF_{\mathrm{ver}}^{-1}$ for the fibration $f_\mathrm{ver}: \overline{J}_{\mathrm{ver}}^{\Phi_{\mathrm{ver}}} \to B_{\mathrm{ver}}$ and modify accordingly:
\[
\widetilde{\FF}_{\mathrm{ver}} := \FF_{\mathrm{ver}} \cup p_1^*\sqrt{\mathrm{td}(T_{\overline{J}_{\mathrm{ver}}^{\Phi_\mathrm{ver}}})}, \quad \widetilde{\FF}_{\mathrm{ver}}^{-1} := \FF_{\mathrm{ver}}^{-1} \cup p_2^*\left(\sqrt{\mathrm{td}(T_{\overline{J}_{\mathrm{ver}}^{\Phi_\mathrm{ver}}})}\right)^{-1}.
\]
Here $p_1, p_2: \overline{J}_{\mathrm{ver}}^{\Phi_{\mathrm{ver}}} \times_{B_{\mathrm{ver}}} \overline{J}_{\mathrm{ver}}^{\Phi_{\mathrm{ver}}} \to \overline{J}_{\mathrm{ver}}^{\Phi_{\mathrm{ver}}}$ are the two projections. We define their restriction
\[
\widetilde{\FF}_{\mathrm{ver}, C}, \widetilde{\FF}_{\mathrm{ver}, C} \in \mathrm{End}(H^*(\overline{J}_C^\phi, \BQ)).
\]

\begin{lem} \label{lem:compare}
    We have
    \[
    \widetilde{\FF}_C = \widetilde{\FF}_{\mathrm{ver}, C} \in \mathrm{End}(H^*(\overline{J}_C^\phi, \BQ)), \quad \widetilde{\FF}_C^{-1} = \widetilde{\FF}_{\mathrm{ver}, C}^{-1} \in \mathrm{End}(H^*(\overline{J}_C^\phi, \BQ)).
    \]
\end{lem}

\begin{proof}
The comparison follows from the corresponding identity of coherent sheaves \eqref{eq:ppull}, the functorialities of the $\tau$-class, and proper base change in the constructible category. Pulling back $\tau$-classes along the l.c.i.~morphism $\varphi_\pi: B \to B_{\mathrm{ver}}^{\mathrm{an}}$ creates the Todd class $\mathrm{td}({T_{\varphi_\pi}})$ of the virtual tangent bundle $T_{\varphi_\pi}$, which vanishes after restricting to $\overline{J}_C^\phi$. Moreover, the modifications do not alter the desired equalities since
\[
\mathrm{td}(T_{\overline{J}_\CC^\Phi}|_{\overline{J}_C^\phi}) = \mathrm{td}(T_{\overline{J}_{\mathrm{ver}}^{\Phi_\mathrm{ver}}}|_{\overline{J}_C^\phi}). \qedhere
\]
\end{proof}

We are now ready to prove Theorem \ref{thm:split2}.

\begin{proof}[Proof of Theorem \ref{thm:split2}]
    We consider the operator
    \[
    D := \sum_k k \widetilde{\FF}_{C, k}\circ \widetilde{\FF}^{-1}_{C, 2g - k} = \sum_k k \widetilde{\FF}_{\mathrm{ver}, C, k}\circ \widetilde{\FF}^{-1}_{\mathrm{ver}, C, 2g - k},
    \]
    where the equality follows from Lemma \ref{lem:compare}. The convolution purity of the Lagrangian fibration $f: (\overline{J}_\CC^\Phi, \sigma) \to B$ shows that $D$ acts by derivations on $H^*(\overline{J}_C^\phi, \BQ)$.

    Switching to the dualizable abelian fibration $f_\mathrm{ver}: \overline{J}_{\mathrm{ver}}^{\Phi_{\mathrm{ver}}} \to B_{\mathrm{ver}}$, we have by Lemma~\ref{lem2.5}
    \[
    (D- k \mathrm{Id}) P_k H^*(\overline{J}_C^\phi, \BQ) \subset P_{k-1} H^*(\overline{J}_C^\phi, \BQ), \quad \prod_{k=0}^{2g} (D- k \mathrm{Id} ) = 0 \in \mathrm{End}(H^*(\overline{J}_C^\phi, \BQ)).
    \]
    As in Section \ref{sec2.3}, the eigenspace decomposition of $D$ provides a bigraded $\BQ$-algebra
    \[
    H^*(\overline{J}_C^\phi, \BQ) = \bigoplus_{k,d} H_{(k)}^d(\overline{J}_C^\phi, \BQ)
    \]
    splitting the perverse filtration $P_\bullet H^*(\overline{J}_C^\phi, \BQ)$. This finishes the proof.
\end{proof}

\begin{rmk}
In principle, Theorem \ref{thm0.9} should hold for the more general notion of fine $V$-compactified Jacobians introduced in \cite{FPV}, provided that the relevant ingredients from \cite{MRV2, MSV3} are established in this generality.
\end{rmk}

\section{Homogeneous singularities}\label{sec6}

Throughout Section \ref{sec6}, we fix $p,q$ to be coprime positive integers. We discuss a particular example given by the compactified Jacobian $\overline{J}_\Sigma$ associated with the homogeneous singularity
\[
\Sigma: = \{x^p - y^q = 0\} \subset \BC^2.
\]
Such compactified Jacobians have been studied intensively from various perspectives \cite{BBMY, FGvS, GM1, GM2, KT, K, Ma, OY, ORS, Pi, Z}. We show that the decomposition given by Theorem \ref{thm0.8} yields several structural results for the cohomology $H^*(\overline{J}_\Sigma, \BQ)$, including
\begin{enumerate}
    \item[(i)] a $P=C$ theorem (Theorem \ref{thm6.4}),
    \item[(ii)] a proof of the flatness conjecture of Oblomkov--Yun \cite{OY} (Theorem \ref{flatness}), and
    \item[(iii)] an explicit description of the ring $H^*(\overline{J}_\Sigma, \BQ)$ in terms of generators and relations (Theorem \ref{full_cohomology}).
\end{enumerate}

\subsection{Tautological generators}
Let $C$ be the projective completion of $\Sigma$ obtained by adding a nonsingular point at $\infty$. The curve $C$ is a rational curve of arithmetic genus 
\[
g = \frac{(p-1)(q-2)}{2}.
\]
The compactified Jacobian $\overline{J}_\Sigma$ associated with the homogeneous singularity $\Sigma$ is geometrically realized as the compactified Jacobian associated with the rational curve $C$. For notational convenience, we write
\[
\overline{J} : = \overline{J}_\Sigma = \overline{J}_C.
\]

Consider the universal sheaf $\CF$ on $C\times \overline{J}$ which is normalized as 
\begin{equation}\label{normalize}
\CF |_{\{\infty\} \times \overline{J}} \simeq \CO_{\{\infty\} \times \overline{J}}.
\end{equation}
The natural projection 
\[
q: C\to \BP^1 ,\quad (x,y) \mapsto y
\]
has degree $p$. Therefore, the pushforward
\[
\CE: = \left( q\times \mathrm{id}_{\overline{J}}\right)_*\CF
\]
is a vector bundle of rank $p$ on $\BP^1 \times \overline{J}$. The K\"unneth decomposition
\[
c_i(\CE) = 1\times d_i + \mathrm{pt} \otimes e_i, \quad 1\leq i \leq p,
\]
characterizes the tautological classes
\[
d_i \in H^{2i}(\overline{J}, \BQ), \quad e_i \in H^{2i-2}(\overline{J}, \BQ).
\]
The normalization condition (\ref{normalize}) shows that the classes $d_i$ vanish, and $e_1$ is proportional to the fundamental class $1\in H^0(\overline{J}, \BQ)$.

\begin{thm}\cite{OY,LL} \label{thm6.1}
    The tautological classes $e_2,\cdots, e_p$ generate $H^*(\overline{J}, \BQ)$ as a $\BQ$-algebra.
\end{thm}

In particular, the cohomology of $\overline{J}$ only has even classes and can be written as
\begin{equation}\label{coh_p,q}
H^*(\overline{J}, \BQ) = \BQ[e_2, e_3, \cdots, e_p]/I_{q/p}.
\end{equation}
In \cite[Theorem 1.1.3]{OY}, Oblomkov--Yun obtained a description of the ideal $I_{q/p}$ via the equivariant cohomology and the saturation with respect to the equivariant parameter. This makes the ideal $I_{q/p}$ difficult to compute. 

On the other hand, by Theorem \ref{thm0.8} the cohomology (\ref{coh_p,q}) is a \emph{bigraded} $\BQ$-algebra. We will show that the interaction between the perversity grading and the tautological classes $e_i$ (Theorem~\ref{thm6.4}) greatly simplifies the description of the ideal $I_{q/p}$, which yields a precise and simple presentation of the cohomology ring (\ref{coh_p,q}); see Theorem \ref{full_cohomology}.

\subsection{Perverse filtrations and Chern filtrations}
Recall that the bigraded $\BQ$-algebra
\begin{equation}\label{bigraded_6.2}
H^*(\overline{J}, \BQ) = \bigoplus_{k,d} H^d_{(k)}(\overline{J}, \BQ)
\end{equation}
obtained in Theorem \ref{thm0.8} splits the perverse filtration
\[
P_0H^*(\overline{J}, \BQ) \subset P_1H^*(\overline{J}, \BQ) \subset \cdots \subset P_{2g}H^*(\overline{J}, \BQ) = H^*(\overline{J}, \BQ).
\]
Its interaction with the tautological generators of Theorem \ref{thm6.1} concerns the $P=C$ phenomenon relating the perverse filtration and the Chern filtration. It first arises in the study of the $P=W$ conjecture for the Hitchin system \cite{dCHM, MS_PW, HMMS}, and was discovered in other geometries \cite{dCMS, KLMP, KPS, MMSV, PSSZ}.

Oblomkov--Yun \cite{OY} established a version of $P=C$. The Oblomkov--Yun Chern filtration
\[
C^{\mathrm{OY}}_0H^*(\overline{J}, \BQ) \subset C^{\mathrm{OY}}_1H^*(\overline{J}, \BQ) \subset \cdots \subset H^*(\overline{J}, \BQ)
\]
is defined using the equivariant cohomology of $\overline{J}$, which we briefly recall as follows.

Consider the $\BG_m$-action on $C$ given by
\[
\lambda \cdot (x,y) = (\lambda^q x, \lambda^p y), \quad \lambda \in \BG_m
\]
which fixes $\infty \in C$. It induces an action on $\overline{J}$. Let $\epsilon$ be the equivariant parameter for the $\BG_m$-equivariant cohomology $H^*_{\BG_m}(\overline{J}, \BQ)$. By the vanishing of the odd cohomology, it is a finite and free module over $H^*_{\BG_m}(\mathrm{pt}) = \BQ[\epsilon]$ with 
\begin{equation}\label{reductin_mod_e}
H^*_{\BG_m}(\overline{J}, \BQ)/(\epsilon) \xrightarrow{\simeq} H^*(\overline{J}, \BQ).
\end{equation}
The equivariant lifting $\widetilde{e}_i$ of $e_i$ was introduced in \cite[Lemma 3.3.1]{OY},
\[
\widetilde{e}_i = p^{-1}\epsilon^{-1} c^{\BG_m}_i(\CE)\big{|}_{{\{0\}\times \overline{J}}} \in H^{2i-2}_{\BG_m}(\overline{J}, \BQ), \quad \widetilde{e}_i \pmod{\epsilon} = e_i,
\]
By Theorem \ref{thm6.1}, the equivariant cohomology $H_{\BG_m}^*(\overline{J}, \BQ)$ is generated by 
\[
\epsilon, \widetilde{e}_2, \cdots, \widetilde{e}_p \in H^*_{\BG_m}(\overline{J}, \BQ);
\]
see \cite[Corollary 3.3.2]{OY}. The tautological generators $\widetilde{e}_i$ yields a \emph{standard} equivariant Chern filtration
\begin{equation}\label{std_chern}
C^{\mathrm{Std}}_k H_{\BG_m}^*(\overline{J}, \BQ) := \sum_{{\sum_j} ji_j\leq k} \BQ[\epsilon] \widetilde{e}^{i_2}_2\cdots \widetilde{e}^{i_p}_p
\end{equation}
The Oblomkov--Yun equivariant Chern filtration is defined to be $\epsilon$-saturation of (\ref{std_chern}); more precisely, a class $\alpha \in C_k^{\mathrm{OY}}H_{\BG_m}^*(\overline{J}, \BQ)$ if $\epsilon^r \alpha \in C^{\mathrm{Std}}_k H_{\BG_m}^*(\overline{J}, \BQ)$ for some $r \geq 0$. By definition, the Oblomkov--Yun Chern filtration \emph{a priori} contains the standard Chern filtration
\[
C^{\mathrm{Std}}_k H_{\BG_m}^*(\overline{J}, \BQ) \subset C_k^{\mathrm{OY}}H_{\BG_m}^*(\overline{J}, \BQ).
\]

For the classical cohomology $H^*(\overline{J}, \BQ)$, we also consider the standard Chern filtration $C^{\mathrm{std}}_\bullet H^*(\overline{J}, \BQ)$ and the Oblomkov--Yun Chern filtration $C^{\mathrm{std}}_\bullet H^*(\overline{J}, \BQ)$ induced by their equivariant counterparts via the natural projection
\[
H_{\BG_m}^*(\overline{J}, \BQ) \twoheadrightarrow  H_{\BG_m}^*(\overline{J}, \BQ)/(\epsilon)
\]
and the isomorphism (\ref{reductin_mod_e}). We see that $C^{\mathrm{std}}_k H^*(\overline{J}, \BQ)$ is the span of the monomials $e^{i_2}_2 \cdots e^{i_p}_p$ with the total Chern degree bounded by $k$:
\[
\sum_j j i_j \leq k,
\]
and we also have
\[
C^{\mathrm{Std}}_k H^*(\overline{J}, \BQ) \subset C_k^{\mathrm{OY}}H^*(\overline{J}, \BQ).
\]

\begin{thm}[$P=C^{\mathrm{OY}}$  {\cite[Section 5.3]{OY}}]\label{thm6.2}
    We have
    \[
    P_k H^*(\overline{J}, \BQ)  = C^{\mathrm{OY}}_k H^*(\overline{J}, \BQ).
    \]
\end{thm}

Oblomkov--Yun \cite{OY0, OY} used global Springer theory and rational Cherednik algebras to compare the perverse and the Chern filtrations at $\epsilon  = 1$, or equivalently, after inverting $\epsilon$. Since the equivariant perverse filtration is $\epsilon$-saturated, this comparison identifies the perverse filtration on $H^*(\overline{J}, \BQ)$ with the filtration induced by the $\epsilon$-saturated  equivariant Chern filtration as above. This argument does not connect directly the perverse filtration with the standard Chern filtration. 

It was asked in \cite[Remark 5.2.2]{OY} whether the Oblomkov--Yun Chern filtration is already $\epsilon$-saturated.

\begin{question}[\cite{OY}]\label{Q6.3}
    Is it true that 
    \[
    C^{\mathrm{Std}}_k H_{\BG_m}^*(\overline{J}, \BQ) = C^{\mathrm{OY}}_k H_{\BG_m}^*(\overline{J}, \BQ), \quad C^{\mathrm{Std}}_k H^*(\overline{J}, \BQ) = C^{\mathrm{OY}}_k H^*(\overline{J}, \BQ)?
    \]
\end{question}

Our main theorem is the following concerning the multiplicative decomposition (\ref{bigraded_6.2}); it gives an affirmative answer to Question \ref{Q6.3}

\begin{thm}[$P=C^{\mathrm{Std}}$\label{thm6.4}]
    The bigraded $\BQ$-algebra \eqref{bigraded_6.2} satisfies 
    \[
    e_k \in H_{(k)}^{2k-2}(\overline{J}, \BQ).
    \]
    In particular, we have
    \[
    P_k H^*(\overline{J}, \BQ) = \bigoplus_{i\leq k} H_{(i)}^*(\overline{J}, \BQ)  =  C^{\mathrm{Std}}_k H^*(\overline{J}, \BQ).
    \]
\end{thm}

We will prove Theorem \ref{thm6.4} in the next section; we conclude this section with the following immediate consequences.

\begin{cor}\label{cor6.5}
   The ideal $I_{q/p}$ is homogeneous with respect to the Chern grading 
    \[
    \mathrm{deg}^C(e^{i_2}_2\cdots e^{i_p}_p):= 2i_2 +3i_3+ \cdots + pi_p.
    \]
\end{cor}

Corollary \ref{cor6.5} is obvious; we will give an explicit presentation of the $\BQ$-algebra (\ref{coh_p,q}) in Theorem \ref{full_cohomology}.

\begin{cor}
We have 
 \[
    C^{\mathrm{Std}}_k H_{\BG_m}^*(\overline{J}, \BQ) = C^{\mathrm{OY}}_k H_{\BG_m}^*(\overline{J}, \BQ), \quad C^{\mathrm{Std}}_k H^*(\overline{J}, \BQ) = C^{\mathrm{OY}}_k H^*(\overline{J}, \BQ).
    \]
In particular, Question \ref{Q6.3} has an affirmative answer.
\end{cor}

\begin{proof}
    The second identity regarding the classical cohomology $H^*(\overline{J}, \BQ)$ is a consequence of Theorems \ref{thm6.2} and \ref{thm6.4}. Applying the graded Nakayama lemma to the graded $\BQ[\epsilon]$-module $C_k^{\mathrm{OY}}H_{\BG_m}^*(\overline{J}, \BQ)/C^{\mathrm{Std}}_k H_{\BG_m}^*(\overline{J}, \BQ)$ as in the proof of \cite[Corollary 3.3.2]{OY}, the classical statement also yields the equivariant statement. 
\end{proof}

\subsection{Proof of Theorem \ref{thm6.4}}
It is clear that the standard Chern filtration satisfies
\[
C^{\mathrm{Std}}_{k-1}H^{2k-2}(\overline{J}, \BQ) = 0, \quad C^{\mathrm{Std}}_{k}H^{2k-2}(\overline{J}, \BQ) = \BQ e_i, \quad k\geq 2. 
\]

\medskip
{\bf \noindent Step 1.} We first prove that the perverse filtration satisfies the same vanishing:
\[
P_{k-1}H^{2k-2}(\overline{J}, \BQ)  = 0, \quad k\geq 2.
\]

We assume that $\alpha \in P_{k-1}H^{2k-2}(\overline{J}, \BQ)$. By Theorem \ref{thm6.2}, we have
\[
\alpha \in C_{k-1}^{\mathrm{OY}}H^{2k-2}(\overline{J}, \BQ),
\]
\emph{i.e.}, we can find 
\[
\widetilde{\alpha} \in C^{\mathrm{OY}}_{k-1}H_{\BG_m}^{2k-2}(\overline{J}, \BQ), \quad \widetilde{\alpha} \pmod{\epsilon} = \alpha.
\]
By definition, there exists $N\geq 0$ such that 
\[
\epsilon^N \widetilde{\alpha} \in C^{\mathrm{Std}}_{k-1}H^{2k-2+2N}_{\BG_m}(\overline{J}, \BQ).
\]
In other words, we can express $\epsilon^N \widetilde{\alpha}$ as a $\BQ$-linear combination of monomials
\begin{equation}\label{monomial}
\epsilon^s\widetilde{e}_2^{i_2}\cdots \widetilde{e}_p^{i_p}, \quad 2i_2+3i_3+\cdots +pi_p \leq k-1.
\end{equation}
To prove $\alpha = 0$, it suffices to show that each monomial (\ref{monomial}) must satisfy $s>N$.

Note that the cohomological degree of (\ref{monomial}) is
\begin{equation}\label{s_bound}
2s+ \sum_{j=1}^p (2j-2)i_j = 2k-2+2N.
\end{equation}
If $i_j=0$ for all $1\leq j \leq p$, clearly
\[
2s = 2k-2+ 2N >2N.
\]
Otherwise, we obtain
\[
\sum_{j}(2j-2)i_j = 2\left( \sum_{j} ji_j - \sum_j i_j \right) < 2(k-1)
\]
where the last strict inequality uses the Chern degree bound in (\ref{monomial}). The desired inequality $s>N$ then follows from (\ref{s_bound}).

\medskip
{\bf \noindent Step 2.} Second, we prove the boundary case
\begin{equation}\label{boundary}
 \quad P_k H^{2k-2}(\overline{J}, \BQ) = \BQ e_k, \quad k\geq 2.
\end{equation}

The proof is similar to Step 1. For any class
\[
\alpha \in P_k H^{2k-2}(\overline{J}, \BQ) =  C^{\mathrm{OY}}_{k}H^{2k-2}(\overline{J}, \BQ),
\]
we lift it to $\widetilde{\alpha}$ in the equivariant cohomology $C_k^{\mathrm{OY}}H^{2k-2}_{\BG_m}(\overline{J}, \BQ)$. By definition, there exists $N >0$ such that $\epsilon^N \widetilde{\alpha}$ can be expressed in terms of the monomials $\epsilon^s\widetilde{e}_2^{i_2}\cdots \widetilde{e}_p^{i_p}$ whose Chern degree is constrained by
\[
 2i_2+3i_3+\cdots +pi_p \leq k
\]
and the cohomological degree is constrained by (\ref{s_bound}). The only monomial that satisfies these two numerical constraints is 
$\epsilon^N\widetilde{e}_k$. We conclude that
\[
\widetilde{\alpha} = c \widetilde{e}_k \in H_{\BG_m}^{2k-2}(\overline{J}, \BQ), \quad \alpha = c e_k \in H^{2k-2}(\overline{J}, \BQ), \quad c\in \BQ.
\]
The proof of (\ref{boundary}) is complete.

\medskip
{\bf \noindent Step 3.} Finally we prove 
\[
e_k \in H_{(k)}^{2k-2}(\overline{J}, \BQ).
\]

Recall that the construction of the bigraded $\BQ$-algebra (\ref{bigraded_6.2}) in Section \ref{sec5} is through an operator
\[
D\in \mathrm{End}( H^*(\overline{J}, \BQ) )
\]
obtained from the Fourier transform operators. This operator satisfies
\[
(D-k \mathrm{Id})\left(P_k H^*(\overline{J}, \BQ) \right) \subset P_{k-1} H^*(\overline{J}, \BQ);
\]
see (\ref{upper_tr}). Therefore, by Steps 1 and 2, we must have
\[
(D-k \mathrm{Id})e_k  = 0 \in P_{k-1}H^{2k-2}(\overline{J}, \BQ)= 0.
\]
The poof is complete. \qed

Since we have already proven that the two versions of the Chern filtrations are matched, from now on we use 
\[
C_\bullet H^*(\overline{J}, \BQ), \quad C_\bullet H_{\BG_m}^*(\overline{J}, \BQ)
\]
to denote the Chern filtrations.

\subsection{The flatness conjecture}
In order to study the bigraded $\BQ$-algebra $\mathrm{Gr}_\bullet^PH^*(\overline{J}, \BQ)$, Oblomkov--Yun \cite[Section 4.1.1]{OY} introduced a $\BQ$-algebra $R$ with two parameters $\epsilon, s$ which we recall as follows.

Let $\epsilon, s, e_2, \cdots, e_p, f_2, \cdots, f_q, z$ be indeterminates. Set
\[
e_1:= \frac{q(p-1)}{2}s, \quad f_1:= \frac{p(q-1)}{2}s
\]
and
\[
A(z):= z^p+ p\epsilon \sum_{i=1}^p e_iz^{p-i}, \quad B(z):= z^q+ q\epsilon \sum_{i=1}^q f_iz^{q-i}.
\]
Let $F_d$ be the $z^d$-coefficient of 
\[
\prod_{j=0}^{q-1}A(z+jp\epsilon s) - \prod_{i=0}^{p-1}B(z+iq\epsilon s).
\]
We consider the $\BQ$-algebra
\[
\widetilde{R}: = \BQ[ \epsilon, s, e_2, \cdots, e_p, f_2, \cdots, f_q ]/ (F_0,F_1,\cdots, F_{pq}),
\]
and let $R$ be the quotient of $\widetilde{R}$ by the $\epsilon$-power torsion elements. By \cite[Lemma 4.1.3]{OY}, the specialization $R_{s=1}$ recovers $H_{\BG_m}^*(\overline{J}, \BQ)$. Furthermore, by \cite[Proposition 4.2.1]{OY}, another specialization $R_{\epsilon =1, s=0}$ recovers a $\BQ$-algebra $\CO_{q/p}$ with a different geometric origin, which will play a crucial role in Section \ref{sec6.5}.

The $\BQ$-algebra $R$ is naturally bigraded
\[
R = \bigoplus_{i,j} R[i,j]
\]
with
\begin{equation}\label{bideg_Ch}
\mathrm{deg}(\epsilon)=(1,0), \quad \mathrm{deg}(s)=(0,1),\quad  \mathrm{deg}(e_i) = \mathrm{deg}(f_i) = (i-1,i);
\end{equation}
see Section \cite[Section 4.1.2]{OY}. The second grading corresponds to the Chern filtration after the specialization $s=1$; we set
\[
R = \bigoplus_j R_j, \quad R_j:= \bigoplus_{i} R[i,j].
\]


The following is Oblomkov--Yun's flatness conjecture.

\begin{conj}[{\cite[Conjecture 5.5.1]{OY}}]\label{conj6.7}
    The algebra $R$ is flat over $\BQ[\epsilon, s]$.
\end{conj}

A key geometric consequence of the flatness conjecture is the isomorphism (\ref{OY_conj}) below, which gives an explicit description of the $\BQ$-algebra $\mathrm{Gr}^P_\bullet H^*(\overline{J}, \BQ)$. 

Using Theorem \ref{thm6.4}, we establish the flatness conjecture.

\begin{thm}\label{flatness}
    The algebra $R$ is a free module over $\BQ[\epsilon, s]$. In particular, Conjecture \ref{conj6.7}~holds.
\end{thm}

Before proving Theorem \ref{flatness}, we note that the specialization
\[
R_{s=1} = R/(s-1) \simeq H_{\BG_m}^*(\overline{J}, \BQ)
\]
is a free module over $\BQ[\epsilon]$ by \cite[Proposition 4.2.1(1)]{OY}. This immediately implies the freeness after inverting $s$.

\begin{lem}\label{lem6.9}
There is a natural isomorphism of $\BQ[\epsilon,s,s^{-1}]$-modules
\begin{equation}\label{localized}
    R[s^{-1}] \xrightarrow{\simeq} R/(s-1) \otimes_{\BQ[\epsilon]} \BQ[\epsilon, s, s^{-1}] 
    \end{equation}
  given by 
    \[
    \frac{r}{s^{m}} \mapsto r|_{s=1} \otimes s^{j-m}, \quad  r \in R[i,j].
    \]
In particular, the algebra $R[s^{-1}]$ is a free module over $\BQ[\epsilon, s, s^{-1}]$.
\end{lem}

\begin{proof}
    This relies on the the bigraded structure of $R$. We construct the inverse of (\ref{localized}) to be
    \[
    t\otimes s^m \mapsto \sum_{i,j} r_j s^{m-j} \in R[s^{-1}]
    \]
    where we pick 
    \[
    r = \sum_{j} r_{j}, \quad r_{j} \in R_j
    \]
    to be any lift of $t \in R_{s=1}$. It can be checked directly that the inverse is not dependent on the choice of the lift $r$. 
\end{proof}

In view of Lemma \ref{lem6.9}, Theorem \ref{flatness} is essentially a \emph{no-pole} theorem with respect to the variable $s$. We first analyze the following toy example.

\begin{example}
    Let $T:= (\epsilon,s) \subset \BQ[\epsilon, s]$ be the maximal ideal, viewed as a $\BQ[\epsilon, s]$-module. After localizing $s$, it is clear that $T[s^{-1}]$ is a free $\BQ[\epsilon, s, s^{-1}]$-module of rank 1 with $s\in T\subset T[s^{-1}]$ a generator. For example, we may express $\epsilon \in T[s^{-1}]$ as
    \[
    \epsilon = \left( \frac{\epsilon}{s}\right) \cdot s \in T[s^{-1}], \quad \frac{\epsilon}{s} \in \BQ[\epsilon, s, s^{-1}].
    \]
    Since the coefficient $\frac{\epsilon}{s}$ has a pole of order 1, we know that $s$ cannot be a generator for $T$ as a $\BQ[\epsilon, s]$-module. In fact, we know that $T$ is not a rank 1 free $\BQ[\epsilon,s]$-module; hence any generator of $T[s^{-1}]$ can never be a generator of $T$.
\end{example}

Now we prove Theorem \ref{flatness}. The key idea is that Theorem \ref{thm6.4} allows us to pick a good basis of the free module $R[s^{-1}]$ which satisfies the no-pole property.

\begin{proof}[Proof of Theorem \ref{flatness}]
    We proceed with the following steps.
    
    \medskip
{\noindent \bf Step 0. Chern degrees.} For a class $\alpha \in H^*_{\BG_m}(\overline{J}, \BQ)$, its Chern degree is defined to be
\[
\mathrm{deg}^C(\alpha):= \mathrm{min}\left\{k\geq 0~|~ \alpha \in C_k H^*_{\BG_m}(\overline{J}, \BQ)\right\}.
\]
Under the identification 
\[
R_{s=1} = H^*_{\BG_m}(\overline{J}, \BQ),
\]
by (\ref{bideg_Ch}) the Chern degree satisfies that 
\begin{equation}\label{C-deg_0}
\mathrm{deg}^C(\alpha) = \mathrm{min}\{k\geq 0 \mid \exists r \in R_k, \, r|_{s=1} = \alpha\}.
\end{equation}

    \medskip
{\noindent \bf Step 1. A Chern-compatible basis.} Assume that the free module $H_{\BG_m}^*(\overline{J}, \BQ)$ over $\BQ[\epsilon]$ is of rank $N$. We claim that there is a basis
\[
\alpha_1, \alpha_2, \cdots, \alpha_N \in H_{\BG_m}^*(\overline{J}, \BQ)
\]
compatible with the Chern filtration:
\[
C_k H_{\BG_m}^*(\overline{J}, \BQ) = \bigoplus_{\mathrm{deg}^C(\alpha_i) \leq k} \BQ[\epsilon] \alpha_i.
\]

This can be achieved by Theorem \ref{thm6.4}. More precisely, as in the proof of \cite[Proposition~5.3.1]{OY}, the equivariant decomposition theorem shows that each piece $P_k H^*_{\BG_m}(\overline{J}, \BQ)$ of the perverse filtration is a direct summand of the free module $H_{\BG_m}^*(\overline{J}, \BQ)$. We can find a basis compatible with the perverse filtration. Then Theorem \ref{thm6.4} deduces the same statement for the Chern filtration.

    \medskip
{\noindent \bf Step 2. Lifting the basis to $R$ minimally.} By (\ref{C-deg_0}), we can choose a lift $r_i \in R$ of $\alpha_i$ satisfying 
\[
r_i \in R_{\mathrm{deg}^C(\alpha_i)}, \quad r_i|_{s=1} = \alpha_i.
\]
Under the isomorphism (\ref{localized}), the elements $r_i$ are sent to 
\[
\alpha_i \otimes s^{\mathrm{deg}^C(\alpha_i)} \in H_{\BG_m}^*(\overline{J}, \BQ) \otimes_{\BQ[\epsilon]} \BQ[\epsilon, s, s^{-1}].
\]
Since $\{\alpha_i\}_{i=1}^N$ form a $\BQ[\epsilon]$-basis of $H_{\BG_m}^*(\overline{J}, \BQ)$, we obtain that $\{r_i\}_{i=1}^N$ form a $\BQ[\epsilon,s,s^{-1}]$-basis of the rank $N$ free module $R[s^{-1}]$, \emph{i.e.},
\[
R[s^{-1}] = \bigoplus_{i=1}^N \BQ[\epsilon, s, s^{-1}]r_i.
\]

    \medskip
{\noindent \bf Step 3. No-pole property.} We finally prove the no-pole property for the basis $\{r_i\}_{i=1}^N$ of the localized module $R[s^{-1}]$; more precisely, we show that for any $r\in R$ the expression
\[
r= \sum_i f_i r_i \in R[s^{-1}], \quad f_i \in \BQ[\epsilon, s, s^{-1}]
\]
with respect to the basis $\{r_i\}_{i=1}^N$ satisfies
\[
f_i \in \BQ[\epsilon, s].
\]

Without loss of generality, we assume that $r\in R_k$ with 
\[
\alpha  = r|_{s=1} \in H_{\BG_m}^*(\overline{J}, \BQ)
\]
for some $k\geq 0$. By (\ref{C-deg_0}), we have $\mathrm{deg}^C(\alpha) \leq k$, \emph{i.e.},
\[
\alpha \in C_k H^*_{\BG_m}(\overline{J}, \BQ).
\]
By Step 1, we have the expression
\[
\alpha = \sum_{\mathrm{deg}^C(\alpha_i)\leq k} c_i \alpha_i \in H_{\BG_m}^*(\overline{J}, \BQ), \quad c_i \in \BQ[\epsilon].
\]
Applying the inverse of (\ref{localized}), we obtain 
\[
r = \sum_{\mathrm{deg}^C(\alpha_i)\leq k} \left(c_i s^{k- \mathrm{deg}^C(\alpha_i)} \right) r_i \in R[s^{-1}],
\]
which clearly satisfies the no-pole property. Consequently, this expression also holds in $R$, which implies that
\[
R = \bigoplus_{i=1}^N \BQ[\epsilon,s]r_i. \qedhere
\]
\end{proof}

\begin{rmk}
   Oblomkov--Yun's Theorem \ref{thm6.2} is not sufficient for the proof. Only assuming Theorem \ref{thm6.2}, we can still pick a basis compatible with the Oblomkov--Yun Chern filtration in Step 1. But we cannot achieve the minimal lift of Step 2 since (\ref{C-deg_0}) is not known without Theorem \ref{thm6.4}.
\end{rmk}

\subsection{Cohomology rings}\label{sec6.5}

By considering the coordinate ring of the moduli of certain rigidified maps from $\BP^1$ to $C$, Beauville introduced a local Artinian $\BQ$-algebra
\[
\CO_{q/p} = \BQ[x_2, x_3, \cdots, x_p]/I_{\CO_{q/p}}, \quad \mathfrak{m}=(x_2,x_3,\cdots, x_p).
\]
Here the ideal $I_{\CO_{q/p}}$ is given by
\[
I_{\CO_{q/p}} = (g_{q+1}, g_{q+2}, \cdots, q_{p+q-1})
\]
with $g_{k}$ the $w^k$-coefficient of the expansion
\[
(1+x_2 w^2+x_3w^3 + \cdots + x_p w^p)^{q/p}.
\]
See \cite[Section G]{FGvS} and \cite[Section 2.2]{OY}. We define
\[
\widetilde{\CO}_{q/p}: = \mathrm{Gr}^{\mathfrak{m}} \CO_{q/p} 
\]
to be the $\BQ$-algebra given by the associated graded with respect to the $\mathfrak{m}$-adic filtration.

The $\BQ$-algebra $\CO_{q/p}$ is graded
\[
\CO_{q/p} = \bigoplus_{i\geq 0} \CO[i], \quad \mathrm{deg}(x_i) = i;
\]
the $\BQ$-algebra $\widetilde{\CO}_{q/p}$ is bigraded
\[
\widetilde{\CO}_{q/p} = \bigoplus_{i,j} \widetilde{\CO}_{q/p}[i,j], \quad \widetilde{\CO}_{q/p}[i,j] = \frac{\mathfrak{m}^i \cap \CO[j]}{\mathfrak{m}^{i+1} \cap \CO[j]}.
\]
We set
\[
\overline{x}_i:= 
x_i \pmod{\mathfrak{m}^2}  \in \widetilde{\CO}_{q/p}[j,1].
\]

\begin{example}\label{example_final}
    We consider the case $(p,q)= (3,4)$. Expanding $(1+x_2w^2+x_3w^3)^{4/3}$ yields
    \[
    g_5 = \frac{4}{9}x_2x_3, \quad g_6= \frac{2}{9}x^2_3 -\frac{4}{81}x^3_2.
    \]
    Therefore we obtain the graded $\BQ$-algebra
\[
\CO_{4/3} = \BQ[x_2, x_3]/(x_2x_3, x^2_3-\frac{2}{9}x_2^3), \quad \mathrm{deg}(x_2)=2, \, \mathrm{deg}(x_3) = 3.
\]
Taking the associated graded with respect to the $\mathfrak{m}$-adic filtration, we obtain
\[
\widetilde{\CO}_{4/3} = \BQ[\overline{x}_2, \overline{x}_3]/(\overline{x}_2\overline{x}_3, \overline{x}^2_3, \overline{x}^3_2).
\]
It is a bigraded $\BQ$-algebra with 
\[
\mathrm{deg}(\overline{x}_2) = (1,2), \quad \mathrm{deg}(\overline{x}_3) = (1,3).
\]
\end{example}

\begin{thm}\label{full_cohomology}
    There is an isomorphism of bigraded $\BQ$-algebras
    \[
\varphi:    H^*(\overline{J}, \BQ) \xrightarrow{\simeq} \widetilde{\CO}_{q/p}
    \]
identifying the graded pieces and the generators
\[
\varphi \left(H_{(i)}^{2(i-j)}(\overline{J}, \BQ) \right) = \widetilde{\CO}_{q/p}[i,j], \quad \varphi(e_i) = \overline{x}_i.
\]
\end{thm}

\begin{proof}
    By Theorem \ref{flatness} and \cite[Theorem 1.1.10]{OY}, we obtain an isomorphism of bigraded $\BQ$-algebras
    \begin{equation}\label{OY_conj}
        \mathrm{Gr}_\bullet^P H^*(\overline{J}, \BQ) \xrightarrow{\simeq} \widetilde{\CO}_{q/p}.
    \end{equation}
    which matches the classes
\[
[e_i] \in \mathrm{Gr}^P_{i} H^{2i-2}(\overline{J},\BQ) \mapsto \overline{x}_i \in \widetilde{\CO}_{q/p}[1,i].
\]
Then Theorem \ref{thm6.4} shows that there is a bigraded isomorphism
\begin{equation}\label{2_iso}
H^*(\overline{J}, \BQ) \xrightarrow{\simeq} \mathrm{Gr}_\bullet^P H^*(\overline{J}, \BQ), \quad e_i \mapsto [e_i].
\end{equation}
Combining the two isomorphisms (\ref{OY_conj}) and (\ref{2_iso}) yields the theorem.
\end{proof}

\begin{rmk}
The isomorphism (\ref{OY_conj}) was conjectured in \cite[Conjecture 1.1.7]{OY}.
    In \cite[Theorem~7.9]{Ma}, Ma proved it using a numerical criterion of \cite[(1.2)]{OY}. Our proof of (\ref{OY_conj}) is different, which relies on Theorems \ref{thm6.4} and \ref{flatness}. The isomorphism (\ref{OY_conj}) shows that the two graded $\BQ$-algebras $H^*(\overline{J}, \BQ)$ and $\CO_{q/p}$ admit a common degeneration into a \emph{bigraded} $\BQ$-algebra $\widetilde{\CO}_{q/p}$. The second isomorphism (\ref{2_iso}), which relies again on Theorem \ref{thm6.4}, shows that the first degeneration
    \[
    H^*(\overline{J}, \BQ)\rightsquigarrow   \widetilde{\CO}_{q/p}
    \]
    is trivial. On the other hand, the second degeneration
    \[
{\CO}_{q/p} \rightsquigarrow  \widetilde{\CO}_{q/p}
    \]
    is not trivial as we see in Example \ref{example_final}. Therefore, Theorem \ref{full_cohomology} is the best result we can obtain connecting $H^*(\overline{J}, \BQ)$ and $\CO_{q/p}$.

    Recently, for any locally planar integral curve $C$, Zhao \cite[Theorem 2]{Z} studied the moduli of stable maps to a family $\CC \to T$ transversal to the $\delta$-stratum of $[C] \in \mathfrak{M}_g$; he further proved that its coordinate ring has length $\chi(\overline{J}_C)$, which may be viewed as a generalization of $\CO_{q/p}$ associated with homogeneous singularities. It is curious if Zhao's moduli space yields a natural generalization of Theorem \ref{full_cohomology} for arbitrary locally planar integral curve.
\end{rmk}

\end{document}